\documentclass[11pt,reqno]{amsart}

\usepackage[T1]{fontenc}
\usepackage{lmodern}

\ifdefined\pdfglyphtounicode
  \InputIfFileExists{glyphtounicode-cmr.tex}{}{}
\fi

\usepackage[letterpaper,hmargin=1.13in,vmargin=1in,headheight=14pt,footskip=28pt]{geometry}
\usepackage{amsmath,amssymb,mathtools}
\usepackage{mathrsfs}
\usepackage{enumitem}
\usepackage{microtype}
\usepackage{xcolor}
\usepackage{tikz}
\usetikzlibrary{calc,decorations.markings}
\usetikzlibrary{arrows.meta}
\usepackage[colorlinks,bookmarksnumbered]{hyperref}
\usepackage[figure]{hypcap}

\definecolor{ReferenceBlue}{HTML}{0060FF}
\hypersetup{
  allcolors=black,
  citecolor=ReferenceBlue,
  linkcolor=ReferenceBlue,
  pdfauthor={Xinze Li and Yangyang Li},
  pdftitle={A C\unichar{8734} closing lemma for geodesic flows on surfaces via equidistribution in every conformal class}
}

\newtheorem{theorem}{Theorem}[section]
\newtheorem{conjecture}[theorem]{Conjecture}
\newtheorem{lemma}[theorem]{Lemma}

\newtheorem{proposition}[theorem]{Proposition}
\newtheorem{corollary}[theorem]{Corollary}
\theoremstyle{definition}
\newtheorem{definition}[theorem]{Definition}

\theoremstyle{remark}
\newtheorem{remark}[theorem]{Remark}
\newtheorem{example}[theorem]{Example}
\numberwithin{equation}{section}

\hypersetup{bookmarksdepth=3}
\makeatletter
\def\subsection{\@startsection{subsection}{2}%
  \z@{.5\linespacing\@plus.2\linespacing}{.15\linespacing}%
  {\normalfont\bfseries}}
\def\subsubsection{\@startsection{subsubsection}{3}%
  \z@{.48\linespacing\@plus.15\linespacing}{.12\linespacing}%
  {\normalfont\itshape}}
\makeatother

\definecolor{FigBlue}{RGB}{20,65,170}
\definecolor{FigRed}{RGB}{190,25,30}
\colorlet{FigPlane}{black!6}
\colorlet{FigGrid}{black!23}
\colorlet{FigEdge}{black!55}

\newcounter{proofpart}[theorem]
\renewcommand{\theproofpart}{\Roman{proofpart}}
\newcounter{proofstep}[proofpart]
\newcommand{\ProofPart}[2]{%
  \refstepcounter{proofpart}\label{#1}\textbf{Part \theproofpart. #2.}}

\makeatletter
\newcommand{\GroupedCitations}[1]{%
  \begingroup
  \def\@cite##1##2{\citeform{##1}\if@tempswa,~##2\fi}%
  \@citestyle[#1]%
  \endgroup}
\makeatother

\newcommand{\R}{\mathbb{R}}
\newcommand{\C}{\mathbb{C}}
\DeclareMathOperator{\Real}{\mathbf{Re}}
\DeclareMathOperator{\Imag}{\mathbf{Im}}
\DeclareMathOperator{\Met}{\mathbf{Met}}
\DeclareMathOperator{\Conf}{\mathbf{Conf}}
\DeclareMathOperator{\Prob}{\mathbf{Prob}}
\DeclareMathOperator{\Int}{\mathbf{Int}}
\DeclareMathOperator{\supp}{\mathbf{supp}}

\newcommand{\dd}{\mathrm{d}}                     
\newcommand{\FlowSymbol}{\Phi}
\newcommand{\geoflow}[2]{\FlowSymbol^{#1}_{#2}}
\newcommand{\ReturnMap}{\Xi}

\newcommand{\Len}[1]{\mathrm{L}_{#1}}
\newcommand{\LengthElement}[1]{\dd\Len{#1}}
\newcommand{\LengthProbElement}[1]{\dd\bar{\mathrm{L}}_{#1}}

\newcommand{\Ar}[1]{\mathrm{A}_{#1}}
\newcommand{\areaform}[1]{\dd\Ar{#1}}
\newcommand{\AreaProbElement}[1]{\dd\bar{\mathrm{A}}_{#1}}

\newcommand{\posorbmeas}[1]{\nu_{#1}^{+}}
\newcommand{\orbmeas}[1]{\nu_{#1}}
\newcommand{\symorb}[1]{\bar{\nu}_{#1}}
\newcommand{\posorb}[1]{\bar{\nu}_{#1}^{+}}     

\newcommand{\Liouville}[1]{\mu_{#1}}
\newcommand{\LiouvilleProb}[1]{\bar{\mu}_{#1}}
\newcommand{\push}{_{\#}}
\newcommand{\weak}{\rightharpoonup}
\newcommand{\weakstar}{weak-\ensuremath{\star}}

\newcommand{\ConfClass}[1]{[#1]}
\newcommand{\IntN}[1]{\Int_{\ConfClass{#1}}\bigl(\Noc\cap\ConfClass{#1}\bigr)}
\newcommand{\ClosingRays}[1]{\mathcal D_{\ConfClass{#1}}}

\newcommand{\Noc}{\Met^\infty_{\mathrm{NCP}}(M)}
\newcommand{\Kset}{\mathcal K}
\newcommand{\Rays}{\mathbb P_+TM}
\newcommand{\periodic}{\operatorname{Per}}
\newcommand{\NondegPer}[1]{\periodic_{\mathrm{nd}}(#1)}
\newcommand{\NondegClosure}[1]{\overline{\NondegPer{#1}}}
\newcommand{\dif}{\mathcal D'}
\newcommand{\inj}{\operatorname{inj}}
\newcommand{\id}{\mathrm{id}}

\newcommand{\norm}[1]{\lVert#1\rVert}

\newcommand{\AreaLifts}[1]{\mathcal P^{#1}}
\newcommand{\Boundaries}{\mathcal Z_1^0(M;\mathbb Z_2)}
\newcommand{\Mass}[1]{\mathbf M_{#1}}
\newcommand{\SweepClass}{\bar{\lambda}}
\newcommand{\Width}[1]{\mathrm{W}_{#1}}

\newcommand{\DegenerateParameters}[1]{\mathcal S_{\mathrm{deg}}(#1)}
\newcommand{\AdmissibleSet}[2]{\mathcal A_{#1,#2}}
\newcommand{\BaseSet}{\mathcal A}
\newcommand{\CommonSet}{\mathcal R}

\newcommand{\raymap}[1]{\iota_{#1}}
\newcommand{\OrbitOpen}[1]{\mathcal B_{#1}}

\newcommand{\CrossPairs}[1]{\mathcal C_{#1}}

\newcommand{\OrbitHull}[1]{\mathcal H^{#1}}
\newcommand{\NondegOrbitHull}[1]{\OrbitHull{#1}_{\mathrm{nd}}}

\title[A $C^\infty$ closing lemma via equidistribution in every conformal class]{A $C^\infty$ closing lemma for geodesic flows on surfaces\\
via equidistribution in every conformal class}
\author{Xinze Li and Yangyang Li}
\thanks{\textsc{Xinze Li}, Department of Mathematics, University of Toronto, Canada.\hfill
  \href{mailto:lixinze@math.utoronto.ca}{\texttt{lixinze@math.utoronto.ca}}\nopunct}
\thanks{\textsc{Yangyang Li}, Department of Mathematics, University of Notre Dame, USA.\hfill
  \href{mailto:yangyangli@nd.edu}{\texttt{yangyangli@nd.edu}}\nopunct}

\begin{document}

\begin{abstract}
We prove that on every closed connected Riemannian surface, any
prescribed unit tangent vector can be made periodic by an arbitrarily
small $C^\infty$ perturbation of the metric while preserving its
unit length. In each conformal class, conformal perturbations suffice
for a dense $G_\delta$ set of oriented tangent rays common to all
metrics in the class. Both results follow from an equidistribution
theorem for closed geodesics. We obtain a single dense $G_\delta$ set
of metrics whose intersection with every conformal class is dense in
that class. For each such metric, a sequence of oriented primitive
closed geodesics, counted by arclength and with repetitions allowed,
equidistributes in the unit tangent bundle with respect to Liouville
probability.
\end{abstract}

\maketitle
\raggedbottom

\begingroup
\hypersetup{linkcolor=black}
\small
\tableofcontents
\unskip
\endgroup

\section{Introduction}\label{sec:intro}

In his 2026 ICM article~\cite[\S~3.3]{IrieICM}, K.~Irie noted that
the $C^2$ analogue of Rifford's $C^1$ closing lemma~\cite{Rifford}
was open. We prove a $C^\infty$ closing lemma for closed surfaces
(Theorem~\ref{cor:closing-lemma}).
Let $M$ be a closed connected smooth surface, possibly
nonorientable. We denote by $\Met^\infty(M)$ the space of smooth Riemannian metrics on $M$, endowed with the $C^\infty$ topology, and
by $\Conf(M)$ the space of conformal classes. For each
$g\in\Met^\infty(M)$, its conformal class is defined by
\[
 \ConfClass g:=\{e^{2u}g:u\in C^\infty(M,\R)\}.
\]
The key to our proof is to obtain equidistribution of closed
geodesics in both position and direction while keeping the conformal
class fixed. We write $\LiouvilleProb g$ for the normalized Liouville
measure on the unit tangent bundle $S^gM$.
On the flat square torus, the horizontal circles at heights $j/N$,
$0\leq j<N$, become equidistributed on the surface as $N\to\infty$,
yet all their tangents are horizontal. We seek closed geodesics whose
directions are also uniformly distributed.

\begin{theorem}[Equidistribution in every conformal class]\label{thm:main}
There exists a dense $G_\delta$ subset $\CommonSet\subset\Met^\infty(M)$
such that, for every $\ConfClass g\in\Conf(M)$, the intersection
$\CommonSet\cap\ConfClass g$ is a dense $G_\delta$ subset of $\ConfClass g$.

For every $g\in\CommonSet$, there exists a sequence
$(\gamma_j)_{j\ge1}$ of oriented primitive closed $g$-geodesics,
parametrized by arclength and with repetitions allowed, such that
for every $\varphi\in C(S^gM,\R)$,
\begin{equation}\label{eq:prefix}
 \lim_{N\to\infty}
 \frac{\displaystyle\sum_{j=1}^N\int_0^{\Len g(\gamma_j)}
 \varphi\bigl(\gamma_j(t),\dot\gamma_j(t)\bigr)\,\dd t}
 {\displaystyle\sum_{j=1}^N\Len g(\gamma_j)}
 =\int_{S^gM}\varphi\,\dd\LiouvilleProb g,
\end{equation}
where $\Len g(\gamma_j)$ denotes the length of $\gamma_j$.
\end{theorem}

We write $\geoflow gt$ for the geodesic flow of $(M,g)$ and
$\Rays=(TM\setminus0)/\R_{>0}$ for the bundle of oriented tangent rays.

\begin{theorem}[$C^\infty$ closing lemma]\label{cor:closing-lemma}
For every $g\in\Met^\infty(M)$ and every $(x,v)\in S^gM$,
there exist a sequence of smooth Riemannian metrics $g_j\to g$ in
$C^\infty$ and a sequence of positive times $T_j>0$ such that
\[
 (g_j)_x(v,v)=1,\qquad \geoflow{g_j}{T_j}(x,v)=(x,v).
\]

Moreover, for every $\ConfClass{g_0}\in\Conf(M)$, there exists
a dense $G_\delta$ subset $\ClosingRays{g_0}\subset\Rays$ such that,
for every $g\in\ConfClass{g_0}$ and every $(x,v)\in S^gM$ satisfying
$(x,[v])\in\ClosingRays{g_0}$, the metrics $g_j$ can be chosen within
the prescribed conformal class $\ConfClass{g_0}$.
\end{theorem}

Furthermore, we conjecture that the prescribed initial vector
can always be made periodic by an arbitrarily small conformal
perturbation of the metric.

\begin{conjecture}[Conformal closing lemma]\label{conj:conformal-closing}
For every $g\in\Met^\infty(M)$ and every $(x,v)\in S^gM$,
there exist a sequence of smooth functions $u_j\in C^\infty(M,\R)$
converging to zero in $C^\infty$ and a sequence of positive times
$T_j>0$ such that
\[
  u_j(x)=0,\qquad \geoflow{e^{2u_j}g}{T_j}(x,v)=(x,v).
\]
\end{conjecture}

\subsection{Related work}\label{sec:related}
The study of the distribution of closed geodesics has a long
history in hyperbolic geometry and dynamical systems. For closed negatively
curved manifolds, Margulis~\cite{Mar69} announced an asymptotic formula
for the number of closed geodesics of bounded length. Bowen~\cite{Bow72a,Bow72b}
proved their equidistribution with respect to the measure of maximal
entropy (see also~\cite{Bow74,Bow73}).
In constant negative curvature, this measure coincides with the normalized
Liouville measure. On negatively curved surfaces, Katok~\cite{Katok}
proved that this coincidence characterizes metrics of constant curvature.

A different approach to equidistribution, which does not require
any curvature assumption, arose from the study of Yau's conjecture on
the existence of infinitely many closed minimal hypersurfaces, resolved
by Song~\cite{Song} in dimensions three through seven. A key ingredient
in this approach is the Weyl law for the volume spectrum
\cite{LMN,GL,Staffa,Wu}, which asserts that for a closed connected Riemannian
manifold $(M^n,g)$ and $1\le k\le n-1$, the $p$-width of $k$-cycles
with coefficients in $\mathbb Z_2$ satisfies
\[
 \lim_{p\to\infty}
 \frac{\Width p^k(M,g)}
 {p^{\frac{n-k}{n}}\operatorname{Vol}(M,g)^{\frac{k}{n}}}=a_{n,k},
\]
where $a_{n,k}>0$ is a universal constant depending only on $n$ and $k$.
This law was first established by Liokumovich, Marques and Neves for
$k=n-1$, subsequently by Guth and Liokumovich for $k=1$ and $n=3$,
and by Staffa for $k=1$ and arbitrary $n$. Very recently, Wu proved
the general case.

Applying the Weyl law to variations of the Riemannian metric,
Irie, Marques and Neves \cite{IMN} proved the density of minimal
hypersurfaces for generic metrics in dimensions three through seven,
and Marques, Neves and Song~\cite{MNS} subsequently strengthened this
result to equidistribution. For surfaces, write $\Width p(g)=\Width p^1(M,g)$.
Chodosh and Mantoulidis
\cite[Theorem~1.2]{CM} proved that for every positive integer $p$, there
exist finitely many distinct primitive closed $g$-geodesics
$\gamma_1,\ldots,\gamma_N$ and positive integers $m_1,\ldots,m_N$ such that
$\Width p(g)=\sum_{i=1}^N m_i\Len g(\gamma_i)$.
Combining this result with the Weyl law and following the approach
of~\cite{MNS}, the first author and Staffa~\cite[Theorem~1.1]{LiStaffa}
extended the equidistribution result to closed geodesics on surfaces,
obtaining the base-space version of Theorem~\ref{thm:main} for generic
Riemannian metrics. An alternative proof using embedded contact homology
was subsequently given by Liu and Liu~\cite[Theorem~1.4]{LiuLiu}.
Although the argument in~\cite{LiStaffa} starts with conformal
variations, the proof of the differentiation formula for the widths
involves a subsequent perturbation of the family in the ambient space
of Riemannian metrics. This perturbation need not preserve the initial
conformal class. Consequently, the genericity obtained there does not
automatically extend to every prescribed conformal class. We explain
this difficulty and how to overcome it at the beginning of
Section~\ref{sec:selection}.

These results concern the distribution of points on the underlying
manifold. A natural question, explicitly raised by Marques, Neves and Song
\cite[arXiv version, p.~3]{MNS}, is whether equidistribution also holds
in the Grassmannian bundle, taking into account the distribution of
tangent hyperplanes.
Recently, De Rosa and Halavati~\cite[Theorem~1.3]{DRH}
established an anisotropic version of this statement in dimensions
three through six, obtaining Grassmannian equidistribution for
hypersurfaces stationary with respect to a sequence of anisotropic
integrands converging smoothly to the area integrand. In dimension two,
Theorem~\ref{thm:main} establishes the joint equidistribution of positions
and directions for closed geodesics of a single generic Riemannian metric.
Since the Liouville measure has full support,
Theorem~\ref{thm:main} implies that periodic vectors are dense in the
unit tangent bundle for generic Riemannian metrics. This gives an
affirmative answer, in dimension two, to questions raised by Burns
and Matveev~\cite[Question~8.3.3]{BM} and
Cristofaro-Gardiner~\cite[Question~8.5(1)]{CG}.

The density of periodic orbits is closely related to the classical
closing problem in dynamical systems. In 1967, Pugh~\cite{Pugh} proved
the $C^1$ closing lemma for vector fields. For geodesic flows, the
perturbation must come from the underlying Riemannian metric.
In 2012, Rifford~\cite[Theorem~3 and Corollary~4]{Rifford} established
the $C^1$ closing lemma for geodesic flows on closed Riemannian
manifolds and conjectured that the same conclusion holds in the
$C^2$ topology.
On surfaces, Irie~\cite[Theorem~1.5]{IrieDensity} used spectral invariants
from embedded contact homology to prove that the union of closed geodesics
is dense for a generic conformal perturbation of any metric. As he noted
in~\cite[Section~3.3]{IrieICM}, this gives density only after projection
to the surface.

We have learned that Liu and Ures~\cite[Theorem~A]{LiuUres}
independently resolved Rifford's conjecture on surfaces, establishing
the $C^\infty$ closing lemma also proved in our earlier version of
\href{https://github.com/Xinze-Li-Moqian/Grassmannian-Equidistribution/blob/b18bebfc247c5fa415697efa6670ca736f9b3a61/overleaf/main.pdf}{\textcolor{ReferenceBlue}{December~16,~2026}}
(the first assertion of Theorem~\ref{cor:closing-lemma}).
They further show that the approximating metrics can be chosen bumpy.

Both approaches use fiberwise holomorphic distributions to study
the angular distribution of invariant measures. A similar construction
also appears in Han~\cite[\S~2.3]{Han} in his proof of uniqueness
under the assumption of Liouville ergodicity. A distinctive feature
of the argument of Liu and Ures is the use of a shear in the linearized
geodesic flow to produce degenerate periodic orbits without perturbing
the metric. This leads to their full-support theorem for bumpy
metrics~\cite[Theorem~C]{LiuUres}. We derive closing from
equidistribution in the unit tangent bundle. Our argument exploits
the sign change of scalar Jacobi solutions for metrics with conjugate
points and the geometry of transverse intersections for metrics
without~conjugate~points.

Our \href{https://github.com/Xinze-Li-Moqian/Grassmannian-Equidistribution/blob/d54bed042d158c26d986eb126db9dfba5dbfc274/overleaf/main.pdf}{\textcolor{ReferenceBlue}{December~19,~2026 revision}}
also addresses two questions that arise naturally in this context
and feature in the forthcoming work announced by Liu and
Ures~\cite[p.~5]{LiuUres}. We establish equidistribution in every
prescribed conformal class (Theorem~\ref{thm:main}) and conformal
closing for a residual set of initial rays in each class (the second
assertion of Theorem~\ref{cor:closing-lemma}).

\subsection{Proof outline}\label{sec:outline}

A conformal change of metric rescales all directions at a point equally.
How, then, can we recover the distribution of directions from variations
of length?
In Section~\ref{sec:selection} we vary the length element by a factor
$1+t\varphi$, where $\varphi$ has zero area average. The length of each
fixed curve varies affinely, while the area increases quadratically
for $\varphi\not\equiv0$. By convex separation, it suffices to obtain
the one-sided arclength estimate \eqref{eq:witness} for one test
function at a time. The Weyl law and a selection principle for critical
values (Lemma~\ref{lem:first}) give this estimate without differentiating
the widths. Thus, for generic metrics in every conformal class, we obtain
a measure $\sigma_*$ in the closed convex hull of symmetrized
nondegenerate orbital probabilities with
$\pi\push\sigma_*=\AreaProbElement g$
(Propositions~\ref{prop:admissibility} and~\ref{prop:base}).

What distinguishes Liouville probability among even invariant
probabilities with this projection?
In the presence of conjugate points, we prove that it is the
\emph{unique} such probability (Proposition~\ref{prop:conjugate}).
We use the sign change of scalar Jacobi solutions
(Lemma~\ref{lem:transport-jacobi}) twice, first to establish smoothness
of the fiberwise holomorphic part of each such measure on the conjugate
region $\Kset_g$ (Lemma~\ref{lem:one-sided-regularity}), and then,
through the Poisson kernel \eqref{eq:antipodal-kernel}, to rule out
gaps in its support there. In particular,
\[
 \Kset_g\subseteq\supp\sigma_*\subseteq\NondegClosure g.
\]
Nondegeneracy and density force local constancy of smooth first
integrals on $\Kset_g$. Holomorphicity and flow invariance propagate
this constancy globally.

In Section~\ref{sec:periodic-approximation}, intersections measure
both angles and lengths. For unit directions $v,w\in S^1$, half the
chord length appearing in the symmetrized Poisson kernel
\eqref{eq:antipodal-kernel}, $\frac12|v^2-w^2|=|v\wedge w|$, is
the area of the parallelogram governing transverse intersections.
Through Minkowski's mixed area, the crossing deficit becomes the
mean isoperimetric deficit of convex sets of perimeter $2\pi$ in
the tangent planes. Thus Liouville probability \emph{uniquely
maximizes} the self-crossing rate among the same class of measures
(Lemma~\ref{lem:maximum}).
Suppose that the absence of conjugate points persists under conformal
perturbations. On the universal cover, lengths and intersection
numbers are both translation lengths and hence admit a common
approximation by closed geodesics
(Corollary~\ref{cor:uniform-approximation}). This allows us to
recover lengths in nearby conformal metrics from intersections in
the original metric (Lemma~\ref{lem:length-intersection}). Returning
to the conformal variation \eqref{eq:length-area} and convex
separation of Section~\ref{sec:selection}, we obtain a measure in
the closed convex hull of orbital probabilities with the prescribed
area projection and maximal self-crossing rate
(Proposition~\ref{prop:interior}).

In Section~\ref{sec:closing} a Baire argument combines the two cases
(Lemma~\ref{lem:generic}), and length-weighted averaging gives
Theorem~\ref{thm:main}. Full support gives density of periodic rays.
We return once more to conformal variations. In
Lemma~\ref{lem:simultaneous} we varied the second normal derivative
of the conformal factor to remove degeneracy while preserving
arclength. Here we prescribe its value and first normal derivative
to make a short joining arc a unit-speed geodesic
(Lemma~\ref{lem:move}). A second Baire argument gives conformal
closing for a residual set of rays common to all metrics in the class.
Pullback by diffeomorphisms close to the identity gives unrestricted
closing for every prescribed vector (Theorem~\ref{cor:closing-lemma}).

\subsection{Versions of this manuscript}\label{sec:versions}
We maintain a public working draft on
\href{https://github.com/Xinze-Li-Moqian/Grassmannian-Equidistribution}{\textcolor{ReferenceBlue}{GitHub}}.
Its revision history preserves several approaches to proving our main
results.

\subsection{Acknowledgments}
X.L. thanks his advisor, Yevgeny Liokumovich, for helpful discussions
and for providing access to computing resources.
Y.L. was partially supported by Simons Foundation Travel Support for Mathematicians 2026--2031. The Notre Dame Center for Research Computing supported the \href{https://github.com/Xinze-Li-Moqian/Grassmannian-Equidistribution/tree/f97cddf2a4f6449937f9c9da5a70ca2f8f796251/formalization}{\textcolor{ReferenceBlue}{Lean formalization}} of Theorems~\ref{thm:main} and~\ref{cor:closing-lemma} through its high-performance computing resources. In the case without conjugate points, the formalization follows our
earlier proof using geodesic currents~\cite{BonahonCurrents}.
The formalized proofs take the representation of $p$-widths and the Weyl law in Theorem~\ref{thm:weyl} as external inputs.

\subsection{Disclosure of AI use}
The authors made extensive use of frontier LLMs throughout
the development of this work. Starting from mathematical problems and
preliminary arguments of our own, we explored a variety of approaches
together with these models, refining arguments and identifying gaps in
earlier proofs. Parts of the arguments were also formalized in Lean.
We learned a great deal in the process, particularly from
exploring different approaches to the same mathematical problem.
Our choice and organization of the proofs in the present manuscript
reflect our mathematical tastes and the perspectives we wish to convey.

\section{Preliminaries}\label{sec:preliminaries}\label{sec:metrics}
Let $\Met^\infty(M)$, $\Conf(M)$ and $\ConfClass g$ be as in
Section~\ref{sec:intro}. The space $\Met^\infty(M)$ is an open subset of the separable
Fr\'echet space of smooth symmetric $2$-tensors on $M$. Moreover, the
map $u\mapsto e^{2u}g$ defines a homeomorphism from $C^\infty(M,\R)$
onto $\ConfClass g$, with inverse
$h\mapsto\tfrac12\log(\areaform h/\areaform g)$. In particular,
both $\Met^\infty(M)$ and $\ConfClass g$ are second countable Baire spaces.
We take no quotient by diffeomorphisms.
A generic property holds on a residual set in the specified space.

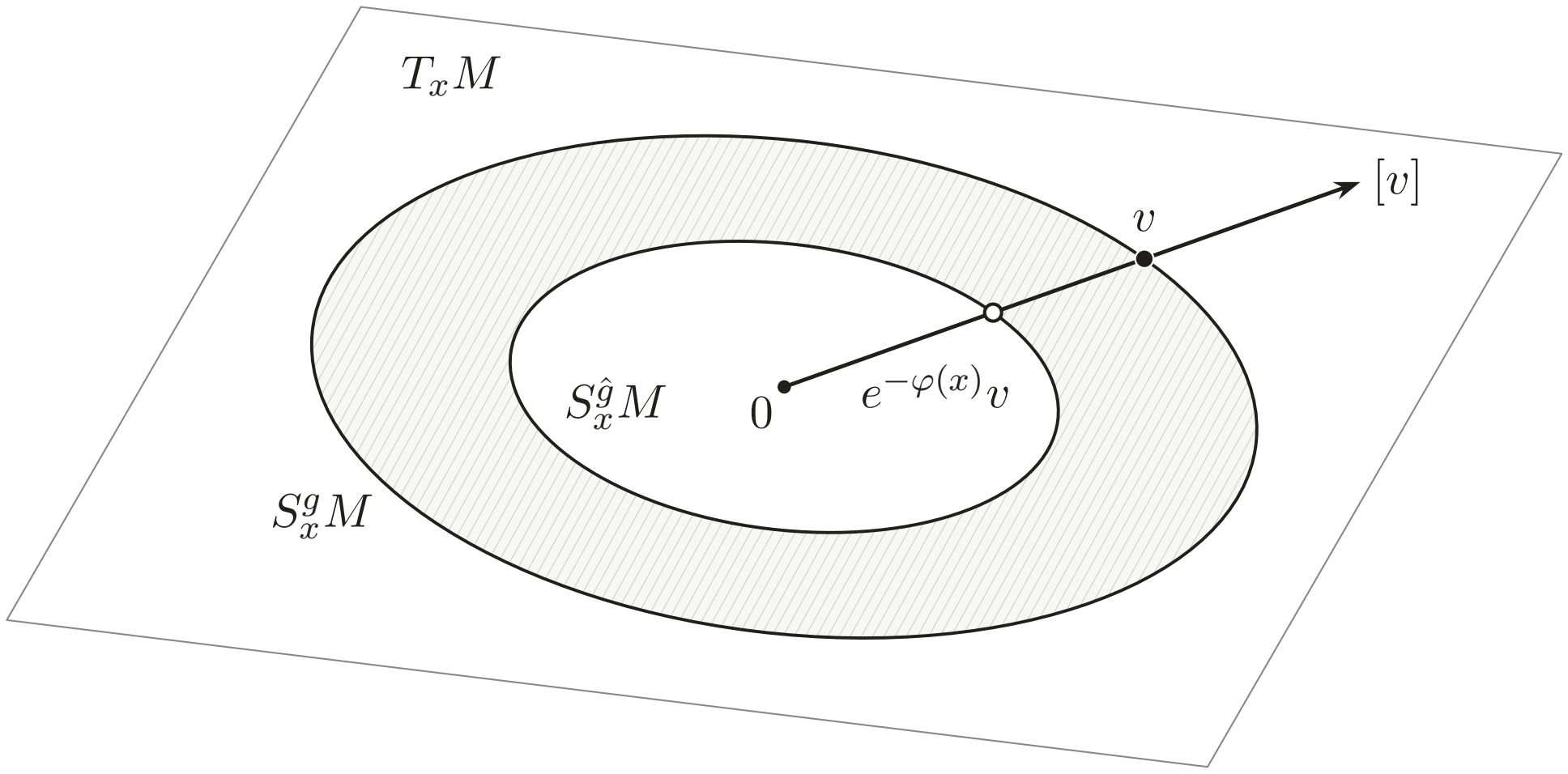
\begin{figure}[!htb]
\centering
\begingroup
\definecolor{ink}{HTML}{211F1C}
\definecolor{silk}{HTML}{F7F7F6}
\color{ink}
\begin{tikzpicture}[x=1bp,y=1bp,inner sep=.35bp,outer sep=0pt,
 line cap=round,line join=round,font=\fontsize{10.95}{12}\selectfont]
\draw[ink!53,line width=.39bp] (-180,-54)--(-98,88)--(180,54)--(98,-88)--cycle;
\node at (-77,72) {$T_xM$};
\begin{scope}[rotate=-7]
  \def\circles{(0,0) ellipse[x radius=110bp,y radius=57bp]
               (0,0) ellipse[x radius=63.8bp,y radius=33.06bp]}
  \fill[silk,even odd rule] \circles;
  \begin{scope}[even odd rule]
    \clip \circles;
    \foreach \a in {-158,-155.55,...,125}
      \draw[ink!23,line width=.165bp] (\a,-65)--++(52,130);
  \end{scope}
  \draw[ink,line width=.73bp] \circles;
  \coordinate (G) at ({110*cos(44)},{57*sin(44)});
  \coordinate (H) at ({63.8*cos(44)},{33.06*sin(44)});
  \draw[ink,line width=.91bp,-{Stealth[length=6bp,width=4.2bp]}]
      (0,0)--({110*1.6*cos(44)},{57*1.6*sin(44)}) node[right=2.4bp] {$[v]$};
\end{scope}
\fill[ink] (0,0) circle(1.55bp) node[below left=2.2bp] {$0$};
\filldraw[draw=white,fill=ink,line width=.43bp] (G) circle(2.12bp)
  node[above=6.1bp,text=ink] {$v$};
\filldraw[draw=ink,fill=white,line width=.77bp] (H) circle(1.97bp);
\node at (35,.2) {$e^{-\varphi(x)}v$};
\node at (-107,-30) {$S_x^gM$};
\node at (-39,-3.7) {$S_x^{\hat g}M$};
\end{tikzpicture}
\endgroup
\[
 \raymap g(x,v)=(x,[v])=\raymap{\hat g}\bigl(x,e^{-\varphi(x)}v\bigr).
\]
\caption[Oriented rays under a conformal change]{%
For $\hat g=e^{2\varphi}g$ with $\varphi(x)>0$, the oriented ray $[v]$
meets the inner unit circle at $e^{-\varphi(x)}v$ and the outer one at $v$.}
\label{fig:tangent-rays}
\end{figure}

Unit vectors change with the metric. To follow a direction through
a change of metric we keep its \textbf{oriented tangent ray} fixed
(Figure~\ref{fig:tangent-rays}).

\begin{definition}[Geodesic flow and oriented rays]\label{def:geodesic-flow}\label{def:tangent-rays}
For $z=(x,v)\in S^gM:=\{(x,v)\in TM:g_x(v,v)=1\}$, write $\gamma_z$
for the $g$-geodesic with initial vector $z$. Its lift defines the
\textbf{geodesic flow}
$\geoflow gt(z)=(\gamma_z(t),\dot\gamma_z(t))$. We use the
diffeomorphism
\[
 \raymap g:S^gM\longrightarrow\Rays,\qquad (x,v)\longmapsto(x,[v])
\]
to regard this flow as acting on the same bundle for all metrics.
Under this identification, the bundle projection $\pi(x,[v])=x$
and the reversal map $R(x,[v])=(x,[-v])$ are independent of $g$.
\end{definition}

\begin{definition}[Invariant measures]\label{def:invariant-measures}
We denote by $\Prob(S^gM)$ the space of Borel probability
measures on $S^gM$, endowed with the topology of weak convergence.
We compare measures for different metrics on $\Rays$ via
Definition~\ref{def:tangent-rays}. We write $m_j\weak m$ if
$\int G\,\dd m_j\to\int G\,\dd m$ for every $G\in C(\Rays,\R)$.
A measure $m\in\Prob(S^gM)$ is called
\begin{enumerate}[label=\textup{(\roman*)},leftmargin=*]
\item \emph{flow-invariant} if $(\geoflow gt)\push m=m$ for every $t\in\R$;
\item \emph{even} if $R\push m=m$.
\end{enumerate}
\end{definition}

\begin{definition}[Normalized geometric measures]\label{def:normalized}
For geometric measures, an overbar denotes normalization of a finite
nonzero positive measure to a probability measure. With $\Len g(\gamma)$
the length of $\gamma$, $\Ar g$ the area of $M$, $\Liouville g$
Liouville measure on $S^gM$ and $\theta$ the angle in a local
orthonormal frame, we have
\[
  \LengthProbElement{g,\gamma}=\frac{\LengthElement{g}}{\Len g(\gamma)},
  \qquad
  \AreaProbElement{g}=\frac{\areaform{g}}{\Ar g},\qquad
  \LiouvilleProb g=\frac{\Liouville g}{2\pi\Ar g},\qquad
  \dd\LiouvilleProb g=\AreaProbElement{g}\,\frac{\dd\theta}{2\pi}.
\]
Here $0<\Len g(\gamma)<\infty$. When the curve is clear, we write
$\LengthProbElement g$ for $\LengthProbElement{g,\gamma}$.
Arclength integrals count all passages at
self-intersections and all traversals of a repeated curve.
\end{definition}

\begin{definition}[Orbital measures]\label{def:orbital-measures}
A \textbf{primitive closed geodesic} traverses its orbit once.
Length variation is insensitive to orientation. We therefore record
both the measure of one traversal and its average over the two orientations.
For an oriented unit-speed closed geodesic $\gamma$ of length
$L=\Len g(\gamma)>0$, define the oriented and symmetrized orbital measures by
\[
 \posorbmeas\gamma:=\int_0^L\delta_{(\gamma(t),\dot\gamma(t))}\,\dd t,
 \qquad
 \orbmeas\gamma:=\frac{\posorbmeas\gamma+R\push\posorbmeas\gamma}{2},
\]
where $R\push$ denotes pushforward by $R$. Both measures have mass
$L$. Their probability normalizations are
\begin{equation}\label{eq:orbits}
 \posorb\gamma=\frac{\posorbmeas\gamma}{L},
 \qquad
 \symorb\gamma=\frac{\orbmeas\gamma}{L}
              =\frac{\posorb\gamma+R\push\posorb\gamma}{2}.
\end{equation}
Repetition leaves these probabilities unchanged. Mixtures of
different orbits and their weak limits give two closed convex sets
\begin{equation}\label{eq:hull}
\begin{aligned}
 \OrbitHull g
 &:=\overline{\operatorname{conv}}
 \{\symorb\gamma:\gamma\text{ is a primitive closed }g\text{-geodesic}\},\\
 \NondegOrbitHull g
 &:=\overline{\operatorname{conv}}
 \{\symorb\gamma:\gamma\text{ is a nondegenerate primitive closed }g\text{-geodesic}\}.
\end{aligned}
\end{equation}
Both closures are taken in the weak topology. For nondegeneracy, see
Definition~\ref{def:nondegenerate}.
\end{definition}

\begin{remark}\label{rem:weak-continuity}
The space $\Prob(\Rays)$ is compact and metrizable.
Under the identification in Definition~\ref{def:tangent-rays},
$C^2$ convergence of metrics gives $C^1$ convergence of the geodesic
flows on compact time intervals, by the geodesic equation.
Consequently, if $g_j\to g$ in $C^\infty$ and
$m_j\rightharpoonup m$, where each $m_j$ is even and
$\geoflow{g_j}t$-invariant, then $m$ is even and $\geoflow gt$-invariant.
Moreover, both $\LiouvilleProb g$ and $\AreaProbElement g$ depend
weakly continuously on $g$.
\end{remark}

The first variation in a conformal class will determine the
projection to $M$. To isolate what remains to be determined, we
collect all even invariant probabilities with that projection.

\begin{definition}[Invariant measures with prescribed projection]\label{def:area-lifts}
For each $g\in\Met^\infty(M)$, we define
\[
 \AreaLifts g:=\left\{\sigma\in\Prob(S^gM):
 \begin{array}{l}
 (\geoflow gt)\push\sigma=\sigma\quad\text{for all }t\in\R,\\
 R\push\sigma=\sigma,\quad\pi\push\sigma=\AreaProbElement g
 \end{array}\right\}.
\]
\end{definition}

\begin{remark}\label{rem:orbit-projection}
The Liouville probability measure $\LiouvilleProb g$ belongs
to $\AreaLifts g$. Every measure in $\OrbitHull g$ is even and
flow-invariant. Moreover, for every primitive closed $g$-geodesic
$\gamma$ and every $\varphi\in C(M,\R)$, we have
\begin{equation}\label{eq:arclength}
 \int_M\varphi\,\dd(\pi\push\symorb\gamma)
   =\int_\gamma\varphi\,\LengthProbElement g.
\end{equation}
Writing $L_j=\Len g(\gamma_j)$, we can equivalently express
\eqref{eq:prefix} as
\[
 \frac{\sum_{j=1}^N\posorbmeas{\gamma_j}}{\sum_{j=1}^N L_j}
 \weak\LiouvilleProb g .
\]
Since $R\push\LiouvilleProb g=\LiouvilleProb g$, the same convergence
holds with $\orbmeas{\gamma_j}$ in place of $\posorbmeas{\gamma_j}$.
\end{remark}

The distinction between the two cases of our proof concerns the
whole geodesic through a vector. The conjugate times need not
include the initial time.

\begin{definition}[Conjugate region]\label{def:conjugate-region}
For each $g\in\Met^\infty(M)$, we define
\[
 \begin{aligned}
 \Kset_g&:=\{z\in S^gM:\gamma_z\text{ has conjugate points}\},\\
 \Met^\infty_{\mathrm{CP}}(M)&:=\{g\in\Met^\infty(M):\Kset_g\ne\varnothing\},\\
 \Noc&:=\{g\in\Met^\infty(M):\Kset_g=\varnothing\}.
 \end{aligned}
\]
\end{definition}

\begin{remark}\label{rem:conjugate-open}
The set $\Kset_g$ is open and invariant under both the geodesic
flow and velocity reversal. Moreover, under the identification in
Definition~\ref{def:tangent-rays}, the set
\[
 \{(g,z)\in\Met^\infty(M)\times\Rays:z\in\Kset_g\}
\]
is open. In particular, $\Met^\infty_{\mathrm{CP}}(M)$ is open and
$\Noc$ is closed in $\Met^\infty(M)$.
Indeed, given two conjugate times, the solution of the scalar Jacobi
equation \eqref{eq:scalar-jacobi} with initial
data $(0,1)$ at the earlier time has a simple zero at the later one,
which persists by continuous dependence.
\end{remark}

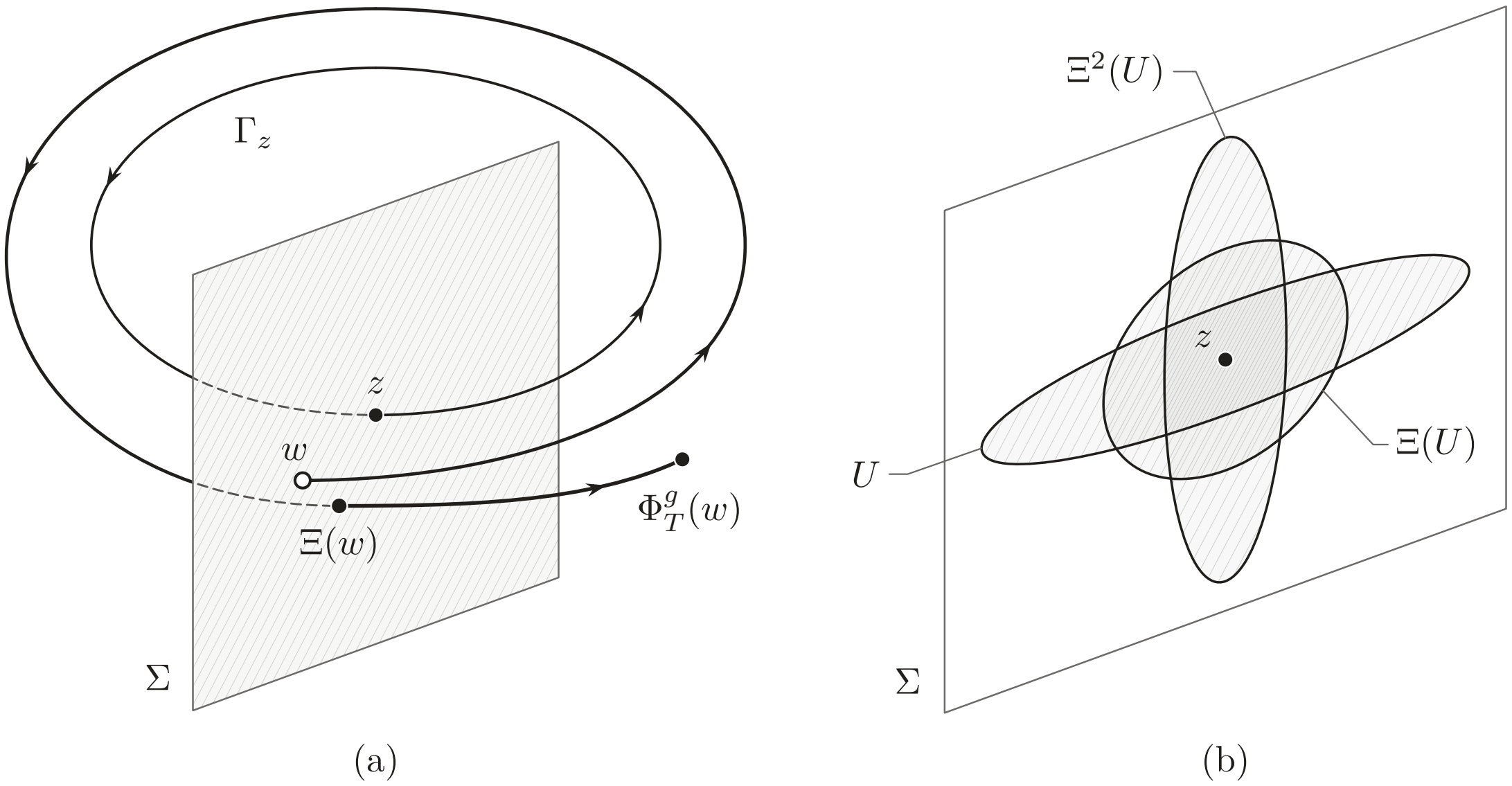
\begin{figure}[!htb]
\centering
\begingroup
\definecolor{ink}{HTML}{211F1C}
\definecolor{silk}{HTML}{F7F7F6}
\color{ink}
\begin{tikzpicture}[x=1bp,y=1bp,inner sep=.35bp,outer sep=0pt,
 line cap=round,line join=round,font=\fontsize{10}{12}\selectfont,
 along/.style={postaction={decorate},decoration={markings,
   mark=at position #1 with {\arrow{Stealth[length=5.4bp,width=3.55bp]}}}},
 hair/.style={ink!68,line width=.42bp},
 edge/.style={ink!66,line width=.47bp},
 hidden/.style={ink!77,line width=.55bp,dash pattern=on 2.65bp off 1.65bp},
 solidpt/.style={draw=white,fill=ink,line width=.44bp},
 hollow/.style={draw=ink,fill=white,line width=.77bp}]
\def\sectionA{(-49.5,-80)--(-49.5,38)--(49.5,74)--(49.5,-44)--cycle}
\def\periodicBack{(0,94)..controls(-43,94)and(-77,73)..(-77,46)
  ..controls(-77,20)and(-45,0)..(0,0)}
\def\periodicFront{(0,0)..controls(45,0)and(77,20)..(77,46)
  ..controls(77,73)and(43,94)..(0,94)}
\def\incoming{(0,110)..controls(-57,110)and(-100,81)..(-100,43)
  ..controls(-100,5)and(-62,-24.6)..(Q)}
\def\outgoing{(W)..controls(44,-17.7)and(100,5)..(100,46)
  ..controls(100,82)and(59,110)..(0,110)}
\coordinate (W) at (-19.8,-17.7);
\coordinate (Q) at (-9.9,-24.6);
\coordinate (P) at (83,-12);
\draw[ink,line width=.7bp,along=.42] \periodicBack;
\draw[ink,line width=.88bp,along=.43] \incoming;
\fill[silk] \sectionA;
\begin{scope}
 \clip \sectionA;
 \foreach \a in {-147,-144.4,...,65}
  \draw[ink!20,line width=.165bp] (\a,-86)--++(90,172);
 \draw[hidden] \periodicBack;
 \draw[hidden] \incoming;
\end{scope}
\draw[edge] \sectionA;
\draw[ink,line width=.7bp,along=.415] \periodicFront;
\draw[ink,line width=.88bp,along=.43] \outgoing;
\draw[ink,line width=1bp,along=.77] (Q)..controls(23,-24.6)and(58,-24)..(P);
\filldraw[solidpt] (0,0) circle(2.05bp);
\filldraw[hollow] (W) circle(2.07bp);
\filldraw[solidpt] (Q) circle(2.19bp);
\filldraw[solidpt] (P) circle(2.1bp);
\node at (0,8) {$z$};
\node at (-22,-10) {$w$};
\node at (-9.9,-35.2) {$\Xi(w)$};
\node at (85,-26) {$\Phi^g_T(w)$};
\node at (-33,76.5) {$\Gamma_z$};
\node at (-59,-71) {$\Sigma$};
\node at (0,-94) {(a)};
\begin{scope}[shift={(230,15)}]
 \def\sectionB{(-76,-95.636)--(-76,40.364)--(76,95.636)--(76,-40.364)--cycle}
 \draw[edge] \sectionB;
 \node at (-86,-87) {$\Sigma$};
 \foreach \a/\b/\phase in {66/15/0,33/30/1.1,16.5/60/2.2}{
    \def\oval{(0,0) ellipse[x radius=\a bp,y radius=\b bp]}
    \begin{scope}
      \path[clip] [yslant=.363636] \oval;
      \fill[ink,opacity=.028] (-77,-72) rectangle (77,72);
      \foreach \aoff in {-149,-145.7,...,74}
        \draw[ink!21,line width=.165bp] ({\aoff+\phase},-72)--++(76,144);
    \end{scope}
 }
 \begin{scope}[yslant=.363636]
  \foreach \a/\b in {66/15,33/30,16.5/60}
    \draw[ink,line width=.66bp] (0,0) ellipse[x radius=\a bp,y radius=\b bp];
 \end{scope}
 \draw[hair] (-66,-24)--(-86,-31)--(-91,-31) node[left=2bp,text=ink] {$U$};
 \draw[hair] (26.4,-8.4)--(40,-23)--(44,-23) node[right=1.7bp,text=ink] {$\Xi(U)$};
 \draw[hair] (0,60)--(-8,78)--(-14,78) node[left=2bp,text=ink] {$\Xi^2(U)$};
 \filldraw[solidpt] (0,0) circle(2.1bp);
 \node at (-6,5.6) {$z$};
 \node at (0,-109) {(b)};
\end{scope}
\end{tikzpicture}
\endgroup
\caption[Poincar\'e return map]{%
\textup{(a)} At time $T=\tau(z)$ the orbit of $w$ has already crossed
$\Sigma$ at $\ReturnMap(w)=\geoflow g{\tau(w)}(w)$.
\textup{(b)} In the local model $\ReturnMap(s,u)=(s/2,2u)$, the three ellipses
have equal area and common center $z$.}
\label{fig:returns}
\end{figure}

\begin{definition}[Poincar\'e return map]\label{def:poincare-return}
Let $z\in S^gM$ be a periodic vector of primitive period $T>0$,
and let $\Sigma\subset S^gM$ be a local disk transverse to the geodesic
flow at $z$. The Poincar\'e return map is defined by
\[
 \begin{aligned}
 \ReturnMap:U\subset\Sigma&\longrightarrow\Sigma,\\
 w&\longmapsto\geoflow g{\tau(w)}(w),
 \end{aligned}
\]
where $U$ is a sufficiently small neighborhood of $z$ in $\Sigma$ and
$\tau(w)$ is the unique return time near $T$ satisfying
$\geoflow g{\tau(w)}(w)\in\Sigma$. In particular, $\tau(z)=T$ and
$\ReturnMap(z)=z$, although $\geoflow gT(w)$ need not belong to
$\Sigma$ (Figure~\ref{fig:returns}).
\end{definition}

\begin{definition}[Nondegeneracy]\label{def:nondegenerate}
A periodic vector $z\in S^gM$ is called \emph{nondegenerate}
if its Poincar\'e return map $\ReturnMap$ at the primitive period
satisfies the equivalent conditions
\[
 1\notin\operatorname{Spec}(D_z\ReturnMap)
 \quad\Longleftrightarrow\quad
 \det(D_z\ReturnMap-I)\ne0.
\]
A closed geodesic is called nondegenerate if its corresponding periodic
vectors are nondegenerate. We denote the set of nondegenerate periodic
vectors by
\[
 \NondegPer g:=\{z\in S^gM:z\text{ is a nondegenerate periodic vector}\}.
\]
\end{definition}

\begin{remark}[Characterization by Jacobi fields]\label{rem:jacobi-return}
Let $\gamma$ be a unit-speed closed $g$-geodesic of primitive
period $T$, and let $N$ be a parallel unit normal vector field along
$\gamma$ on $\R$. Then $N(T)=\pm N(0)$, where the sign is determined
by the \emph{normal holonomy} of $\gamma$. The geodesic $\gamma$ is
degenerate if and only if the scalar Jacobi equation
\begin{equation}\label{eq:scalar-jacobi}
 j''(t)+K_g(\gamma(t))j(t)=0
\end{equation}
admits a nontrivial solution satisfying
\begin{equation}\label{eq:holonomy}
 (j(T),j'(T))=\pm(j(0),j'(0)),
\end{equation}
with the same sign as in $N(T)=\pm N(0)$. Moreover, nondegeneracy is preserved under velocity reversal.
Indeed, varying unit initial data gives arbitrary normal data
$(j(0),j'(0))$ and a constant tangential component. Modulo the
flow direction only the normal data remain. The derivative of
the variable return time contributes only in the flow direction,
so the return derivative on the quotient is the Jacobi evolution
followed by multiplication by the same sign. Thus, for
$z=(\gamma(0),\dot\gamma(0))$, we have $\det(D_z\ReturnMap-I)=0$
if and only if a nontrivial solution satisfies \eqref{eq:holonomy}.
Reversal conjugates the return to the inverse return, preserving
nondegeneracy.

\end{remark}

\begin{lemma}[Persistence of nondegenerate closed geodesics]\label{lem:persistence}
Let $g\in\Met^\infty(M)$ and let $\gamma$ be a nondegenerate
primitive closed $g$-geodesic. Then there exists a neighborhood
$\mathcal U$ of $g$ in $\Met^\infty(M)$ and a continuous family of
nondegenerate primitive closed $h$-geodesics $(\gamma_h)_{h\in\mathcal U}$,
with $\gamma_g=\gamma$, such that
\begin{enumerate}[label=\textup{(\roman*)},leftmargin=*]
\item The map $h\mapsto\Len h(\gamma_h)$ is continuous.
\item Under the identification in Definition~\ref{def:tangent-rays},
the maps
\[
 h\longmapsto\posorb{\gamma_h},\qquad h\longmapsto\symorb{\gamma_h}
\]
are continuous with respect to the weak topology on $\Prob(\Rays)$.
\end{enumerate}
\end{lemma}
\begin{proof}
\ProofPart{part:persistence-length}{Continuation and continuity of lengths}
Let $z_g\in\Rays$ be the initial ray of $\gamma$, set $T_g=\Len g(\gamma)$
and choose a transverse disk $\Sigma$ through $z_g$.
By transversality, for $h$ close to $g$ and $y\in\Sigma$ close to $z_g$
there is a unique return time $\tau_h(y)$ near $T_g$.
By Remark~\ref{rem:weak-continuity} and the implicit function theorem,
$\tau_h$ and $\ReturnMap_h(y)=\geoflow h{\tau_h(y)}(y)$ vary continuously
in $C^1$ with $h$.
In coordinates on $\Sigma$, the equation $\ReturnMap_h(y)-y=0$
has invertible derivative in $y$ at $(g,z_g)$. The implicit function
theorem with continuous parameter $h$ gives a unique nearby fixed
point $z_h$ depending continuously on $h$. The derivative stays
invertible and the period $T_h=\tau_h(z_h)$ varies continuously.

This period remains primitive. Otherwise for some $h_i\to g$ there
would be periods $0<T_i'\leq T_{h_i}/2$ of $z_{h_i}$. Transversality
excludes returns in a uniform short time, since a defining function
of $\Sigma$ is strictly monotone along all nearby flow lines there.
A subsequence of the periods would then converge to a period in
$(0,T_g/2]$ of $z_g$, a contradiction. The geodesic $\gamma_h$ with
initial ray $z_h$ thus has primitive length $T_h$.

\smallskip
\noindent\ProofPart{part:persistence-probabilities}{Weak continuity of orbital probabilities}
For every $f\in C(\Rays,\R)$,
\[
 \int_{\Rays} f\,\dd\posorb{\gamma_h}
 =\int_0^1 f(\geoflow h{sT_h}(z_h))\,\dd s .
\]
The integrand varies continuously with $h$ uniformly in $s$.
The same holds for $f\circ R$, so \eqref{eq:orbits} gives~\textup{(ii)}.
\end{proof}

\section{Conformal variations}\label{sec:selection}
As a first step towards establishing equidistribution in every
conformal class (Theorem~\ref{thm:main}), we address the distribution of
positions on $M$. Our goal is to construct, for generic metrics $g$
within every prescribed conformal class, a probability measure
$\sigma\in\NondegOrbitHull g$ whose projection onto $M$ is the
normalized area measure, i.e., $\pi\push\sigma=\AreaProbElement g$
(see Part~\ref{part:admissibility-open} of the proof of
Proposition~\ref{prop:admissibility} for the role of nondegeneracy).

Recall that in earlier joint work with Staffa~\cite{LiStaffa},
the first author introduced a multiparameter family of conformal metrics
$\hat g(s)=e^{2\sum_{k=1}^K s_k\varphi_k}g$ to compare arclength and
area averages for finitely many test functions simultaneously. By a
theorem of Chodosh and Mantoulidis (Theorem~\ref{thm:width-representation}),
each $p$-width can be represented as
$\Width p(\hat g(s))=\sum_{i=1}^N m_i\Len{\hat g(s)}(\gamma_i)$.
If the geodesics representing the $p$-width could be chosen smoothly
in $s$ with fixed multiplicities, the first variation formula would
immediately give
\[
 \frac{\partial}{\partial s_k}\Width p(\hat g(s))
 =\sum_{i=1}^N m_i\int_{\gamma_i}\varphi_k\,\LengthElement{\hat g(s)},
 \qquad k=1,\ldots,K.
\]
Thus, the gradient of the width would simultaneously encode the
arclength integrals of all $K$ test functions. However,
Theorem~\ref{thm:width-representation} provides no control over the
dependence of these geodesics on $s$. To establish a differentiation
formula for the widths, the argument in
\cite[Propositions~4.1 and~6.1]{LiStaffa} uses Smale's transversality
theorem to perturb the entire family in the ambient space of metrics,
potentially leaving the prescribed conformal class.

Our key observation is that, by the Hahn--Banach separation
theorem, it suffices to establish the one-sided estimate
\eqref{eq:witness} for a single test function at a time
(Remark~\ref{rem:one-sided-estimate}). This substantially reduces the
variational information needed from the widths. Subtracting the area
average of $\varphi$ with respect to $g$, we may assume that
$\int_M\varphi\,\AreaProbElement g=0$. If $\varphi\not\equiv0$,
the length of each fixed curve varies affinely along the conformal
path $\hat g(t)=(1+t\varphi)^2g$, whereas the area of $M$ increases
quadratically. Thus, for each sufficiently small $\delta>0$, the
Weyl law gives $\Width p(\hat g(\delta))>\Width p(g)$ for all
sufficiently large $p$. Representing the widths as critical values of smooth finite-dimensional
functions, we obtain the desired estimate by a mean-value-type argument (Lemma~\ref{lem:first}), without
differentiating the widths or perturbing the prescribed conformal path
(Proposition~\ref{prop:admissibility}). Then, a convex separation
argument yields the desired probability measure
(Proposition~\ref{prop:base}).

\subsection{Removing degeneracy by conformal perturbations}
To establish generic admissibility
(Proposition~\ref{prop:admissibility}), we need to find a nondegenerate
primitive closed geodesic satisfying the one-sided estimate
\eqref{eq:witness}. As we shall see in Section~\ref{sec:admissible-metrics},
the variational argument provides a closed geodesic satisfying the
desired inequality, but gives no guarantee of nondegeneracy. We therefore
seek a conformal perturbation of the metric that makes the selected
geodesic nondegenerate while preserving its arclength parametrization,
and hence its arclength average. We establish this result simultaneously
for finitely many closed geodesics, as will also be needed in
Section~\ref{sec:closing}.

\begin{lemma}[Simultaneous conformal perturbation]\label{lem:simultaneous}
Let $g\in\Met^\infty(M)$, and let $\gamma_1,\ldots,\gamma_N$
be geometrically distinct primitive closed $g$-geodesics. Then there
exists a function $\psi\in C^\infty(M,\R)$ such that the one-parameter
family of conformal metrics $\hat{g}(s):=e^{2s\psi^2}g$, $s\in\R$,
satisfies the following properties.
\begin{enumerate}[label=\textup{(\roman*)},leftmargin=*]
\item For every $s\in\R$, the metrics $\hat{g}(s)$ and $g$ agree to
first order along each $\gamma_i$. In particular, each $\gamma_i$
remains a primitive closed $\hat{g}(s)$-geodesic with its original
unit-speed para\-metri\-za\-tion.
\item For each $i=1,\ldots,N$, the set of degenerate parameters
\[
 \DegenerateParameters{\gamma_i}:=\{s\in\R:\gamma_i
 \text{ is degenerate with respect to }\hat{g}(s)\}
\]
is locally finite in $\R$.
\end{enumerate}
In particular, for every $C^\infty$-neighborhood $\mathcal U$ of $g$,
there exists $\delta>0$ such that, for every $0<|s|<\delta$, we have
$\hat{g}(s)\in\mathcal U$ and all the $\gamma_i$ are nondegenerate
with respect to $\hat{g}(s)$.
\end{lemma}
\begin{proof}
Following the conformal perturbation arguments in
\GroupedCitations{\cite[Lemma~4.1]{IrieDensity};
\cite[Proposition~4.5]{LiStaffa}; \cite[Lemma~4]{MNS};
\cite[Lemma~2.6, Step~1]{White}}, we construct a one-parameter family
of conformal metrics $\hat{g}(s)=e^{2\varphi_s}g$ using suitable bump
functions. The key is to preserve the first jet of the metric along
each $\gamma_i$, i.e., the metric coefficients and their first
derivatives, while varying the Gaussian curvature linearly with $s$
(see \eqref{eq:conformal-curvature}). Two periodic normal Jacobi
solutions for different parameters are orthogonal with respect to the weight measuring this change of
curvature. The same holds for antiperiodic solutions.

\medskip
\noindent\textbf{Step 1. Construction of the conformal perturbation.}
We first aim to perturb the metric independently along each
geodesic. To do so, we need to choose pairwise disjoint tubular
neighborhoods $U_i$ of embedded subarcs of $\gamma_i$, each meeting
no other part of the given geodesics
(Figure~\ref{fig:normal-perturbation}, left). Such a choice is possible
by the elementary fact in Riemannian geometry that geometrically
distinct primitive closed geodesics have only finitely many
intersections and self-intersections (see
\cite[Lemma~2]{Rademacher} for details). For each $i$, fix
$p_i\in\gamma_i\cap U_i$ and choose Fermi coordinates $(u,r)$ centered at $p_i$ on
$U_i$, where $u$ denotes the arclength parameter along $\gamma_i$
and $r$ the signed normal distance from the subarc
(Figure~\ref{fig:normal-perturbation}, right).
Let $\chi_i\in C_c^\infty(U_i)$ be a cutoff
function identically one near $p_i$. Define $\psi_i:M\to\R$ by
\[
 \psi_i(x)=
 \begin{cases}
 r(x)\chi_i(x),&x\in U_i,\\
 0,&x\notin U_i,
 \end{cases}
\]
and set $\psi:=\sum_{i=1}^N\psi_i\in C^\infty(M,\R)$.
By construction, $\psi=0$ along every $\gamma_i$, while
$|\dd\psi|_g=1$ near each $p_i$.

\begin{figure}[!hb]
\centering
\resizebox{\linewidth}{!}{\input{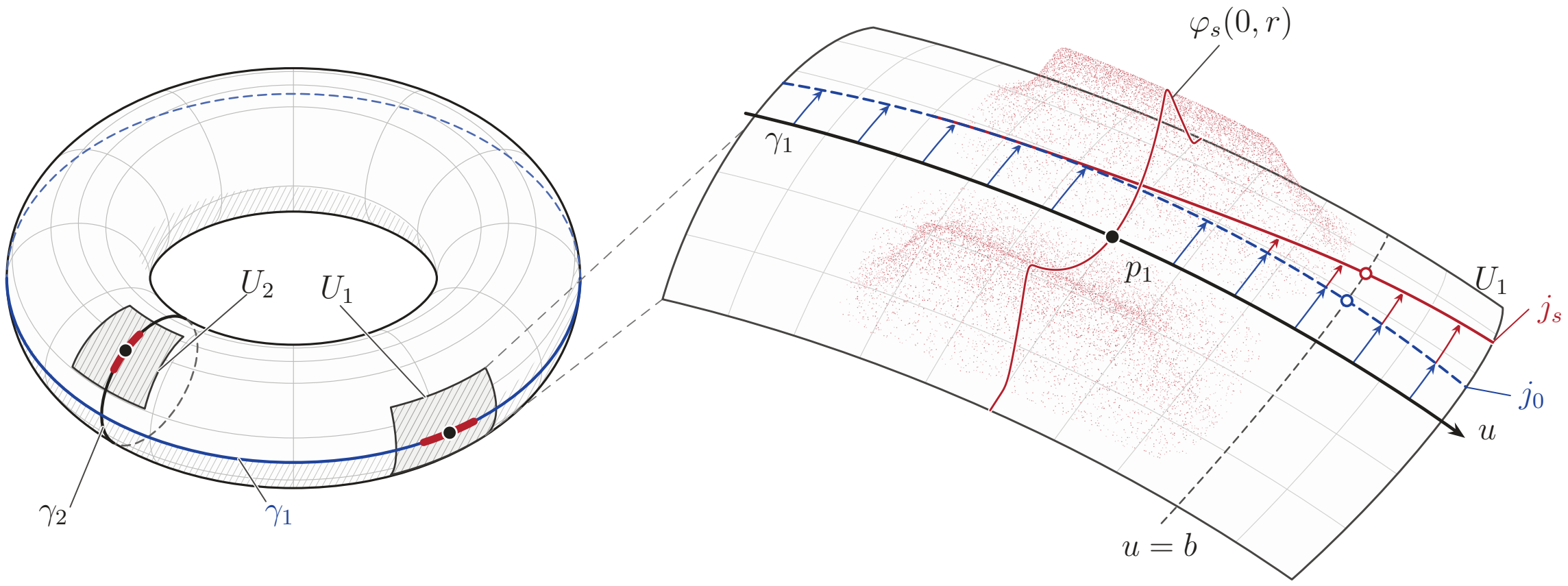}\unskip}
\caption[Conformal perturbation and normal Jacobi fields]{%
The metric $\hat g(s)=e^{2s\psi^2}g$ preserves both geodesics
and changes curvature by $-2s$ on the red subarcs (see
\eqref{eq:conformal-curvature}). Red dots trace $\varphi_s=s\psi^2$ over
$U_1$. Here the solutions $j_0$ (dashed blue) and $j_s$ (solid red) of
\eqref{eq:perturbed-jacobi} have identical initial data but differ at
$u=b$ (open circles).}
\label{fig:normal-perturbation}
\end{figure}

\medskip
\noindent\textbf{Step 2. Variation of the Gaussian curvature.}
Take $\hat{g}(s):=e^{2\varphi_s}g$, where $\varphi_s:=s\psi^2$ and
$s\in\R$. Since $\psi=0$ along each $\gamma_i$, we have $\varphi_s=0$
and $\dd\varphi_s=2s\psi\,\dd\psi=0$ there. In local coordinates,
\[
 \partial_c\hat{g}(s)_{ab}
 =e^{2\varphi_s}\bigl(2g_{ab}\partial_c\varphi_s+\partial_c g_{ab}\bigr).
\]
Thus $\hat{g}(s)$ and $g$ agree to first order along each $\gamma_i$,
which proves~(i). Their Levi-Civita connections therefore agree along each
$\gamma_i$, and hence each $\gamma_i$ remains a primitive closed
$\hat{g}(s)$-geodesic with its original unit-speed parametrization. Moreover,
parallel transport along each $\gamma_i$ remains unchanged, and hence
its normal holonomy (Remark~\ref{rem:jacobi-return}) is
independent of $s$.

The advantage of this conformal perturbation is that the
Gaussian curvature varies linearly with $s$ along each $\gamma_i$.
Indeed, writing $\Delta_g=\operatorname{div}_g\nabla_g$, we obtain
\begin{equation}\label{eq:conformal-curvature}
 \begin{aligned}
 K_{\hat{g}(s)}&=e^{-2\varphi_s}(K_g-\Delta_g\varphi_s)\\
 &=K_g-s\Delta_g(\psi^2) &&(\varphi_s=0)\\
 &=K_g-2s\bigl(\psi\Delta_g\psi+|\dd\psi|_g^2\bigr)\\
 &=K_g-2s|\dd\psi|_g^2 &&(\psi=0).
 \end{aligned}
\end{equation}
In particular, $K_{\hat{g}(s)}=K_g-2s$ on a subarc of each $\gamma_i$ by
Step~1 (see the red subarcs in Figure~\ref{fig:normal-perturbation}).

\medskip
\noindent\textbf{Step 3. Local finiteness of degenerate parameters.}
Fix $\gamma_i$ of primitive period $T_i$. To prove~(ii), we
first rewrite the Jacobi equation as a generalized eigenvalue problem.
Indeed, along $\gamma_i$, we have
\[
 \begin{aligned}
 0&=j_s''+K_{\hat{g}(s)}j_s\\
 &=j_s''+(K_g-2s|\dd\psi|_g^2)j_s
 &&\text{by \eqref{eq:conformal-curvature}}\\
 &=\underbrace{\left(\frac{\dd^2}{\dd u^2}+K_g\circ\gamma_i\right)}_{=:L_i}j_s
 -\underbrace{2s}_{=:\lambda_s}|\dd\psi|_g^2j_s.
 \end{aligned}
\]
By Remark~\ref{rem:jacobi-return}, $s\in\DegenerateParameters{\gamma_i}$
if and only if $\lambda_s$ is a generalized eigenvalue of the following
boundary value problem
\begin{equation}\label{eq:perturbed-jacobi}
 \left\{
 \begin{aligned}
 L_i j_s&=\lambda_s|\dd\psi|_g^2j_s
 &&\text{(Jacobi equation)},\\[5pt]
 (j_s(T_i),j_s'(T_i))&=\pm(j_s(0),j_s'(0))
 &&\text{(boundary condition)},
 \end{aligned}
 \right.
\end{equation}
where the sign is determined by the normal holonomy of $\gamma_i$ and
is independent of $s$ by Step~2.

Suppose distinct degenerate parameters $s_k$ tend to $s$, with
$s_k\ne s$. Choose real solutions $j_k$ at $s_k$ with
$j_k(0)^2+j_k'(0)^2=1$. Passing to a subsequence, the initial data
converge, so $j_k\to j$ in $C^1([0,T_i])$ for a nonzero solution
at $s$ with the same boundary condition. Either sign in
\eqref{eq:perturbed-jacobi} makes the Wronskian agree at the two ends.
Hence
\[
 0=[jj_k'-j'j_k]_0^{T_i}
   =2(s_k-s)\int_0^{T_i}|\dd\psi|_g^2\,j j_k\,\dd u .
\]
Divide by $s_k-s$ and pass to the limit. Then
$\int_0^{T_i}|\dd\psi|_g^2j^2\,\dd u=0$, so $j$ vanishes on the
subarc where $|\dd\psi|_g=1$. This contradicts uniqueness for the
Jacobi equation and proves~(ii). The final assertion follows by
local finiteness for the finitely many curves and
$\hat g(s)\to g$ in $C^\infty$ as $s\to0$.
\end{proof}

\subsection{The volume spectrum}\label{sec:widths}

The Laplace--Beltrami operator
$\Delta_g=\operatorname{div}_g\nabla_g$, which arose naturally in the
conformal variation of Gaussian curvature in \eqref{eq:conformal-curvature},
also plays a fundamental role in spectral geometry. Recall that the
eigenvalues $0=\lambda_1(g)<\lambda_2(g)\leq\cdots$ of $-\Delta_g$
admit the classical min-max characterization
\[
 \lambda_p(g)=
 \inf_{\substack{V\subset W^{1,2}(M)\\ \dim V=p}}
 \ \sup_{f\in V\setminus\{0\}}
 \underbrace{\frac{\displaystyle\int_M|\dd f|_g^2\,\areaform g}
                  {\displaystyle\int_M f^2\,\areaform g}}_{\text{Rayleigh quotient}}.
\]
The volume spectrum is a nonlinear geometric analogue of this construction
\GroupedCitations{\cite[\S~0]{GromovSpectrum}; \cite[\S~8]{GromovWaists};
\cite[\S~3]{GuthCup}; \cite[pp.~\mbox{933--934}]{LMN}}, in which the
Rayleigh quotient is replaced by the length functional on one-cycles
and the finite-dimensional subspaces by topologically nontrivial
families of cycles, called $p$-sweepouts.
Let $\Boundaries$ be the component
of zero in the space of integral one-cycles modulo two with the
flat topology. It consists of boundaries. By the Almgren isomorphism
\GroupedCitations{\cite{Almgren}; \cite[Remark~5.4]{MNcycles}},
$\pi_1(\Boundaries,0)\simeq H_2(M;\mathbb Z_2)=\mathbb Z_2$.
Write $\SweepClass$ for the unique nonzero class in
$H^1(\Boundaries;\mathbb Z_2)$. Intuitively, $\SweepClass$ detects
whether a loop of cycles sweeps out $M$ modulo two. The cup-product
condition of Lusternik--Schnirelmann type below plays a role analogous
to the dimension constraint in the classical min-max characterization.

\begin{definition}[Sweepouts and widths {\GroupedCitations{\cite[\S~4]{MNricci}; \cite[\S~2.1]{CM}}}]\label{def:sweepout}\label{def:width}
For $p\ge1$, a $p$-sweepout is a flat-continuous map
$\Psi:X\to\Boundaries$ from a finite cubical subcomplex of a
subdivided cube satisfying
\[
 \Psi^*(\SweepClass^p)=(\Psi^*\SweepClass)^p\ne0
 \quad\text{in }H^p(X;\mathbb Z_2),
\]
where the power denotes the $p$-fold cup product. It is admissible if
there is no concentration of mass, that is,
\[
 \lim_{r\downarrow0}\ \sup_{x\in X,\,y\in M}
             \|\Psi(x)\|_g(B_g(y,r))=0.
\]
Here $\|C\|_g$ is the mass measure of $C$ and $\Mass g(C)$ its
total mass. We define the $p$-width by
\[
 \Width p(g):=\inf_{(X,\Psi)}\ \sup_{x\in X}\Mass g(\Psi(x)),
\]
over all admissible $p$-sweepouts and parameter spaces.
The sequence $(\Width p(g))_{p\ge1}$ is the volume spectrum.
\end{definition}

The analogy with the Laplace spectrum extends to the asymptotic
behavior of the $p$-widths, as expressed by the following Weyl law.
Both results below hold also for nonorientable surfaces.

\begin{theorem}[Representation of $p$-widths and the Weyl law]\label{thm:weyl}\label{thm:width-representation}
Let $g\in\Met^\infty(M)$. For each $p\geq1$, there exist
finitely many distinct primitive closed $g$-geodesics
$\{\gamma_{p,i}\}_{i=1}^{N_p}$ and positive integers
$\{m_{p,i}\}_{i=1}^{N_p}$ such that
\begin{equation}\label{eq:weyl}
 \begin{aligned}
  \Width p(g)
  &=\sum_{i=1}^{N_p}m_{p,i}\Len g(\gamma_{p,i})
  &&\text{\normalfont\cite[Theorem~1.2]{CM}}\\[6pt]
  &\sim c\sqrt{p\Ar g}
  &&\text{\normalfont\cite[Theorem~1.1]{LMN}}
 \end{aligned}
\end{equation}
as $p\to\infty$, where $c>0$ is a universal constant.
\end{theorem}

For higher-codimensional extensions of the Weyl law, see
\GroupedCitations{\cite{GL}; \cite{Staffa}; \cite{Wu}}.

\begin{theorem}[Continuity of widths {\cite[Lemma~2.4]{CM}}]\label{thm:widths}
For each positive integer $p$, the map $g\mapsto\Width p(g)$ on
$\Met^\infty(M)$ is continuous in the $C^0$ topology.
\end{theorem}

\subsection{Selecting a geodesic}\label{sec:admissible-metrics}
In Lemma~\ref{lem:simultaneous}, we exploited the second
derivatives of the conformal factor to perturb the Gaussian curvature
while preserving the given geodesics. Here we exploit its values to
compare area and arclength averages. We first specify the one-sided estimate
we seek for a single closed geodesic.

\begin{definition}[Admissible metrics]\label{def:test-open}
Let $\varphi\in C^\infty(M,\R)$ and $\varepsilon>0$. We say that
a metric $g\in\Met^\infty(M)$ is \emph{$(\varphi,\varepsilon)$-admissible}
if there exists a nondegenerate primitive closed $g$-geodesic $\gamma$
such that
\begin{equation}\label{eq:witness}
 \int_M\varphi\,\AreaProbElement g
   -\int_\gamma\varphi\,\LengthProbElement g<\varepsilon.
\end{equation}
We denote the set of all such metrics by $\AdmissibleSet{\varphi}{\varepsilon}$.
Fix a countable family $\{\varphi_j\}_{j\ge1}\subset C^\infty(M,\R)$
uniformly dense in $C(M,\R)$. We define the set of \emph{admissible metrics} by
\begin{equation}\label{eq:base-set}
 \BaseSet:=\bigcap_{j,n\ge1}\AdmissibleSet{\varphi_j}{1/n}.
\end{equation}
\end{definition}

\begin{remark}\label{rem:one-sided-estimate}
The motivation for the one-sided estimate \eqref{eq:witness}
comes from Proposition~\ref{prop:base}, where we seek to construct a
probability measure $\sigma\in\NondegOrbitHull g$ such that
$\pi\push\sigma=\AreaProbElement g$. Indeed, if no such measure existed,
the Hahn--Banach separation theorem would yield a function
$\varphi\in C(M,\R)$ satisfying
\[
 \int_M\varphi\,\AreaProbElement g
 >
 \sup_\gamma \int_\gamma\varphi\,\LengthProbElement g,
\]
where the supremum is taken over all nondegenerate primitive closed
$g$-geodesics. For $g\in\BaseSet$, the one-sided estimate
\eqref{eq:witness}, together with the uniform density of
$\{\varphi_j\}_{j\geq1}$, rules out precisely this strict inequality.
See the proof of Proposition~\ref{prop:base} for details.
\end{remark}

The following proposition establishes the genericity of
admissible metrics both in the space of all smooth Riemannian metrics
and within every prescribed conformal class.

\begin{proposition}[Generic admissibility]\label{prop:admissibility}
The following hold.
\begin{enumerate}[label=\textup{(\roman*)},leftmargin=*,beginpenalty=10000,midpenalty=10000]
\item $\BaseSet$ is a dense $G_\delta$ subset of $\Met^\infty(M)$.
\item\label{item:generic-class} For every $\ConfClass{g}\in\Conf(M)$, the intersection
$\BaseSet\cap\ConfClass{g}$ is a dense $G_\delta$ subset of $\ConfClass{g}$.
\end{enumerate}
\end{proposition}

\begin{proof}[\proofname.]
By \eqref{eq:base-set}, we have
\[
\begin{aligned}
 \BaseSet
 &=\bigcap_{j,n\ge1}\AdmissibleSet{\varphi_j}{1/n},\\[4pt]
 \BaseSet\cap\ConfClass{g}
 &=\bigcap_{j,n\ge1}\bigl(\AdmissibleSet{\varphi_j}{1/n}\cap\ConfClass{g}\bigr).
\end{aligned}
\]
Since both spaces are Baire (Section~\ref{sec:metrics}),
it suffices to prove that, for every $\varphi\in C^\infty(M,\R)$
and every $\varepsilon>0$, the set $\AdmissibleSet{\varphi}{\varepsilon}$
is open in $\Met^\infty(M)$ and its intersection with every prescribed
conformal class is dense in that class.
Indeed, relative openness follows from openness in the
ambient space, while density within every conformal class implies
density in the ambient space.

\smallskip
\noindent\ProofPart{part:admissibility-open}{Openness in the ambient space}
Let $g\in\AdmissibleSet{\varphi}{\varepsilon}$. We shall show
that there exists an open neighborhood $\mathcal U$ of $g$ in
$\Met^\infty(M)$ such that
$g\in\mathcal U\subseteq\AdmissibleSet{\varphi}{\varepsilon}$.
By Definition~\ref{def:test-open}, there exists a nondegenerate
primitive closed $g$-geodesic $\gamma_g$ satisfying
the one-sided estimate \eqref{eq:witness}.
By Lemma~\ref{lem:persistence}, there exists an open neighborhood
$\mathcal U$ of $g$ in $\Met^\infty(M)$ and a continuous family of
nondegenerate primitive closed $h$-geodesics $(\gamma_h)_{h\in\mathcal U}$ extending $\gamma_g$.
To see that \eqref{eq:witness} persists, let
$(g_i)_{i\geq1}\subset\mathcal U$ be any sequence such that
$g_i\xrightarrow{C^\infty}g$. By \eqref{eq:arclength} and Lemma~\ref{lem:persistence}(ii),
we have $\lim_{i\to\infty}\int_{\gamma_{g_i}}\varphi\,\LengthProbElement{g_i}
=\int_{\gamma_g}\varphi\,\LengthProbElement g$.
We also have $\lim_{i\to\infty}\int_M\varphi\,\AreaProbElement{g_i}
=\int_M\varphi\,\AreaProbElement g$ by the smooth dependence of the
area element on the metric. Since the inequality in \eqref{eq:witness}
is strict, it continues to hold for $\gamma_h$ whenever $h$ is
sufficiently close to $g$. Hence, after shrinking $\mathcal U$ if
necessary, we obtain $\mathcal U\subseteq\AdmissibleSet{\varphi}{\varepsilon}$,
proving openness.

\smallskip
\noindent\ProofPart{part:admissibility-dense}{Density in a prescribed conformal class}
Fix $g\in\Met^\infty(M)$ and let $U$ be an arbitrary
relatively open neighborhood of $g$ in $\ConfClass g$. We want to show
that $U\cap\AdmissibleSet{\varphi}{\varepsilon}\neq\varnothing$.
That means we seek a metric in $U$ admitting a nondegenerate
primitive closed geodesic satisfying
the one-sided estimate \eqref{eq:witness}.
Since both measures in \eqref{eq:witness} are probability measures,
subtracting a constant from $\varphi$ leaves the difference of the
two averages unchanged. We may therefore assume that
$\int_M\varphi\,\AreaProbElement g=0$. If $\varphi\equiv0$, we simply
take any primitive closed $g$-geodesic given by
Theorem~\ref{thm:width-representation} and apply
Lemma~\ref{lem:simultaneous} to make it nondegenerate within $U$.
Henceforth we assume that $\varphi\not\equiv0$.

Consider the conformal variation $\hat g(t)=(1+t\varphi)^2g$.
Choose $\delta>0$ sufficiently small that, for every $t\in[0,\delta]$,
we have $1+t\varphi>0$, $\hat g(t)\in U$ and
\[
 \left|\int_M\varphi\,\AreaProbElement{\hat g(t)}\right|
 <\frac{\varepsilon}{2}.
\]
The advantage of this choice of conformal variation is that the
length of any fixed curve $\gamma$ varies affinely with $t$, whereas
the area of $M$ increases quadratically. Indeed, since $\varphi$ has
zero area average with respect to $g$, we have
\begin{equation}\label{eq:length-area}
 \begin{aligned}
 \Len{\hat g(t)}(\gamma)
 &=\Len g(\gamma)+t\int_\gamma\varphi\,\LengthElement g,\\
 \Ar{\hat g(t)}
 &=\Ar g+t^2\int_M\varphi^2\,\areaform g.
 \end{aligned}
\end{equation}
Set $\mathrm{F}_p(t):=\Width p(\hat g(t))$. Applying the Weyl law
(Theorem~\ref{thm:weyl}) at the two endpoints of the conformal path
(Figure~\ref{fig:width-endpoints}), we obtain
\[
 \lim_{p\to\infty}\frac{\mathrm{F}_p(\delta)}{\mathrm{F}_p(0)}
 =\sqrt{\frac{\Ar{\hat g(\delta)}}{\Ar g}}>1.
\]
We may therefore fix $p$
sufficiently large that $\mathrm{F}_p(\delta)>\mathrm{F}_p(0)$.
By Theorem~\ref{thm:widths}, $\mathrm{F}_p$ is continuous on
$[0,\delta]$. If it were differentiable on $(0,\delta)$, the mean
value theorem would give $\mathrm{F}_p'(t)>0$ for some
$t\in(0,\delta)$. Lemma~\ref{lem:first} will serve a similar
purpose below.

\begin{figure}[!htb]
\centering
\begingroup
\definecolor{ink}{HTML}{211F1C}
\definecolor{lapis}{HTML}{1F449C}
\definecolor{carmine}{HTML}{B4202C}
\color{ink}
\begin{tikzpicture}[x=1bp,y=1bp,
  font=\fontsize{10.95}{12}\selectfont,inner sep=.35bp,outer sep=0pt,
  line join=round,line cap=round,
  dot/.style={draw=white,fill=#1,line width=.49bp},
  guide/.style={ink!65,line width=.42bp,dash pattern=on 2.7bp off 2bp},
  hair/.style={ink!53,line width=.42bp},
  vector/.style={-{Stealth[length=5bp,width=3.5bp]},line width=.78bp}]
\coordinate (O) at (0,0);
\coordinate (P) at (68,0);
\coordinate (Q) at (68,57);
\def\ball{(0,0) circle[radius=68bp]}
\fill[ink!1.25] \ball;
\begin{scope}
 \clip \ball;
 \begin{scope}[even odd rule]
  \clip (-70,-70) rectangle (70,70) (-3,15) circle[radius=69bp];
  \foreach \h in {-147,-144.7,...,70}
    \draw[ink!24,line width=.165bp] (\h,-70)--++(75,142);
 \end{scope}
 \draw[ink!29,line width=.295bp] (-13.665,66.613)
   .. controls (-12.936,66.762) and (-12.201,66.874) .. (-11.458,66.948)
   .. controls (-10.716,67.022) and (-9.967,67.058) .. (-9.214,67.057)
   .. controls (-8.46,67.056) and (-7.701,67.016) .. (-6.938,66.939)
   .. controls (-6.175,66.862) and (-5.408,66.747) .. (-4.638,66.595)
   .. controls (-3.869,66.443) and (-3.096,66.253) .. (-2.323,66.026)
   .. controls (-1.55,65.799) and (-0.775,65.534) .. (0,65.233);
 \draw[ink!29,line width=.295bp] (-44.602,51.329)
   .. controls (-42.622,53.049) and (-40.523,54.632) .. (-38.32,56.064)
   .. controls (-36.117,57.496) and (-33.812,58.778) .. (-31.422,59.899)
   .. controls (-29.032,61.019) and (-26.558,61.979) .. (-24.019,62.771)
   .. controls (-21.481,63.562) and (-18.877,64.185) .. (-16.23,64.635)
   .. controls (-13.584,65.084) and (-10.893,65.36) .. (-8.181,65.46)
   .. controls (-5.469,65.56) and (-2.734,65.484) .. (0,65.233);
 \draw[ink!29,line width=.295bp] (-44.602,-51.329)
   .. controls (-50.796,-45.947) and (-55.801,-39.203) .. (-59.234,-31.616)
   .. controls (-62.667,-24.029) and (-64.524,-15.605) .. (-64.663,-6.992)
   .. controls (-64.802,1.622) and (-63.223,10.418) .. (-60.046,18.719)
   .. controls (-56.869,27.021) and (-52.098,34.822) .. (-46.1,41.522)
   .. controls (-40.101,48.222) and (-32.88,53.816) .. (-24.991,57.873)
   .. controls (-17.103,61.931) and (-8.553,64.449) .. (0,65.233);
 \draw[ink!29,line width=.295bp] (-13.665,-66.613)
   .. controls (-19.492,-65.417) and (-24.813,-61.775) .. (-29.069,-56.069)
   .. controls (-33.325,-50.362) and (-36.51,-42.599) .. (-38.289,-33.595)
   .. controls (-40.068,-24.591) and (-40.439,-14.36) .. (-39.363,-3.974)
   .. controls (-38.286,6.411) and (-35.764,16.935) .. (-32.062,26.492)
   .. controls (-28.359,36.05) and (-23.481,44.627) .. (-17.939,51.323)
   .. controls (-12.398,58.019) and (-6.201,62.823) .. (0,65.233);
 \draw[ink!29,line width=.295bp] (0,-68)
   .. controls (0,-68) and (0,-65.386) .. (0,-60.444)
   .. controls (0,-55.502) and (0,-48.241) .. (0,-39.456)
   .. controls (0,-30.67) and (0,-20.375) .. (0,-9.699)
   .. controls (0,0.978) and (0,12.018) .. (0,22.213)
   .. controls (0,32.409) and (0,41.741) .. (0,49.189)
   .. controls (0,56.637) and (0,62.188) .. (0,65.233);
 \draw[ink!29,line width=.295bp] (44.602,-51.329)
   .. controls (50.796,-45.947) and (55.801,-39.203) .. (59.234,-31.616)
   .. controls (62.667,-24.029) and (64.524,-15.605) .. (64.663,-6.992)
   .. controls (64.802,1.622) and (63.223,10.418) .. (60.046,18.719)
   .. controls (56.869,27.021) and (52.098,34.822) .. (46.1,41.522)
   .. controls (40.101,48.222) and (32.88,53.816) .. (24.991,57.873)
   .. controls (17.103,61.931) and (8.553,64.449) .. (0,65.233);
 \draw[ink!29,line width=.295bp] (44.602,51.329)
   .. controls (42.622,53.049) and (40.523,54.632) .. (38.32,56.064)
   .. controls (36.117,57.496) and (33.812,58.778) .. (31.422,59.899)
   .. controls (29.032,61.019) and (26.558,61.979) .. (24.019,62.771)
   .. controls (21.481,63.562) and (18.877,64.185) .. (16.23,64.635)
   .. controls (13.584,65.084) and (10.893,65.36) .. (8.181,65.46)
   .. controls (5.469,65.56) and (2.734,65.484) .. (0,65.233);
 \draw[ink!29,line width=.295bp] (13.665,66.613)
   .. controls (12.936,66.762) and (12.201,66.874) .. (11.458,66.948)
   .. controls (10.716,67.022) and (9.967,67.058) .. (9.214,67.057)
   .. controls (8.46,67.056) and (7.701,67.016) .. (6.938,66.939)
   .. controls (6.175,66.862) and (5.408,66.747) .. (4.638,66.595)
   .. controls (3.869,66.443) and (3.096,66.253) .. (2.323,66.026)
   .. controls (1.55,65.799) and (0.775,65.534) .. (0,65.233);
 \draw[ink!30,line width=.305bp] (-55.253,-39.638)
   .. controls (-54.116,-41.222) and (-52.118,-42.757) .. (-49.351,-44.172)
   .. controls (-46.584,-45.587) and (-43.048,-46.882) .. (-38.905,-47.997)
   .. controls (-34.761,-49.113) and (-30.012,-50.048) .. (-24.875,-50.762)
   .. controls (-19.737,-51.475) and (-14.213,-51.965) .. (-8.554,-52.211)
   .. controls (-2.896,-52.456) and (2.896,-52.456) .. (8.554,-52.211)
   .. controls (14.213,-51.965) and (19.737,-51.475) .. (24.875,-50.762)
   .. controls (30.012,-50.048) and (34.761,-49.113) .. (38.905,-47.997)
   .. controls (43.048,-46.882) and (46.584,-45.587) .. (49.351,-44.172)
   .. controls (52.118,-42.757) and (54.116,-41.222) .. (55.253,-39.638);
 \draw[ink!52,line width=.44bp] (-68,0)
   .. controls (-68,-2.234) and (-66.605,-4.467) .. (-63.899,-6.567)
   .. controls (-61.193,-8.666) and (-57.177,-10.63) .. (-52.091,-12.341)
   .. controls (-47.005,-14.052) and (-40.852,-15.51) .. (-34,-16.627)
   .. controls (-27.148,-17.744) and (-19.6,-18.52) .. (-11.808,-18.908)
   .. controls (-4.016,-19.295) and (4.016,-19.295) .. (11.808,-18.908)
   .. controls (19.6,-18.52) and (27.148,-17.744) .. (34,-16.627)
   .. controls (40.852,-15.51) and (47.005,-14.052) .. (52.091,-12.341)
   .. controls (57.177,-10.63) and (61.193,-8.666) .. (63.899,-6.567)
   .. controls (66.605,-4.467) and (68,-2.234) .. (68,0);
 \draw[ink!50,line width=.37bp,dash pattern=on 2.7bp off 2.2bp] (68,0)
   .. controls (68,2.234) and (66.605,4.467) .. (63.899,6.567)
   .. controls (61.193,8.666) and (57.177,10.63) .. (52.091,12.341)
   .. controls (47.005,14.052) and (40.852,15.51) .. (34,16.627)
   .. controls (27.148,17.744) and (19.6,18.52) .. (11.808,18.908)
   .. controls (4.016,19.295) and (-4.016,19.295) .. (-11.808,18.908)
   .. controls (-19.6,18.52) and (-27.148,17.744) .. (-34,16.627)
   .. controls (-40.852,15.51) and (-47.005,14.052) .. (-52.091,12.341)
   .. controls (-57.177,10.63) and (-61.193,8.666) .. (-63.899,6.567)
   .. controls (-66.605,4.467) and (-68,2.234) .. (-68,0);
 \draw[ink!30,line width=.305bp] (-20.753,64.756)
   .. controls (-23.859,63.76) and (-26.044,62.538) .. (-27.035,61.242)
   .. controls (-28.027,59.945) and (-27.822,58.577) .. (-26.448,57.309)
   .. controls (-25.074,56.041) and (-22.532,54.875) .. (-19.141,53.957)
   .. controls (-15.75,53.039) and (-11.517,52.371) .. (-6.971,52.037)
   .. controls (-2.425,51.702) and (2.425,51.702) .. (6.971,52.037)
   .. controls (11.517,52.371) and (15.75,53.039) .. (19.141,53.957)
   .. controls (22.532,54.875) and (25.074,56.041) .. (26.448,57.309)
   .. controls (27.822,58.577) and (28.027,59.945) .. (27.035,61.242)
   .. controls (26.044,62.538) and (23.859,63.76) .. (20.753,64.756);
\end{scope}
\draw[ink,line width=.74bp] \ball;
\draw[ink!65,line width=.44bp] (68,-18)--(68,67);
\draw[ink,line width=.49bp] (61,0)--(61,7)--(68,7);
\draw[ink,line width=.9bp] (P)--(Q);
\draw[ink,vector] (68,24)--(68,38);
\draw[lapis,line width=.94bp] (O)--(P)
    node[pos=.42,below=1.5bp] {$\sqrt{\Ar g}$};
\draw[carmine,line width=.94bp] (O)--(Q)
    node[pos=.454,sloped,above=2.8bp] {$\sqrt{\Ar{\hat g(\delta)}}$};
\fill[ink] (O) circle(1.68bp) node[left=4bp] {$0$};
\filldraw[dot=lapis] (P) circle(2.42bp);
\filldraw[dot=carmine] (Q) circle(2.42bp);
\node[lapis,anchor=west] at (74,0) {$1$};
\node[carmine,anchor=west] at (74,57) {$1+\delta\varphi$};
\begin{scope}[shift={(171,-46)}]
 \draw[ink,line width=.59bp,-{Stealth[length=5bp,width=3.5bp]}]
     (-14,0)--(178,0) node[right=3bp] {$t$};
 \draw[guide] (0,0)--(0,25)--(154,25);
 \draw[guide] (154,0)--(154,91);
 \draw[ink,line width=.5bp] (0,2.15)--(0,-2.15) (154,2.15)--(154,-2.15);
 \node[below=5bp] at (0,0) {$0$};
 \node[below=5bp] at (154,0) {$\delta$};
 \draw[ink,line width=.88bp] (0,25)
      .. controls (13,36) and (23,10) .. (39,16)
      .. controls (59,23.5) and (57,67) .. (84,57)
      .. controls (111,47) and (122,108) .. (154,91);
 \node at (63,75) {$\mathrm F_p(t)$};
 \filldraw[dot=lapis] (0,25) circle(2.42bp);
 \filldraw[dot=carmine] (154,91) circle(2.42bp);
 \node[lapis,left=5bp] at (0,25) {$\mathrm F_p(0)$};
 \node[carmine,right=5bp] at (154,91) {$\mathrm F_p(\delta)$};
\end{scope}
\end{tikzpicture}
\endgroup
\caption[Area and the two endpoint widths]{%
Since $1\perp\varphi$ in $L^2(M,\areaform g)$, the line $1+t\varphi$
is tangent at $1$ to the sphere of radius $\sqrt{\Ar g}$.
Thus $\|1+\delta\varphi\|_{L^2}>\|1\|_{L^2}$, and the Weyl law gives
$\mathrm F_p(\delta)>\mathrm F_p(0)$ for all sufficiently large $p$.
Only the endpoint values are compared.}
\label{fig:width-endpoints}
\end{figure}
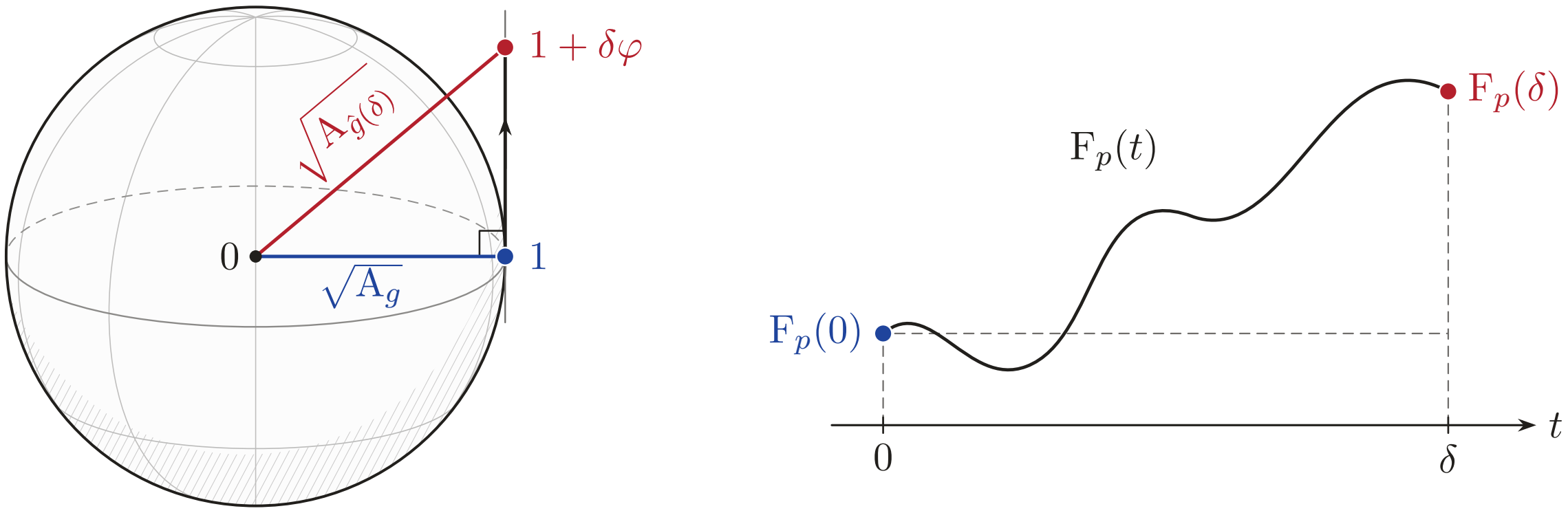

For each $t\in(0,\delta)$, Theorem~\ref{thm:width-representation}
provides finitely many primitive closed $\hat g(t)$-geodesics
$\{\gamma_{p,i}\}_{i=1}^{N_p}$ and positive integers
$\{m_{p,i}\}_{i=1}^{N_p}$ such that
$\Width p(\hat g(t))=\sum_{i=1}^{N_p}m_{p,i}\Len{\hat g(t)}(\gamma_{p,i})$.
In view of \eqref{eq:length-area}, we would like to differentiate
this sum with the curves $\gamma_{p,i}$ held fixed.
However, Theorem~\ref{thm:width-representation} gives no control over how
these geodesics, their multiplicities or even their number vary with $t$.
We exploit the fact that each $\gamma_{p,i}$ is a critical point of length.
In the classical construction of geodesic polygons, one subdivides
a closed geodesic into short minimizing segments and varies the
resulting vertices
(cf.\ Milnor~\cite[\S~16]{Milnor} and Rademacher~\cite[\S~1]{RadPolygons}).
Here we need only to express the length of the closed geodesic as
a critical value. For this purpose it suffices to cut off a single
short segment and to join the endpoints of the remaining arc by a
minimizing geodesic (Figure~\ref{fig:subdivision-variation}).

Choose $\rho>0$ smaller than the injectivity radii of all the metrics
$\hat g(t)$, $t\in[0,\delta]$. Given an oriented tangent ray
$z\in\Rays$ and $a>0$, follow the unit-speed $\hat g(t)$-geodesic
with initial ray $z$ for time $a$. Write
$x=\pi z$ and $y=\pi\geoflow{\hat g(t)}a(z)$ for its endpoints.
If $0<d_{\hat g(t)}(x,y)<\rho$, there is a unique minimizing
$\hat g(t)$-geodesic from $y$ back to $x$, which we call the
\textbf{short chord}. The length of the resulting closed curve is
\begin{equation}\label{eq:broken-geodesics}
 \mathrm{G}(t,z,a):=a+d_{\hat g(t)}(y,x).
\end{equation}
By Definition~\ref{def:tangent-rays}, we use the $\hat g(t)$-unit
vector on the same ray $z$ as $t$ varies. The geodesic flow depends
smoothly on the initial data and $t$, and the short chord depends
smoothly on its endpoints and $t$. Thus $\mathrm{G}$ is smooth
on the open subset of $(0,\delta)\times\Rays\times(0,\infty)$
specified by the above distance inequalities.

Fix $t\in(0,\delta)$ and write $N$, $\gamma_i$ and $m_i$ for short.
Parametrize each $\gamma_i$ by arclength with period
$T_i=\Len{\hat g(t)}(\gamma_i)$. Let $z_i$ be its initial ray and
put $a_i=T_i-\rho/2$. Since a unit-speed geodesic cannot return to
its initial point in positive time less than $\rho$, we have $a_i>0$.
The final segment of length $\rho/2$ is precisely the short chord.
In particular, $\mathrm{G}(t,z_i,a_i)=T_i$. We have used the
length $\rho/2$ only to choose the point $(z_i,a_i)$ at which to
evaluate $\mathrm{G}(t,\cdot,\cdot)$. As we vary $z$ and $a$,
the length of the short chord is free to vary as well.

We claim that $D_{(z,a)}\mathrm{G}(t,z_i,a_i)=0$. Keeping $\hat g(t)$
fixed, consider a smooth path $(z(s),a(s))$ through $(z_i,a_i)$
at $s=0$. Parametrize the arc and the short chord separately on
fixed intervals. Write
$\xi,\eta$ for the variations of $x,y$ and $v,w$ for the unit
tangents of $\gamma_i$ at these two points, respectively.
Since the two segments have the same unit tangent at each joining
point, the first variation formula gives
\[
 \left.\frac{\dd}{\dd s}\right|_{s=0}\mathrm{G}(t,z(s),a(s))
 =\underbrace{\langle w,\eta\rangle-\langle v,\xi\rangle}_{\text{arc}}
 +\underbrace{\langle v,\xi\rangle-\langle w,\eta\rangle}_{\text{short chord}}
 =0,
\]
where the inner products are taken with respect to $\hat g(t)$.
This proves the claim.

\begin{figure}[!htb]
\centering
\resizebox{.96\linewidth}{!}{\input{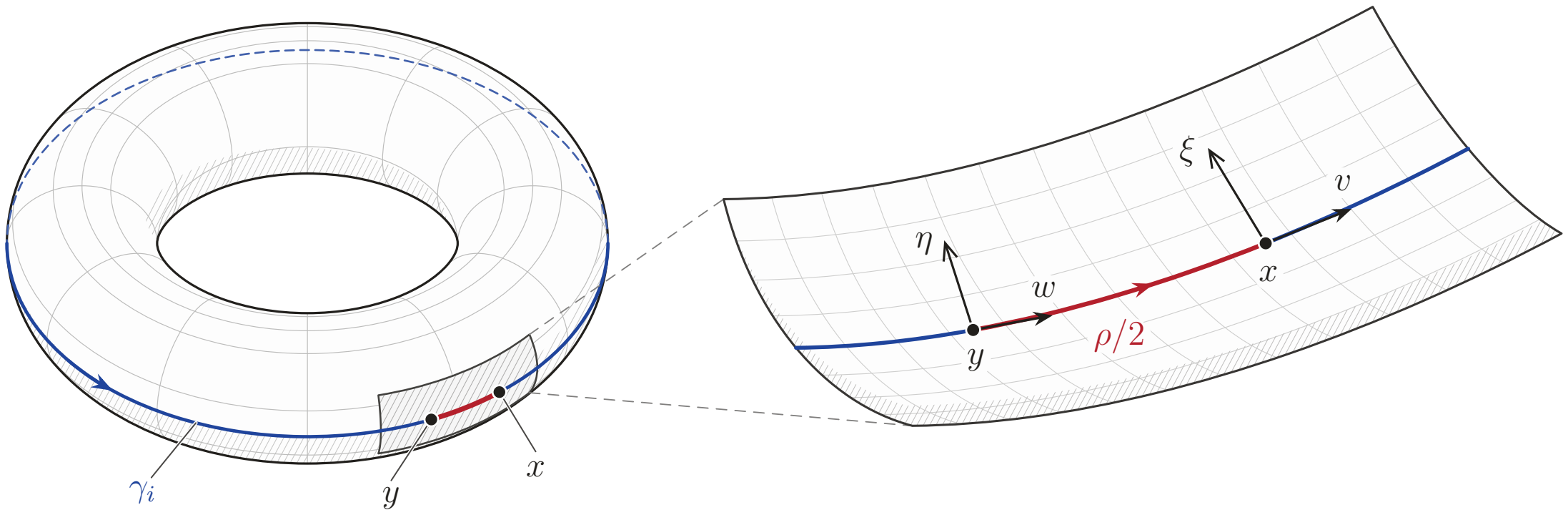}}
\caption[A geodesic arc and its short chord]{%
The blue arc of length $a_i$ runs from $x$ to $y$ along $\gamma_i$.
The red chord of length $\rho/2$ returns from $y$ to $x$.
Since the two pieces share the unit tangent $v$ at $x$ and $w$ at $y$,
the terms in $\xi$ and $\eta$ cancel separately in the first variation.}
\label{fig:subdivision-variation}
\end{figure}

Writing $\mathbf z=((z_1,a_1),\ldots,(z_N,a_N))$, we define the
\textbf{associated functional}
\begin{equation}\label{eq:broken-geodesic-functional}
 \mathrm{H}(t,\mathbf z):=\sum_{i=1}^N m_i\,\mathrm{G}(t,z_i,a_i).
\end{equation}
We have thus represented $\mathrm{F}_p(t)$ as a critical value of
$\mathrm{H}(t,\cdot)$. To see why only countably many such
functionals are needed as $t$ varies, observe that the only discrete
data are the number $N$ of geodesics and their multiplicities
$(m_1,\ldots,m_N)$. Once these integers are fixed, the variables
$(t,\mathbf z)$ range over an open subset of
$(0,\delta)\times(\Rays\times(0,\infty))^N$.
Enumerating the resulting countable family of smooth functionals as
$\{\mathrm{H}_j\}_{j\ge1}$, we obtain, for every $t\in(0,\delta)$,
a pair $(j,\mathbf z)$ satisfying
\[
 \mathrm{F}_p(t)=\mathrm{H}_j(t,\mathbf z),\qquad
 D_{\mathbf z}\mathrm{H}_j(t,\mathbf z)=0.
\]
Thus, after an increasing affine change of parameter from $[0,1]$
to $[0,\delta]$, $\mathrm{F}_p$ is a continuous selection of critical
values in the sense of Definition~\ref{def:critical-selection}.
Since $\mathrm{F}_p(\delta)>\mathrm{F}_p(0)$, we apply
Lemma~\ref{lem:first} on $[0,\delta]$, prescribing at each $t$
the pair $(j,\mathbf z)$ given by the preceding construction.
This yields some $t\in(0,\delta)$ at which
$\partial_t\mathrm{H}_j(t,\mathbf z)\geq0$. The argument requires
neither differentiability of $\mathrm{F}_p$ nor any regularity
of the choice $t\mapsto(j,\mathbf z)$.

To compute $\partial_t\mathrm{H}_j(t,\mathbf z)$ at the selected
pair, we now fix $\mathbf z$ and vary the metric. Even though the
initial ray $z_i$ and the time $a_i$ are fixed, the endpoint $y$
of the arc may move. As above, the two endpoint terms at $y$
cancel. Thus only the variation of the metric along the fixed
curve $\gamma_i$ contributes to the first variation of length.
By \eqref{eq:length-area} and \eqref{eq:broken-geodesic-functional},
\begin{equation}\label{eq:width-variation}
 0\leq\partial_t\mathrm{H}_j(t,\mathbf z)
 =\sum_{i=1}^N m_i
 \left.\frac{\dd}{\dd s}\right|_{s=0}\Len{\hat g(t+s)}(\gamma_i)
 =\sum_{i=1}^N m_i\int_{\gamma_i}\varphi\,\LengthElement g.
\end{equation}
Since all the multiplicities $m_i$ are positive,
\eqref{eq:width-variation} gives some $i$ for which $\int_{\gamma_i}\varphi\,\LengthElement g\geq0$.
Notice that this integral is taken with respect to the original
metric $g$, whereas $\gamma_i$ is a closed $\hat g(t)$-geodesic.
Passing to the arclength element of $\hat g(t)$, we obtain
\[
 \int_{\gamma_i}\varphi\,\LengthElement{\hat g(t)}
 =\int_{\gamma_i}\varphi\,\LengthElement g
  +t\int_{\gamma_i}\varphi^2\,\LengthElement g\geq0.
\]
Dividing by $\Len{\hat g(t)}(\gamma_i)$ and recalling our choice
of $\delta$, we conclude that
\[
 \int_M\varphi\,\AreaProbElement{\hat g(t)}
 -\int_{\gamma_i}\varphi\,\LengthProbElement{\hat g(t)}
 <\frac{\varepsilon}{2}.
\]

Keeping $t$ fixed, we apply
Lemma~\ref{lem:simultaneous} to $\gamma_i$ at $\hat g(t)$ and write
$\hat g(t,s):=e^{2s\psi^2}\hat g(t)$ for the resulting conformal path.
By part~(i) of the lemma, $\gamma_i$ remains a primitive closed geodesic
with its original unit-speed parametrization, so the normalized arclength
average of $\varphi$ along $\gamma_i$ is unchanged. By the local finiteness
in part~(ii), there exists $\eta>0$ such that $\gamma_i$ is nondegenerate
whenever $0<|s|<\eta$. Since $\hat g(t,0)\in U$, the continuity of the
path and of the normalized area average (Part~\ref{part:admissibility-open})
allows us to decrease $\eta$ so that $\hat g(t,s)\in U$ and the area
average of $\varphi$ changes by less than $\varepsilon/2$ for $|s|<\eta$.
The preceding bound of $\varepsilon/2$ then gives \eqref{eq:witness}
for the same $\gamma_i$. Thus
$\hat g(t,s)\in U\cap\AdmissibleSet{\varphi}{\varepsilon}$ for every
$0<|s|<\eta$, proving density in the prescribed conformal class.
\end{proof}

Proposition~\ref{prop:admissibility} establishes the genericity
of admissible metrics within every prescribed conformal class. For each
$g\in\BaseSet$, the closed geodesic satisfying the one-sided estimate
\eqref{eq:witness} may depend on both the test function $\varphi_j$ and
the tolerance $\varepsilon$. We now seek a single invariant probability
measure $\sigma\in\NondegOrbitHull g$ whose projection agrees with the
normalized area measure against all continuous test functions
simultaneously. As explained in Remark~\ref{rem:one-sided-estimate}, if
no such measure existed, the Hahn--Banach separation theorem would yield
a single continuous function whose area average exceeds the arclength
average along every nondegenerate primitive closed $g$-geodesic by a
uniform positive amount. The one-sided estimates \eqref{eq:witness}
rule out precisely this possibility. In fact, the existence of such a
measure is equivalent to admissibility.

\begin{proposition}[Characterization of admissible metrics]\label{prop:base}
For every $g\in\Met^\infty(M)$, we have
\[
 g\in\BaseSet
 \quad\Longleftrightarrow\quad
 \NondegOrbitHull g\cap\AreaLifts g\neq\varnothing.
\]
Moreover, every $\sigma\in\NondegOrbitHull g$ satisfies
$\supp\sigma\subseteq\NondegClosure g$.
\end{proposition}
\begin{proof}[\proofname.]
Fix $g\in\Met^\infty(M)$. Recall from \eqref{eq:orbits} that
each symmetrized orbital probability $\symorb\gamma$ is invariant under
both the geodesic flow and velocity reversal
(Definition~\ref{def:invariant-measures}). Since these properties
are preserved under convex combinations and weak limits, every
$\sigma\in\NondegOrbitHull g$ is even and flow-invariant
(Remark~\ref{rem:orbit-projection}). Hence, by Definition~\ref{def:area-lifts},
the only remaining condition for $\sigma$ to belong to $\AreaLifts g$
is that $\pi\push\sigma=\AreaProbElement g$. The claimed equivalence
therefore reduces to
\[
 g\in\BaseSet
 \quad\Longleftrightarrow\quad
 \AreaProbElement g\in\pi\push\NondegOrbitHull g.
\]

We first verify the support assertion, which holds independently
of admissibility. Nondegeneracy is preserved under the geodesic flow and
velocity reversal, so $\supp\symorb\gamma\subseteq\NondegPer g$ for every
nondegenerate primitive closed $g$-geodesic $\gamma$. Thus every finite
convex combination of these orbital probabilities gives full mass to
the closed set $\NondegClosure g$. By the Portmanteau theorem
\cite[Theorem~2.1]{Billingsley}, this property passes to weak limits.
Hence $\supp\sigma\subseteq\NondegClosure g$ for every
$\sigma\in\NondegOrbitHull g$ by \eqref{eq:hull}.

$(\Rightarrow)$ Suppose that $g\in\BaseSet$. Since
$g\in\AdmissibleSet{\varphi_1}{1}$ by \eqref{eq:base-set},
Definition~\ref{def:test-open} guarantees the existence of at least one
nondegenerate primitive closed $g$-geodesic. Hence
$\NondegOrbitHull g\neq\varnothing$. By \eqref{eq:hull},
$\NondegOrbitHull g$ is a closed convex subset of the compact space
$\Prob(S^gM)$. Moreover, the identity
\[
 \int_M\varphi\,\dd(\pi\push\sigma)
 =\int_{S^gM}\varphi\circ\pi\,\dd\sigma
\]
for every $\varphi\in C(M,\R)$ shows that the pushforward map $\pi\push$
is affine and weakly continuous. Consequently, $\pi\push\NondegOrbitHull g$
is compact and convex.

Suppose, to the contrary, that
$\AreaProbElement g\notin\pi\push\NondegOrbitHull g$. By the Hahn--Banach
separation theorem and the characterization of \weakstar{} continuous
linear functionals on $C(M,\R)^*$
(see \cite[Theorem~3.4(b) and \S~3.14]{Rudin}), there exists
$\varphi\in C(M,\R)$ such that
\[
 \delta:=\int_M\varphi\,\AreaProbElement g
 -\sup_{\sigma\in\NondegOrbitHull g}
 \int_M\varphi\,\dd(\pi\push\sigma)>0
\]
(cf.~\cite[proof of Lemma~3]{MNS} for a finite-dimensional analogue).
As explained in Remark~\ref{rem:one-sided-estimate}, the
one-sided estimate \eqref{eq:witness} rules out precisely such a strict
separation. Indeed, by the uniform density of $\{\varphi_j\}_{j\geq1}$
in $C(M,\R)$, choose $j,n\geq1$ such that
$\norm{\varphi-\varphi_j}_{C^0(M)}<\delta/3$ and $1/n<\delta/3$.
Since $g\in\AdmissibleSet{\varphi_j}{1/n}$, there exists a nondegenerate
primitive closed $g$-geodesic $\gamma$ satisfying \eqref{eq:witness}
with test function $\varphi_j$ and tolerance $1/n$. In particular,
$\symorb\gamma\in\NondegOrbitHull g$. Thus,
\[
\begin{aligned}
 \delta
 &\leq\int_M\varphi\,\AreaProbElement g
   -\int_M\varphi\,\dd(\pi\push\symorb\gamma)\\[5pt]
 &=\int_M\varphi\,\AreaProbElement g
   -\int_\gamma\varphi\,\LengthProbElement g
 &&\text{by \eqref{eq:arclength}}\\[5pt]
 &\leq\int_M\varphi_j\,\AreaProbElement g
   -\int_\gamma\varphi_j\,\LengthProbElement g
   +2\norm{\varphi-\varphi_j}_{C^0(M)}\\[5pt]
 &<\frac1n+\frac{2\delta}{3}
 &&\text{by \eqref{eq:witness}}\\[5pt]
 &<\delta,
\end{aligned}
\]
a contradiction. Therefore, $\AreaProbElement g\in\pi\push\NondegOrbitHull g$,
completing the forward implication.

$(\Leftarrow)$ Conversely, suppose that there exists
$\sigma\in\NondegOrbitHull g$ satisfying $\pi\push\sigma=\AreaProbElement g$.
Fix $j,n\geq1$. Since integration against $\varphi_j\circ\pi$ is affine
and weakly continuous, we obtain
\[
\begin{aligned}
 \int_M\varphi_j\,\AreaProbElement g
 &=\int_{S^gM}\varphi_j\circ\pi\,\dd\sigma\\[5pt]
 &\leq\sup_{\eta}\int_{S^gM}\varphi_j\circ\pi\,\dd\symorb\eta
 &&\text{by \eqref{eq:hull}}\\[5pt]
 &=\sup_{\eta}\int_\eta\varphi_j\,\LengthProbElement g
 &&\text{by \eqref{eq:arclength}}\\[5pt]
 &<\int_\gamma\varphi_j\,\LengthProbElement g+\frac1n,
\end{aligned}
\]
where the supremum is taken over all nondegenerate primitive closed
$g$-geodesics, and $\gamma$ is chosen by the definition of the supremum.
Thus $\gamma$ satisfies \eqref{eq:witness} with test function $\varphi_j$
and tolerance $1/n$. Since $j,n\geq1$ were arbitrary, \eqref{eq:base-set}
gives $g\in\BaseSet$.
\end{proof}

\begin{remark}\label{rem:base-equidistribution}
Combining Proposition~\ref{prop:base} with the approximation
argument in the proof of Theorem~\ref{thm:main} in Section~\ref{sec:closing}
gives an alternative proof of the equidistribution theorem of the first author and
Staffa~\cite[Theorem~1.1]{LiStaffa} and strengthens it to generic
metrics within every prescribed conformal class. Indeed, for every
$g\in\BaseSet$, Proposition~\ref{prop:base} provides a probability
measure $\sigma\in\NondegOrbitHull g$ satisfying
$\pi\push\sigma=\AreaProbElement g$. By \eqref{eq:hull}, $\sigma$ can
be approximated by finite convex combinations
$\sum_{i=1}^Na_i\symorb{\gamma_i}$. The key observation is that the
coefficients $a_i$ can be approximated by length fractions by allowing
repetitions of the geodesics. More precisely, writing
$L_i=\Len g(\gamma_i)$ and taking $m_i(n)=\lfloor na_i/L_i\rfloor$
copies of each $\gamma_i$, we have
$\lim_{n\to\infty}\frac{m_i(n)L_i}{\sum_{j=1}^Nm_j(n)L_j}=a_i$.
Repeating and concatenating these finite sequences as in
Section~\ref{sec:closing}, and using \eqref{eq:arclength}, we obtain a
sequence of nondegenerate primitive closed $g$-geodesics
$(\gamma_j)_{j\geq1}$, with repetitions allowed, such that
\[
 \lim_{N\to\infty}
 \frac{\displaystyle\sum_{j=1}^N
       \int_{\gamma_j}\varphi\,\LengthElement g}
      {\displaystyle\sum_{j=1}^N\Len g(\gamma_j)}
 =\int_M\varphi\,\AreaProbElement g
\]
for every $\varphi\in C(M,\R)$. This conclusion is independent of
the arguments in Sections~\ref{sec:rigidity}
and~\ref{sec:periodic-approximation}.
\end{remark}

\section{The case with conjugate points}\label{sec:rigidity}

\begin{figure}[!ht]
\centering
\resizebox{.48\linewidth}{!}{\input{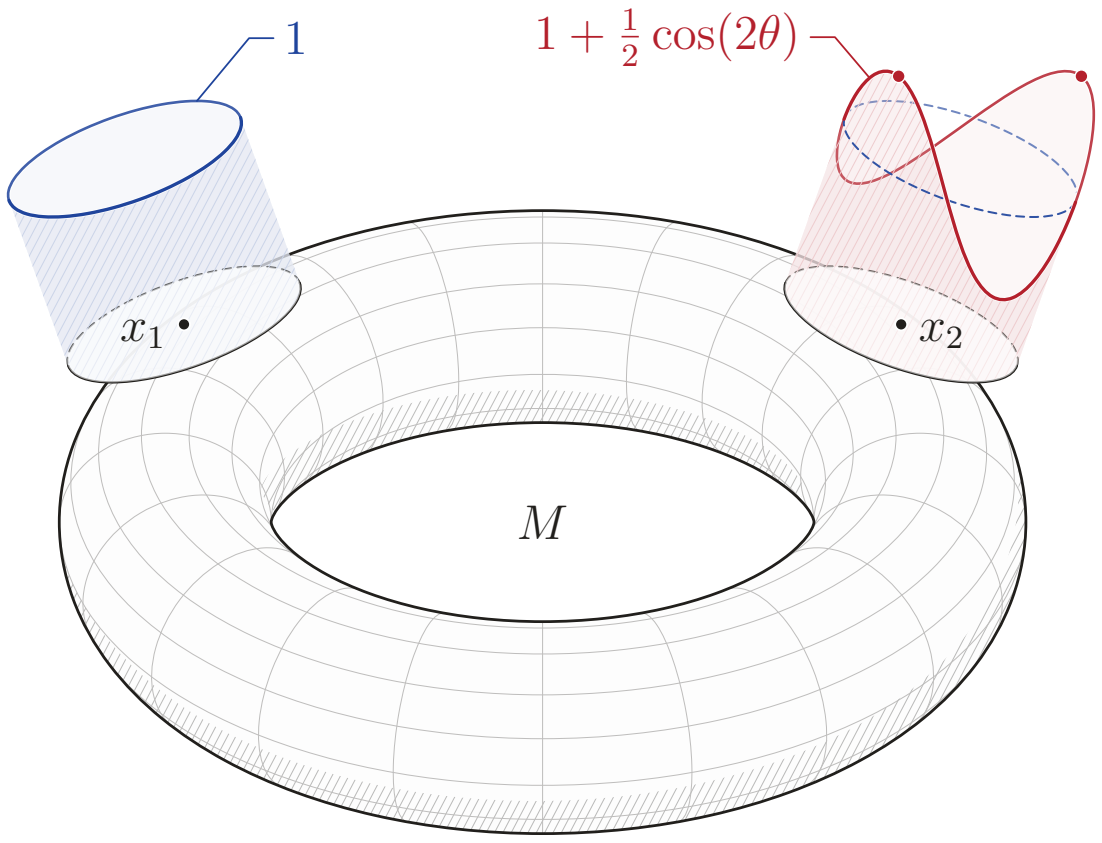}\unskip}
\caption[Angular densities on two unit tangent circles]{%
Height gives the density relative to $\dd\theta/(2\pi)$.
At $x_1$ the density is constant. At $x_2$ it has the same mean $1$
(dashed circle) and reaches $3/2$ in two opposite directions (red dots).}
\label{fig:conditional-measures}
\end{figure}

By Proposition~\ref{prop:base}, every $g\in\BaseSet$ admits
$\sigma_*\in\NondegOrbitHull g\cap\AreaLifts g$ with
$\pi\push\sigma_*=\AreaProbElement g$. The same projection allows many angular
distributions on a single circle (Figure~\ref{fig:conditional-measures}).
The restriction comes from transporting these distributions along
the geodesics.

\begin{proposition}\label{prop:conjugate}
If $g\in\BaseSet$ and $\Kset_g\ne\varnothing$, then
$\AreaLifts g=\{\LiouvilleProb g\}$ and $\LiouvilleProb g\in\NondegOrbitHull g$.
In particular, $\NondegClosure g=S^gM$.
\end{proposition}

We use the sign change of Jacobi solutions
(Lemma~\ref{lem:transport-jacobi}) twice. First it moves each
transverse frequency into a forbidden half of the angular spectrum.
This gives smoothness of the holomorphic part $u$ of any
$\sigma\in\AreaLifts g$ on $\Kset_g$ (Section~\ref{sec:conjugate-regularity}).
Next it rules out a gap in the support there. Applying this to
the measure from Proposition~\ref{prop:base} gives
\[
 \Kset_g\subseteq\supp\sigma_*\subseteq\NondegClosure g.
\]
The resulting density of nondegenerate periodic vectors forces local
constancy of $u$, which propagates globally by holomorphicity and flow
invariance (Section~\ref{sec:short-uniqueness}).

If $M$ is nonorientable, we carry out the angular analysis on its
orientation double cover, lifting measures equally to both sheets.
Since a periodic orbit may double its period upon lifting, we use
nondegeneracy only on the original surface.

\subsection{Moving frames and the Jacobi equation}\label{sec:moving-frames}
\begin{figure}[!ht]
\centering
\resizebox{.89\linewidth}{!}{\input{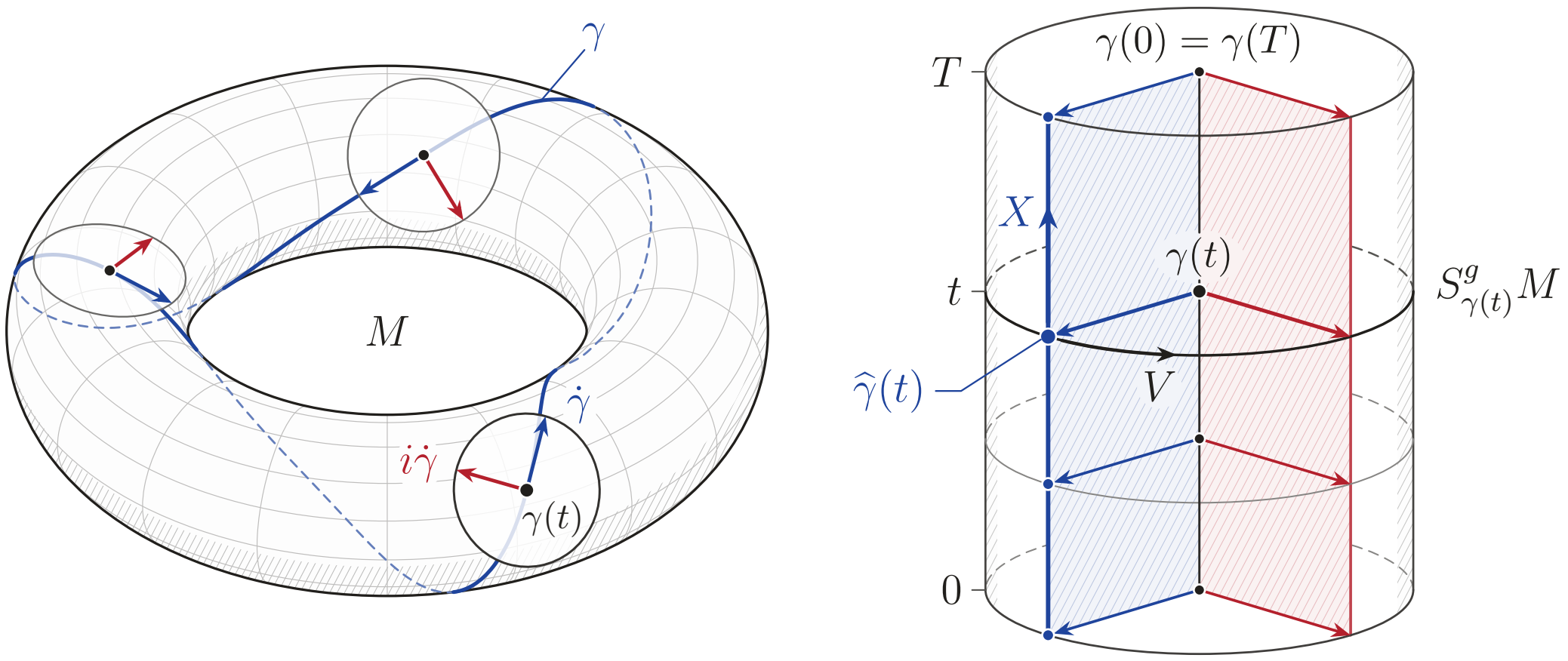}\unskip}
\caption[The parallel frame along a closed geodesic]{%
In the parallel frame $(\dot\gamma,i\dot\gamma)$ (blue and red),
the lift $\widehat\gamma$ has constant angle. With the circles at $0$
and $T$ identified, the blue line traces the periodic orbit
$\widehat\gamma$ of $X$. Each horizontal circle is an orbit of $V$.}
\label{fig:parallel-frame}
\end{figure}

Since $\sigma\in\AreaLifts g$ already projects
to normalized area, angular equidistribution amounts to invariance under
rotations of the unit tangent circles. To relate these rotations to the
geodesic flow, we recall the moving frame description of geodesic curvature.
Along a unit-speed curve $\gamma$, choose a parallel orthonormal frame
$(E(t),iE(t))$, where $i$ denotes positive rotation by $\pi/2$.
Writing $\dot\gamma(t)=e^{i\theta(t)}E(t)$ and differentiating, we obtain
$\nabla_{\dot\gamma}\dot\gamma=\theta'(t)i\dot\gamma(t)$.
Thus the signed geodesic curvature $\kappa_g(t)=\theta'(t)$ measures
the rate at which the tangent turns relative to a parallel frame.
In particular, along a geodesic the velocity is parallel, i.e.,
$\nabla_{\dot\gamma}\dot\gamma=0$ (Figure~\ref{fig:parallel-frame}).

The \textbf{geodesic vector field} $X$ and the \textbf{vertical vector field}
$V$ generate the geodesic flow and fiber rotations, respectively.
The horizontal--vertical splitting records the velocity of the base point
and the covariant derivative of the unit vector \cite[(3.6.1)--(3.6.2)]{PSU}.
In this splitting,
\begin{equation}\label{eq:generators}
 \begin{aligned}
 X_{(x,v)}&:=\left.\frac{\dd}{\dd t}\right|_{t=0}\geoflow gt(x,v)=(v,0),\\
 V_{(x,v)}&:=\left.\frac{\dd}{\dd\alpha}\right|_{\alpha=0}(x,e^{i\alpha}v)=(0,iv).
 \end{aligned}
\end{equation}
By \eqref{eq:generators}, the canonical lift $\widehat\gamma(t)=(\gamma(t),\dot\gamma(t))$
of a unit-speed curve satisfies
\begin{equation}\label{eq:canonical-lift}
 \dot{\widehat\gamma}(t)
 =\bigl(\dot\gamma(t),\nabla_{\dot\gamma}\dot\gamma(t)\bigr)
 =X_{\widehat\gamma(t)}+\kappa_g(t)V_{\widehat\gamma(t)}.
\end{equation}

\begin{lemma}[Transport identities]\label{lem:transport-identities}
For a smooth family of distributions $u_t\in\dif(S^gM)$,
\begin{equation}\label{eq:transport-identity}
 \frac{\dd}{\dd t}(\geoflow gt)^*u_t
 =(\geoflow gt)^*(\partial_t+X)u_t.
\end{equation}
In particular, for $u\in\dif(S^gM)$,
\begin{equation}\label{eq:transport-invariance}
 \begin{aligned}
 Xu=0&\iff u\text{ is invariant under the geodesic flow},\\
 Vu=0&\iff u\text{ is invariant under fiber rotations}.
 \end{aligned}
\end{equation}
\end{lemma}
\begin{proof}
Since the geodesic flow preserves $\LiouvilleProb g$, differentiating
$\langle(\geoflow gt)^*u_t,\varphi\rangle
=\langle u_t,\varphi\circ\geoflow g{-t}\rangle$
gives \eqref{eq:transport-identity}. Take $u_t=u$ for the first
equivalence in \eqref{eq:transport-invariance} and argue similarly for fiber rotations.
\end{proof}

Recall from Definition~\ref{def:area-lifts} and \eqref{eq:transport-invariance}
that every $\sigma\in\AreaLifts g$ satisfies $X\sigma=0$.
To prove uniqueness in Proposition~\ref{prop:conjugate}, it remains
to show that $V\sigma=0$.
At time $t$ rotate the velocity of a geodesic while keeping its
footpoint fixed. What variation does this induce at time zero?
In the splitting of \eqref{eq:generators}, write $H_{(x,v)}=(iv,0)$
for horizontal motion normal to the geodesic. Then $X,H,V$ form a frame.

\begin{lemma}\label{lem:transport-jacobi}
Let $f$ be smooth and real on a neighborhood of $z$ and set
$f_t=f\circ\geoflow g{-t}$. Then $j(t)=(Vf_t)(\geoflow gt z)$ satisfies
\begin{equation}\label{eq:transport-jacobi}
 j''+K_g(\gamma_z(t))j=0,\qquad
 (j(0),j'(0))=(Vf(z),-Hf(z)).
\end{equation}
If $z\in\Kset_g$, every nontrivial such $j$ takes both signs.
\end{lemma}
\begin{proof}
Let $A,B$ be the normal Jacobi solutions along $\gamma_z$ with
initial data $(1,0)$ and $(0,1)$, respectively. In the parallel normal
frame, the differential of the flow on the plane spanned by $H,V$ is
\[
 \begin{pmatrix} A(t)&B(t)\\ A'(t)&B'(t)\end{pmatrix}.
\]
Its determinant is one by constancy of the Wronskian. The rotation at
time $t$ has normal data $(0,1)$ there. Reading the second column of
the inverse gives
\[
 D_{\geoflow gt z}\geoflow g{-t}\bigl(V_{\geoflow gt z}\bigr)
       =-B(t)H_z+A(t)V_z .
\]
Applying $\dd f_z$ gives $j(t)=A(t)Vf(z)-B(t)Hf(z)$, proving
\eqref{eq:transport-jacobi}.

For $z\in\Kset_g$, choose a nonzero solution $y$ with consecutive zeros $a<b$.
If $j$ is independent of $y$, the constant Wronskian gives
$y'(a)j(a)=y'(b)j(b)\ne0$. Thus $j$ changes sign, as does $y$,
since $y'(a)y'(b)<0$.
\end{proof}

\subsection{Fiberwise holomorphic distributions}\label{sec:one-sided}
To test angular uniformity, we combine the classical \textbf{Herglotz transform}
on the circle with Fourier analysis along the fibers of $S^gM$
\GroupedCitations{\cite{Herglotz}; \cite[\S~2]{Simon};
\cite[\S~2.1]{BLP}; \cite[\S~2.3, Steps~2--3]{Han}}.
Disintegrate $\sigma$ over normalized area. The conditional
probabilities $\sigma_x$ are defined almost everywhere and are
antipodally symmetric by evenness and uniqueness of disintegration.
In an oriented orthonormal frame, the transform of $\sigma_x$ is
\begin{equation}\label{eq:herglotz-short}
 u_x(z)=\int_{S^1}\frac{\zeta+z}{\zeta-z}\,\dd\sigma_x(\zeta)
 =1+2\sum_{k\geq1}\left(\int_{S^1}\zeta^{-k}\,\dd\sigma_x(\zeta)\right)z^k,
 \qquad |z|<1.
\end{equation}
A change of frame rotates $z$ and $\zeta$ by the same angle, leaving
the kernel unchanged. By uniqueness of Fourier coefficients,
$\dd\sigma_x=\dd\theta/(2\pi)$ if and only if $u_x\equiv1$.

\begin{figure}[!ht]
\centering
\resizebox{.83\linewidth}{!}{\input{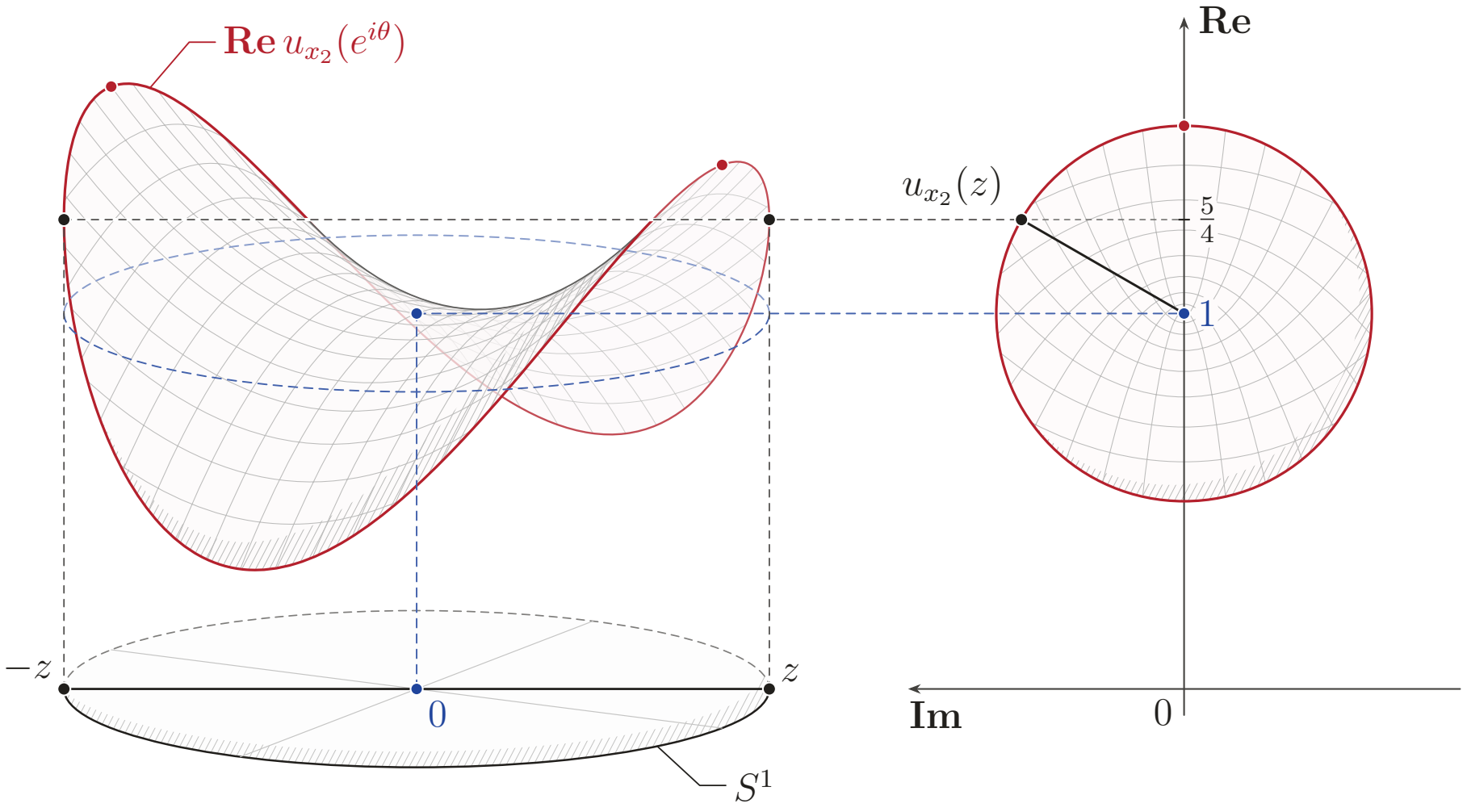}\unskip}
\caption[The Herglotz transform on a unit tangent circle]{%
The saddle shows the harmonic extension of the density at $x_2$ in
Figure~\ref{fig:conditional-measures}. In Example~\ref{ex:herglotz},
$u_{x_2}$ maps both halves of the diameter $[-z,z]$ onto the same
radius $[1,u_{x_2}(z)]$. Here $z=e^{i\pi/6}$.}
\label{fig:herglotz}
\end{figure}

\begin{example}\label{ex:herglotz}
For the two densities in Figure~\ref{fig:conditional-measures}, only
the second has a nonzero positive Fourier coefficient, namely $1/4$
at $k=2$. Hence $u_{x_1}(z)=1$ and $u_{x_2}(z)=1+\tfrac12z^2$ (Figure~\ref{fig:herglotz}).
\end{example}

To relate $u_x$ to the geodesic flow, we take distributional boundary
values since $\sigma_x$ need not have a density. We use Fourier analysis
along the circles $\alpha\mapsto(x,e^{i\alpha}v)$ generated by $V$
in \eqref{eq:generators}. For a test function $\varphi\in C^\infty(S^gM,\C)$
and $k\in\mathbb Z$, define its \textbf{$k$-th angular Fourier mode} by
\[
 \varphi_k(x,v):=\frac{1}{2\pi}\int_0^{2\pi}
 e^{-ik\alpha}\varphi(x,e^{i\alpha}v)\,\dd\alpha.
\]
Under the bilinear pairing induced by $\LiouvilleProb g$, mode $k$
pairs only with mode $-k$. We therefore define the $k$-th mode of
$\sigma$ by $\langle\sigma_k,\varphi\rangle
:=\langle\sigma,\varphi_{-k}\rangle$.
This duality defines the modes of any distribution. We call a distribution
\textbf{fiberwise holomorphic} if all its negative modes vanish.
In the chosen frame,
$\sigma_k(x,v)=v^k\int_{S^1}\zeta^{-k}\,\dd\sigma_x(\zeta)$,
so \eqref{eq:herglotz-short} reads
$u_x(rv)=1+2\sum_{k\geq1}r^k\sigma_k(x,v)$.
Since $|\sigma_k|\leq1$ and smooth test functions have rapidly
decaying modes, $u_x(rv)$ converges in distributions as $r\uparrow1$.
We claim that the limit $u$ satisfies
\begin{equation}\label{eq:one-sided}
 u=1+2\sum_{k\geq1}\sigma_{2k},\qquad \Real u=\sigma,\qquad Xu=0.
\end{equation}
The expansion follows because $\sigma_0=1$ and invariance under
velocity reversal forces the odd modes to vanish. The symmetry
$\sigma_{-k}=\overline{\sigma_k}$ gives $\Real u=\sigma$.
In a local oriented orthonormal frame write $v=e^{i\theta}E$ and
$\nabla E=i\omega E$. Parallel transport gives
$X=v-\omega(v)\partial_\theta$, where $v$ differentiates the base
variable at fixed $\theta$. Its coefficients are linear in
$\cos\theta,\sin\theta$, so $X$ sends mode $k$ into modes $k-1$ and $k+1$.
As $X1=0$, $Xu$ has only strictly positive modes, all of which
vanish because $\Real Xu=X\sigma=0$.

\subsection{Conjugate points and regularity}\label{sec:conjugate-regularity}
For the particular distribution in \eqref{eq:one-sided}, the low modes
$u_0=1$ and $u_1=0$ are smooth. Thus smoothness on $\Kset_g$ also
follows from Bohr, Lefeuvre and Paternain~\cite[Corollary~4.2]{BLP}.
We give a direct Fourier argument. The point is that the flow can
move any transverse frequency into the range of angular frequencies
excluded by holomorphicity.

\begin{lemma}\label{lem:one-sided-regularity}
If a fiberwise holomorphic distribution $u$ satisfies $Xu=0$,
then $u\in C^\infty(\Kset_g)$.
\end{lemma}
\begin{proof}
Fix $z\in\Kset_g$. In a coordinate box $B$ about $z$ with
coordinates $(s,y)$ such that $X=\partial_s$, every test function
with zero $s$-integral is the $s$-derivative of a test function.
The Liouville density in these coordinates is independent of $s$,
by flow invariance. Since $\partial_s u=0$, it follows that
$\langle u,\psi\rangle=\langle F,\int\psi(s,\cdot)\,\dd s\rangle$
for a distribution $F$ in the two transverse variables $y$.
It suffices to prove rapid decay of
$\widehat{\chi F}$ for a cutoff $\chi$ equal to one near $y(z)$.

For $\eta\in S^1$ let $\ell_\eta(s,y)=\eta\cdot y$ and
$\ell_{\eta,t}=\ell_\eta\circ\geoflow g{-t}$. Since $X\ell_\eta=0$
and $\dd\ell_\eta\ne0$, the frame $X,H,V$ and
Lemma~\ref{lem:transport-jacobi} show that
$t\mapsto(V\ell_{\eta,t})(\geoflow gt z)$ is a nontrivial Jacobi
solution. It therefore takes a negative value. This sign persists
for nearby directions and points. A finite cover of $S^1$ and
a common shrinking of $B$ give $c>0$ and finitely many times such
that for each $\eta$ one of these times satisfies
\begin{equation}\label{eq:negative-angle}
 V\ell_{\eta,t}\leq-c\quad\text{on }\geoflow gt(B).
\end{equation}
Choose $\varphi(s,y)=\beta(s)\chi(y)\in C_c^\infty(B)$ with
$\int\beta\,\dd s=1$. For $\lambda\geq1$ and the time chosen above,
put $\psi=(\varphi\circ\geoflow g{-t})e^{-i\lambda\ell_{\eta,t}}$,
extended by zero. By \eqref{eq:transport-invariance} and fiberwise holomorphicity,
\[
 \widehat{\chi F}(\lambda\eta)
 =\langle u,\varphi e^{-i\lambda\ell_\eta}\rangle
 =\langle u,\psi\rangle
 =\sum_{k\geq0}\langle u,\psi_{-k}\rangle.
\]
In $\psi_{-k}$ the angular phase has derivative
$k-\lambda V\ell_{\eta,t}\geq k+c\lambda$ on the support of the
amplitude. After division by $k+\lambda$ all positive-order
derivatives of the phase are uniformly bounded, as only finitely
many times occur. Repeated integration by parts in $\alpha$ gives
$\|\psi_{-k}\|_{C^m}\leq C_{m,N}(k+\lambda)^{-N}$ for all
$m,N$ (use $m$ extra integrations for the $m$ derivatives).
Taking $m$ to be the order of $u$ and summing gives
$|\widehat{\chi F}(\lambda\eta)|=O(\lambda^{1-N})$ for every $N>1$,
uniformly in $\eta$. The claim follows by Fourier inversion.
\end{proof}

\subsection{Conjugate points and rigidity}\label{sec:short-uniqueness}
A gap in the support on $\Kset_g$ would give a strictly negative
Jacobi solution along a geodesic with conjugate points. The sign
comes from the Poisson kernel. By antipodal symmetry we may average
the kernels of $\zeta$ and $-\zeta$ in \eqref{eq:herglotz-short},
obtaining $(\zeta^2+z^2)/(\zeta^2-z^2)$. Taking real parts gives
\begin{equation}\label{eq:antipodal-kernel}
 \Real u_x(z)=(1-|z|^4)\int_{S^1}
 \frac{\dd\sigma_x(\zeta)}{|\zeta^2-z^2|^2}
 \geq\frac{1-|z|^2}{1+|z|^2},\qquad |z|<1.
\end{equation}

\begin{proof}[Proof of Proposition~\ref{prop:conjugate}]
Fix $\sigma\in\AreaLifts g$ and let $u$ be the associated fiberwise
holomorphic invariant distribution in \eqref{eq:one-sided}.
By Lemma~\ref{lem:one-sided-regularity}, $u\in C^\infty(\Kset_g)$.
Writing $q=\Imag u$, we claim that
\begin{equation}\label{eq:angular-poisson}
 Vq\leq-1\qquad\text{on }W:=\Kset_g\setminus\supp\sigma.
\end{equation}
To take boundary derivatives, we first test against a real
$\varphi\in C^\infty(S^gM)$. Set
\begin{equation}\label{eq:tested-rotation}
 h_\varphi(z):=\int_{S^gM}u_x(zv)\varphi(x,v)\,\dd\LiouvilleProb g(x,v)
 =\sum_{k\geq0}\langle u_k,\varphi\rangle z^k,\qquad |z|<1.
\end{equation}
Since $\varphi_{-k}$ decays rapidly in $C^\infty$, $h_\varphi$ is
holomorphic on the disk and smooth up to the circle. Its Fourier
series gives
\[
 h_\varphi(0)=\int_{S^gM}\varphi\,\dd\LiouvilleProb g,\qquad
 h_\varphi(e^{i\alpha})
 =\big\langle u,(x,v)\mapsto\varphi(x,e^{-i\alpha}v)\big\rangle.
\]
For $0\leq\varphi\in C_c^\infty(W)$, \eqref{eq:antipodal-kernel} gives
\[
 \Real h_\varphi(r)\geq\frac{1-r^2}{1+r^2}\,h_\varphi(0),
 \qquad 0\leq r<1.
\]
Both sides vanish at $r=1$ since
$\Real h_\varphi(1)=\langle\sigma,\varphi\rangle=0$.
Taking left derivatives at $1$ and using the Cauchy--Riemann equations,
we obtain
\[
 \langle Vq,\varphi\rangle
 =\left.\frac{\dd}{\dd\alpha}\right|_{\alpha=0}\Imag h_\varphi(e^{i\alpha})
 =\left.\frac{\dd}{\dd r}\right|_{r=1}\Real h_\varphi(r)
 \leq-h_\varphi(0).
\]
This proves \eqref{eq:angular-poisson} pointwise by smoothness of $q$ on $W$.

Now $W$ is flow-invariant and $Xq=0$. For any $z\in W$ the function $t\mapsto(Vq)(\geoflow gt z)$ would be a strictly negative
Jacobi solution, contrary to Lemma~\ref{lem:transport-jacobi}.
Thus $\Kset_g\subseteq\supp\sigma$. Both sets lift to their full
preimages under the orientation cover. Applying this to the measure
$\sigma_*$ from Proposition~\ref{prop:base} gives, downstairs,
\[
 \Kset_g\subseteq\supp\sigma_*\subseteq\NondegClosure g.
\]
Let $f$ be smooth and flow-invariant on $\Kset_g$. At a nondegenerate
periodic vector $z\in\Kset_g$, differentiating $f\circ\ReturnMap=f$
on a transverse disk $\Sigma$ gives $\dd(f|_\Sigma)_z(D_z\ReturnMap-I)=0$.
Since $D_z\ReturnMap-I$ is invertible by Definition~\ref{def:nondegenerate}
and $f$ is constant along the flow, $\dd f_z=0$. By density,
$f$ is locally constant on $\Kset_g$.
Reversing the orientation exchanges modes $k$ and $-k$, hence
replaces $u$ by $\overline u$ since $\sigma$ is real. Thus
$\Real u$ and $(\Imag u)^2$ descend to smooth first integrals on
$\Kset_g$. Both are locally constant, so $u$ is locally constant
by continuity. As $\Kset_g\ne\varnothing$, we have $u=a$ on
a nonempty open set for some $a\in\C$.

Let $U$ be the largest open set on which $u=a$ as a distribution.
For real $\varphi\in C_c^\infty(U)$, the boundary formula for
$h_\varphi$ in \eqref{eq:tested-rotation} gives
$h_\varphi(e^{i\alpha})=a\,h_\varphi(0)$ for all sufficiently small
$\alpha$, since the rotated support stays in $U$.
The difference $h_\varphi-a\,h_\varphi(0)$
therefore vanishes on a boundary arc. After a M\"obius map straightens the arc,
Schwarz reflection and the identity theorem \cite[Chapter~4, \S\S~3.2 and~6.5]{Ahlfors} give
the same equality for every $\alpha$. Varying $\varphi$ gives $u=a$ on every
rotation of $U$. Thus $U$ is invariant under fiber rotations
as well as the geodesic flow. These motions connect any two unit
vectors on a connected complete surface, by following a geodesic
between their base points and rotating at its endpoints. Hence
$u\equiv a$, and $u_0=1$ gives $\sigma=\LiouvilleProb g$,
also on the original surface by projection. In particular,
$\LiouvilleProb g=\sigma_*\in\NondegOrbitHull g$, and full support
gives $\NondegClosure g=S^gM$.
\end{proof}

\begin{remark}\label{rem:local-projection}
Density of nondegenerate periodic vectors in any nonempty open subset
of $\Kset_g$ already makes $\pi\push$ injective on even invariant
distributions (cf.~\cite{Flaminio,BLP}). Let $w$ be a real even invariant
distribution with $\pi\push w=0$. Then $w_0=0$, and the argument
for \eqref{eq:one-sided} gives $Xu=0$ for
$u=2\sum_{k>0}w_k$. The series in \eqref{eq:tested-rotation} still
defines $h_\varphi$ by rapid decay of the test modes. On the open
set in the hypothesis, regularity and the return map argument give
local constancy. Propagation now gives
$u\equiv u_0=0$, hence $w=\Real u=0$.
\end{remark}

\section{The case without conjugate points}\label{sec:periodic-approximation}
When $\Kset_g$ is empty, we use transverse intersections to
recover the angular distribution.

\begin{proposition}\label{prop:interior}
If $g\in\IntN g$, then $\LiouvilleProb g\in\OrbitHull g$.
\end{proposition}

Liouville probability uniquely maximizes the self-crossing rate on
$\AreaLifts g$ (Lemma~\ref{lem:maximum}). To attain this maximum we
recover lengths in nearby conformal metrics from intersections in
$g$ (Lemma~\ref{lem:length-intersection}), then use the conformal
variation \eqref{eq:length-area} to prescribe the area projection.

\subsection{Intersection distance and angular equidistribution}\label{sec:crossing-energy}
For unit directions $v,w$, the distance $|z^2-\zeta^2|$ in the
Poisson kernel \eqref{eq:antipodal-kernel} tends to
$|v^2-w^2|=2|v\wedge w|$ as $z=rv\to v$ with $\zeta=w$.
Half this chord length is the area of the parallelogram of translations
for which the two unit segments meet.
Fix $g\in\Met^\infty(M)$. For $0<s<\inj(M,g)/3$, let
$\CrossPairs s\subset S^gM\times S^gM$ be the set of ordered pairs
$(z,z')$ for which the geodesic arcs $\gamma_z|_{(0,s)}$ and
$\gamma_{z'}|_{(0,s)}$ intersect transversely. This is an open
condition, and the crossing is unique by uniqueness of short minimizing
segments. For any two flow-invariant probability measures $m,n$ on
$S^gM$, define their \textbf{crossing rate} by
\[
 I(m,n):=\frac1{s^2}(m\otimes n)(\CrossPairs s).
\]
For independent initial vectors with laws $m,n$, count transverse
crossings of the two complete geodesics by their time pairs in $\R^2$.
Subdivision into short arcs bounds the count on each bounded rectangle.
The count on an open rectangle is lower semicontinuous by transversality,
so the count on a half-open rectangle is Borel by approximation from
outside. Flow invariance makes the expected counting measure
translation invariant, hence a multiple of area. Evaluating it on
$(0,s)^2$ identifies the density as $I(m,n)$, independently of $s$.
Thus the count $N_{L,S}$ on $[0,L)\times[0,S)$ satisfies
\begin{equation}\label{eq:mean-count}
 \int N_{L,S}(z,w)\,\dd m(z)\,\dd n(w)=LS\,I(m,n).
\end{equation}

For $\sigma,\tau\in\AreaLifts g$, mixing the two measures in
equal proportions changes the average of their self-crossing rates by
$\tfrac14(2I(\sigma,\tau)-I(\sigma,\sigma)-I(\tau,\tau))$.
We shall see that this gain measures the difference between their
angular distributions.

\begin{lemma}\label{lem:maximum}
The \textbf{\upshape intersection distance}
\[
 d_I(\sigma,\tau)
 :=\bigl(2I(\sigma,\tau)-I(\sigma,\sigma)-I(\tau,\tau)\bigr)^{1/2}
\]
is a metric on $\AreaLifts g$. Moreover,
\begin{equation}\label{eq:maximum}
 I(\sigma,\sigma)+d_I(\sigma,\LiouvilleProb g)^2=\frac{2}{\pi\Ar g},
\end{equation}
so $\LiouvilleProb g$ uniquely maximizes the self-crossing rate on
$\AreaLifts g$.
\end{lemma}
\begin{proof}
Consider two unit segments in $T_xM$ with initial points
$0,\xi$ and directions $v,w$ (Figure~\ref{fig:crossing}). They meet
at times $u,t$ precisely when $uv=\xi+tw$. Thus the possible initial
displacements form the parallelogram
\[
 P(v,w):=\{uv-tw:0\leq u,t\leq1\},\qquad
 \operatorname{Area}P(v,w)=|v\wedge w|.
\]
Its interior describes transverse interior crossings and is empty for
parallel directions.

\begin{figure}[!htb]
\centering
\resizebox{.95\linewidth}{!}{\input{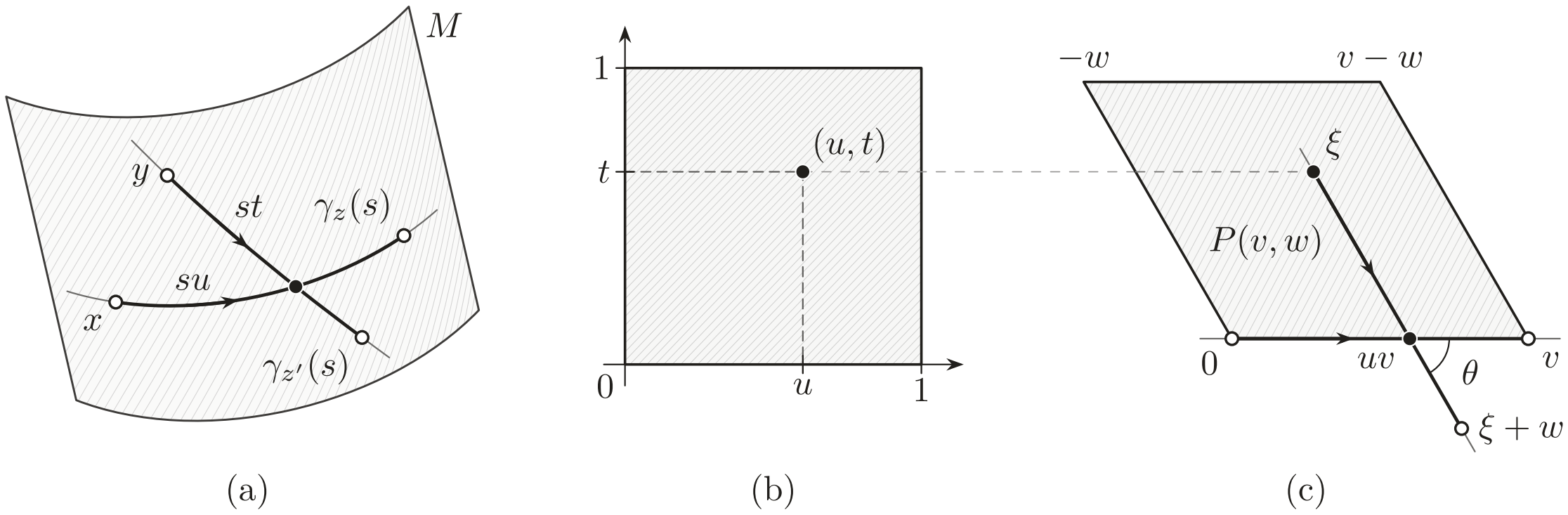}\unskip}
\caption[Crossings and the parallelogram of initial displacements]{%
The crossing times $su,st$ in (a) determine a point $(u,t)$
in the unit square (b). In the tangent plane limit, the map
$(u,t)\mapsto\xi=uv-tw$ carries the square and its hatching to the
parallelogram $P(v,w)$ of area $|\sin\theta|$ in (c).}
\label{fig:crossing}
\end{figure}

Writing $\dd\sigma(x,v)=\dd\sigma_x(v)\,\AreaProbElement g(x)$
and similarly for $\tau$, we first establish the \textbf{crossing formula}
\begin{equation}\label{eq:crossing-formula}
 I(\sigma,\tau)=\frac1{\Ar g}\int_M
 \iint_{S_x^gM\times S_x^gM}|v\wedge w|\,
 \dd\sigma_x(v)\,\dd\tau_x(w)\,\AreaProbElement g(x).
\end{equation}
Fix $z=(x,v)$ and identify nearby unit tangent circles with
$S^1$ by a smooth local orthonormal frame. A crossing requires the
second initial point $y$ to lie in $B_g(x,2s)$. Let $\Lambda_{x,s}$
be the image of $s^{-2}\tau|_{\pi^{-1}(B_g(x,2s))}$ under
\[
 (y,w)\longmapsto\left(s,\frac{\exp_x^{-1}(y)}s,w\right).
\]
For almost every $x$,
\[
 \Lambda_{x,s}\weak\Lambda_{x,0}
 :=\delta_0\otimes\frac{\dd\xi}{\Ar g}\otimes\dd\tau_x(w)
 \qquad\text{as }s\downarrow0
\]
on $[0,s_0]\times\overline B(0,2)\times S^1$ for $s_0>0$ sufficiently
small, where $\dd\xi$ denotes Euclidean area on $T_xM$.
To see this, take $x$ to be a common Lebesgue point of
$f_\psi(y):=\int\psi\,\dd\tau_y$ for a countable dense family of
$\psi\in C(S^1)$. For a continuous product test $a(s,\xi)\psi(w)$,
replacing $f_\psi(y)$ by $f_\psi(x)$ incurs an error bounded by
\[
 \frac{\norm{a}_\infty}{s^2\Ar g}\int_{B_g(x,2s)}
 |f_\psi(y)-f_\psi(x)|\,\areaform g(y)=o(1).
\]
The convergence follows by the change of variables $y=\exp_x(s\xi)$
and uniform approximation.

Let $\mathcal E_{x,v}$ be the set of triples $(s,\xi,w)$ for
which the rescaled arcs intersect transversely in their interiors,
with section at $s=0$ given by $\xi\in\operatorname{int}P(v,w)$.
The rescaled arcs extend continuously in $C^1$ to the segments
$u\mapsto uv$ and $t\mapsto\xi+tw$. Since transverse interior
crossings and disjointness of compact segments persist under small
perturbations,
\[
 \partial\mathcal E_{x,v}\cap\{s=0\}
 \subseteq\{(0,\xi,w):\xi\in\partial P(v,w)\}.
\]
For every $w$, the boundary of $P(v,w)$ has zero area, even when
it degenerates to a segment. Hence $\Lambda_{x,0}(\partial\mathcal
E_{x,v})=0$ by Fubini's theorem. The Portmanteau theorem
\cite[Theorem~2.1]{Billingsley} gives
\[
 \lim_{s\downarrow0}\frac{\tau(\CrossPairs s(z))}{s^2}
 =\Lambda_{x,0}(\mathcal E_{x,v})
 =\frac1{\Ar g}\int_{S_x^gM}|v\wedge w|\,\dd\tau_x(w),
\]
where $\CrossPairs s(z)=\{z':(z,z')\in\CrossPairs s\}$.
Since $s^{-2}\tau(\CrossPairs s(z))\leq
s^{-2}\bar{\mathrm A}_g(B_g(x,2s))$ is uniformly bounded, integration
against $\sigma$ and dominated convergence prove
\eqref{eq:crossing-formula}.

For $\tau=\LiouvilleProb g$, the preceding limit holds at every
$x$. Thus, for every flow-invariant probability measure $m$,
regardless of its projection,
\begin{equation}\label{eq:liouville-crossing}
 I(m,\LiouvilleProb g)
 =\frac1{2\pi\Ar g}\int_0^{2\pi}|\sin\theta|\,\dd\theta
 =\frac2{\pi\Ar g}.
\end{equation}
This is also the transverse Liouville flux per unit length
(cf.~\cite[Lemma~0.7]{MazSantalo}).

The parallelogram in Figure~\ref{fig:crossing} leads naturally to
Minkowski addition. For a unit direction $w$, let $S_w$ be the
centered segment of length $\pi$ perpendicular to $w$.
Given an even probability measure $\nu$ on $S^1$, let $K_\nu$ be the
centrally symmetric compact convex set with \textbf{support function}
\[
 h_\nu(v):=\frac{\pi}{2}\int_{S^1}|v\wedge w|\,\dd\nu(w).
\]
For $\nu=\sum_i p_i\delta_{w_i}$, we have $K_\nu=\sum_i p_iS_{w_i}$.
The general case follows by weak approximation, since the support
functions converge uniformly. Every $K_\nu$ has perimeter $2\pi$ by
Cauchy's perimeter formula, counting a segment twice. The uniform
probability $\lambda=\dd\theta/(2\pi)$ gives the unit disk.

Write $V(K,L)$ for the \textbf{mixed area}, normalized by
\[
 \operatorname{Area}(K+tL)=\operatorname{Area}(K)+2tV(K,L)
 +t^2\operatorname{Area}(L).
\]
Since $S_v+S_w$ is a parallelogram of area $\pi^2|v\wedge w|$,
bilinearity and continuity of mixed area \cite[\S~4]{BLYZ} give
\begin{equation}\label{eq:angular-area}
 \frac{V(K_\nu,K_\eta)}{\pi}
 =\frac{\pi}{2}\iint|v\wedge w|\,\dd\nu(v)\,\dd\eta(w)
 =\int h_\nu\,\dd\eta.
\end{equation}
In angular coordinates,
$(\partial_\theta^2+1)|\sin\theta|=2(\delta_0+\delta_\pi)$.
By antipodal symmetry,
\begin{equation}\label{eq:support-measure}
 h_\nu''+h_\nu=2\pi\nu
\end{equation}
in the sense of distributions. Since $h_\nu$ is Lipschitz and
$H^1(S^1)\hookrightarrow C^0(S^1)$, we may test
\eqref{eq:support-measure} against $h_\eta$ by smooth approximation.
Thus
\[
 \frac{V(K_\nu,K_\eta)}{\pi}
 =\int_{S^1}(h_\nu h_\eta-h_\nu'h_\eta')\,\dd\lambda.
\]

Put $f_\nu=h_\nu-1$. The common perimeter and central symmetry imply
that $f_\nu$ has zero mean and period $\pi$. On this subspace of
$H^1(S^1)$, the bilinear form
\[
 Q(f,k):=\int_{S^1}(f'k'-fk)\,\dd\lambda
\]
is an inner product, since Wirtinger's inequality gives
\begin{equation}\label{eq:angular-wirtinger}
 Q(f,f)\geq3\int_{S^1} f^2\,\dd\lambda.
\end{equation}
See also \cite[\S~2.2, Proposition~2.4]{DebinFillastre} for the
corresponding Hilbert space structure in convex geometry.

Since $\sigma$ and $\tau$ are invariant under velocity reversal,
their conditional measures are even almost everywhere.
Combining \eqref{eq:crossing-formula} and \eqref{eq:angular-area},
we obtain
\begin{equation}\label{eq:mixed-crossing}
 \begin{aligned}
 \frac{\pi\Ar g}{2}I(\sigma,\tau)
 &=\int_M\frac{V(K_{\sigma_x},K_{\tau_x})}{\pi}\,\AreaProbElement g(x)\\
 &=1-\int_M Q(f_{\sigma_x},f_{\tau_x})\,\AreaProbElement g(x).
 \end{aligned}
\end{equation}
Consequently,
\[
 \frac{\pi\Ar g}{2}d_I(\sigma,\tau)^2
 =\int_M\norm{f_{\sigma_x}-f_{\tau_x}}_Q^2\,\AreaProbElement g(x).
\]
The integrand is independent of the choice of orthonormal frame.
The triangle inequality follows from Minkowski's inequality, and
\eqref{eq:support-measure} shows that vanishing distance implies
equality of the measures. Finally, \eqref{eq:maximum} follows from
$f_\lambda=0$ and \eqref{eq:mixed-crossing}.
\end{proof}

\begin{figure}[!htb]
\centering
\resizebox{.96\linewidth}{!}{\input{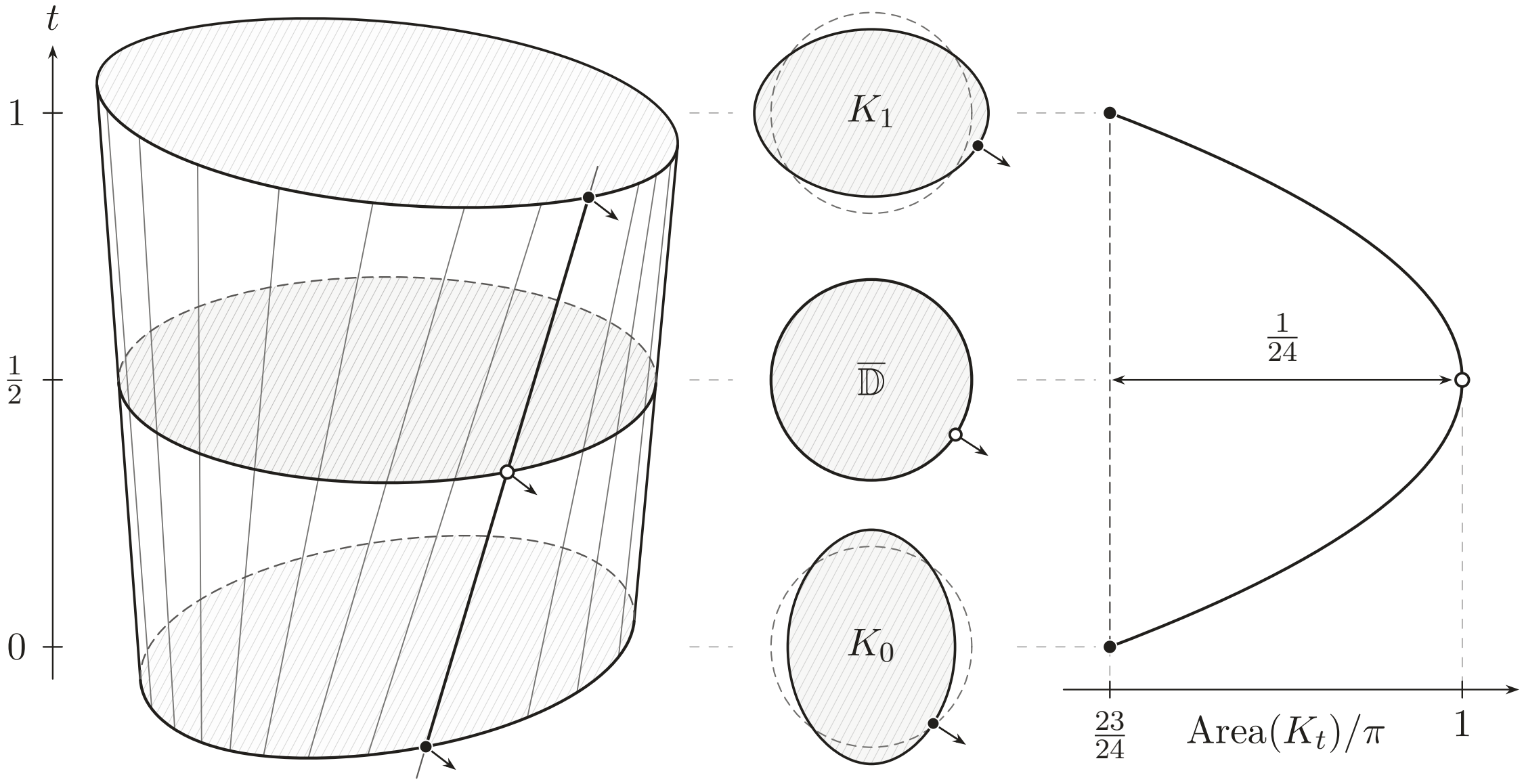}\unskip}
\caption[Minkowski interpolation at fixed perimeter]{%
The second angular density in Example~\ref{ex:herglotz} and its quarter-turn give the two end sections.
The highlighted ruling joins points with the same outward normal.
Every section has perimeter $2\pi$.
The disk at $t=\tfrac12$ has normalized area $1$, exceeding that of either end section by $1/24$.}
\label{fig:angular-area}
\end{figure}

By \eqref{eq:mixed-crossing}, the \textbf{crossing deficit} of
$\sigma\in\AreaLifts g$ is precisely the mean normalized
isoperimetric deficit of the corresponding convex sets,
\begin{equation}\label{eq:crossing-deficit}
 \begin{aligned}
 D_g(\sigma)
 &:=1-\frac{I(\sigma,\sigma)}{I(\LiouvilleProb g,\LiouvilleProb g)}
 =\frac{\pi\Ar g}{2}d_I(\sigma,\LiouvilleProb g)^2\\
 &=\int_M Q(f_{\sigma_x},f_{\sigma_x})\,\AreaProbElement g(x)\\
 &=\int_M\left(1-\frac{\operatorname{Area}(K_{\sigma_x})}{\pi}\right)
             \AreaProbElement g(x).
 \end{aligned}
\end{equation}
In Figure~\ref{fig:angular-area}, we mix the second angular density in
Example~\ref{ex:herglotz} with its quarter-turn. Writing
\[
 \dd\nu_t(\theta)=\left(1+\left(\tfrac12-t\right)\cos(2\theta)\right)
 \dd\lambda(\theta),\qquad 0\leq t\leq1,
\]
we obtain $K_t:=K_{\nu_t}=(1-t)K_0+tK_1$ by linearity in $\nu$
(cf.~\mbox{\cite[Proposition~3.2]{MarckertRenault}}).
Equations \eqref{eq:angular-area} and \eqref{eq:support-measure} give
\[
 h_t(\theta):=h_{\nu_t}(\theta)=1-\frac{1-2t}{6}\cos(2\theta),
 \qquad \frac{\operatorname{Area}(K_t)}{\pi}=1-\frac{(1-2t)^2}{24}.
\]
The point $\Gamma_t(\theta)=(h_t+ih_t')e^{i\theta}$ with outward
normal $e^{i\theta}$ moves along a straight line as $t$ varies.

How far must the mass on each circle travel to become uniform?

\begin{corollary}[Sharp quantitative rigidity]\label{cor:angular-rigidity}
Let $W_2$ denote the Wasserstein distance of order two on each
unit tangent circle $S_x^gM$, equipped with the angular distance
$d_{\angle}(v,w)=\arccos g_x(v,w)$. For every $\sigma\in\AreaLifts g$,
\begin{equation}\label{eq:angular-rigidity}
 \frac34 D_g(\sigma)
 \leq\int_M W_2(\sigma_x,\lambda)^2\,\AreaProbElement g(x)
 \leq D_g(\sigma).
\end{equation}
Both constants are optimal over all closed surfaces and metrics.
Equality in the upper bound holds if and only if
$\sigma=\LiouvilleProb g$. Equality in the lower bound holds if and
only if, for almost every $x$, the angular distribution has the form
\[
 \dd\sigma_x(\theta)=\bigl(1+\Real(c_xe^{2i\theta})\bigr)
 \frac{\dd\theta}{2\pi},\qquad c_x\in\overline{\mathbb D},
\]
or equivalently, its Herglotz transform \eqref{eq:herglotz-short}
satisfies $u_x(z)=1+c_xz^2$.
\end{corollary}
\begin{proof}
Fix an even probability measure $\nu$ on $S^1$. Put $f=h_\nu-1$
and let $F$ be its mean-zero periodic primitive. Both $f$ and $F$
have period $\pi$. By \eqref{eq:support-measure}, we have the
distributional identity
\[
 (f'+F)'=2\pi(\nu-\lambda).
\]
By Graham's identity
\cite[Proposition~2 and the proof of Lemma~5]{Graham}, the
Wasserstein distance from any probability measure on $\R/\mathbb Z$
to the uniform probability is the $L^2$ norm of the mean-zero
primitive of their difference. Under $\theta=2\pi t$, this primitive
is $(f'+F)(2\pi t)/(2\pi)$, while distances are multiplied by $2\pi$.
Hence
\[
 W_2(\nu,\lambda)^2=\int_{S^1}(f'+F)^2\,\dd\lambda.
\]
The primitive $f'+F$ has bounded variation even when $\nu$ has atoms.

Writing $D(\nu)=Q(f,f)$, integration by parts gives
\begin{equation}\label{eq:transport-deficit}
 D(\nu)=W_2(\nu,\lambda)^2+Q(F,F).
\end{equation}
The upper bound follows from \eqref{eq:angular-wirtinger}, with
equality precisely when $F=0$, or equivalently $\nu=\lambda$.
For the lower bound, completing the square gives
\[
 \begin{aligned}
 4W_2(\nu,\lambda)^2-3D(\nu)
 &=\int_{S^1}(F''+4F)^2\,\dd\lambda\\
 &\quad+3\int_{S^1}(F'^2-4F^2)\,\dd\lambda\geq0
 \end{aligned}
\]
by Wirtinger's inequality. Equality holds precisely when $F''+4F=0$.
Equivalently, $f=F'$ is a linear combination of $\cos(2\theta)$ and
$\sin(2\theta)$. By \eqref{eq:support-measure},
\[
 \dd\nu=(1-3f)\,\dd\lambda,
\]
which gives the asserted density, with $|c_x|\leq1$ by nonnegativity.
The equivalent characterization by the Herglotz transform follows
from \eqref{eq:herglotz-short}. Integrating over $M$ proves
\eqref{eq:angular-rigidity} and both equality statements.

To see sharpness, choose a parallel orthonormal frame on a flat
torus and consider
\[
 \dd\sigma(x,\theta)=\bigl(1+a\cos(n\theta)\bigr)
 \,\dd\lambda(\theta)\,\AreaProbElement g(x),
 \qquad 0<a<1,\quad n=2,4,\ldots.
\]
The geodesic flow preserves $\theta$ and acts by translations on the
base. Since $n$ is even, $\sigma\in\AreaLifts g$.
Equation~\eqref{eq:support-measure} gives
\[
 f(\theta)=-\frac{a}{n^2-1}\cos(n\theta),\qquad
 F(\theta)=-\frac{a}{n(n^2-1)}\sin(n\theta).
\]
Consequently,
\[
 D_g(\sigma)=\frac{a^2}{2(n^2-1)},\qquad
 \int_M W_2(\sigma_x,\lambda)^2\,\AreaProbElement g(x)
 =\frac{a^2}{2n^2}.
\]
The ratio of the mean squared transport cost to the deficit is
$1-1/n^2$, which tends to $1$ as $n\to\infty$. Taking $n=2$ and
$a=1/2$, we recover the second angular distribution in
Example~\ref{ex:herglotz}, with crossing deficit $1/24$ and squared
transport cost $1/32$, attaining the lower bound.
\end{proof}

\subsection{Lengths and intersections on the universal cover}\label{sec:long-arcs}
The cost of replacing a long arc by a closed geodesic can be
estimated at its two endpoints.

\begin{lemma}\label{lem:euler}
If $g\in\IntN g$, then $\chi(M)<0$.
\end{lemma}
\begin{proof}
For any metric without conjugate points, each lifted geodesic
segment minimizes uniquely on the universal cover. Indeed, the exponential map
at any point is a local diffeomorphism. Its pullback metric on
the tangent plane is complete, since the Gauss lemma bounds
the radial coordinate of any Cauchy sequence and closed Euclidean
disks are compact. The resulting local isometry is a covering
of the simply connected universal cover, hence a diffeomorphism.
The universal cover is a plane, so $\chi(M)\le0$. If
$\chi(M)=0$, the surface is a torus or a Klein bottle.
By Hopf's theorem \cite{Hopf}, applied on the orientation cover
in the latter case, any metric without conjugate points on this
surface is flat. For nonconstant $u$ the curvature of
$e^{2tu}g$ is $-te^{-2tu}\Delta_g u$, which is nonzero somewhere
for every $t\ne0$. This contradicts the relative interior hypothesis.
\end{proof}

Fix $g\in\IntN g$. By Lemma~\ref{lem:euler} and uniformization,
we may equip $M$ with an auxiliary hyperbolic metric $g_0$.
Identify $\widetilde M$ with $\mathbb H^2$ and write $\Gamma$ for
the deck group and $d_0$ for hyperbolic distance. The estimates
below apply to any $h\in\Noc$ on a surface with $\chi(M)<0$.
We write $\widetilde h$ for the lifted metric and $I_h$ for the
crossing rate in $h$.
For each nontrivial free homotopy class $a$ choose a closed
$h$-geodesic $\gamma_a^h$ in $a$ and denote its symmetrized orbital
probability by $\bar\nu_a^h$. Such a geodesic exists by length
minimization. A constant-speed minimizing sequence has a uniformly
convergent subsequence. Short joining segments preserve the class
and local shortening gives a geodesic. If $A\in\Gamma$ represents
$a$, the geodesic lifts to an axis of $A$, a line on which $A$ acts
by translation through one period. Since the axis minimizes upstairs,
its period equals $\lim_{n\to\infty}d_{\widetilde h}(x,A^nx)/n$
for $x$ on the axis. The triangle inequality makes the limit
independent of $x$. Thus all geodesic representatives have the same length
$\Len h(a)$, counted with multiplicity.

For two lifted arcs $a,b$, let $N(a,b)$ count the transverse
intersections of their projections to $M$. We count parameter pairs,
including the initial but excluding the final time on each arc.
In particular, each traversal of a periodic orbit is counted separately.

\begin{lemma}[Intersection numbers]\label{lem:arc-count}
Let $a,b$ be lifted $g$-geodesic segments and $c,e$ lifted
$h$-geodesic segments, where $g,h$ have no conjugate points.
If the corresponding endpoints of $a,c$ and of $b,e$ are at
$d_0$-distance at most $H$, then
\[
 |N(a,b)-N(c,e)|\leq C_H\bigl(1+\Len h(c)+\Len g(b)\bigr),
\]
with $C_H$ locally uniform in the metrics and independent of
the lengths and positions of the arcs.

For any two nontrivial free homotopy classes $a,c$, the
number $i(a,c)$ of transverse intersections of $\gamma_a^h$ and
$\gamma_c^h$, counted with multiplicity, is independent of the metric
and the chosen representatives. Moreover,
\begin{equation}\label{eq:periodic-crossing}
 I_h(\bar\nu_a^h,\bar\nu_c^h)
 =\frac{i(a,c)}{\Len h(a)\Len h(c)}.
\end{equation}
\end{lemma}
\begin{proof}
Each lifted segment minimizes in its own metric and hence is a
quasi-geodesic in $\mathbb H^2$ with locally uniform constants.
By the Morse lemma~\cite[Theorem~1.1]{GouezelShchur}, it stays at
bounded Hausdorff distance from its hyperbolic chord.
Corresponding chords are within $H$ of one another by convexity.
Join $a$ to $c$ and $b$ to $e$ pointwise by hyperbolic segments.
Convexity of the neighborhoods of a chord keeps these homotopies
within bounded distance of $c$ and $b$, respectively.
For each $B\in\Gamma$ compare $a,Bb$ with $c,Be$. Unless an
endpoint meets the opposite arc during the homotopy, intersection
parity is preserved (Figure~\ref{fig:endpoints}). In plane
coordinates this is the mod-two degree at zero of the difference
of the two arcs on the parameter square. At either end of the
homotopy both segments minimize uniquely in a common metric.
They cross at most once, and a tangency would put an endpoint on
the other segment. Thus the counts agree for every nonexceptional $B$.

\begin{figure}[!htb]
\centering
\resizebox{.82\linewidth}{!}{
\begingroup
\definecolor{ink}{HTML}{211F1C}
\definecolor{silk}{HTML}{F7F7F6}
\color{ink}
\begin{tikzpicture}[x=1bp,y=1bp,inner sep=.35bp,outer sep=0bp,
 line cap=round,line join=round,font=\fontsize{10.95}{12}\selectfont,
 old/.style={draw=ink,line width=.695bp,dash pattern=on 3.1bp off 1.88bp},
 now/.style={draw=ink,line width=.84bp},
 tail/.style={draw=ink!66,line width=.42bp},
 side/.style={draw=ink!85,line width=.53bp},
 lead/.style={draw=ink!83,line width=.4bp},
 mid/.style={draw=ink!64,line width=.39bp}]
\def\tip#1{\fill[ink] #1 circle (1.35bp);}
\def\crosspt#1{\filldraw[fill=ink,draw=white,line width=.4bp] #1 circle (2.04bp);}
\def\contact#1{\filldraw[fill=white,draw=ink,line width=.82bp] #1 circle (2.1bp);}

\begin{scope}[shift={(0bp,0bp)}]
\def\band{(4,34) .. controls (56,53) and (126,21) .. (191,41) -- (198,87) .. controls (132,53) and (72,90) .. (11,74) -- cycle}
\fill[silk]\band;
\begin{scope}
\clip \band;
\foreach \p in {-55,-52.6,...,205}{\draw[ink!21,line width=.165bp] (\p,0)--++(92,174);}
\end{scope}
\draw[tail] (-4.7123,30.2348) .. controls (-1.8695,31.6683) and (1.036,32.917) .. (4,34);
\draw[tail] (191,41) .. controls (194.705,42.14) and (198.3938,43.4489) .. (202.062,44.9459);
\draw[tail] (0.558,70.7244) .. controls (4.0428,72.0038) and (7.523,73.088) .. (11,74);
\draw[tail] (198,87) .. controls (201.762,88.938) and (205.5435,91.1067) .. (209.3458,93.529);
\draw[side] (4,34)--(11,74);
\draw[side] (191,41)--(198,87);
\draw[old] (4,34) .. controls (56,53) and (126,21) .. (191,41);
\draw[now] (11,74) .. controls (72,90) and (132,53) .. (198,87);
\draw[old] (64,1) .. controls (102,30) and (120,70) .. (134,117);
\draw[now] (64,1) .. controls (74,46) and (93,90) .. (134,117);
\tip{(4,34)}
\tip{(191,41)}
\tip{(11,74)}
\tip{(198,87)}
\tip{(64,1)}
\tip{(134,117)}
\crosspt{(98.1397,36.5937)}
\crosspt{(92.7616,74.7684)}
\node[below=5.1bp] at (29.9053,39.5928) {$a$};
\node[above=4.6bp] at (39.319,78.0818) {$c$};
\node[below right=2.4bp] at (85.4422,20.6883) {$Bb$};
\node[above left=2.2bp] at (69.5444,22.4577) {$Be$};
\node[] at (101,-13) {(a)};
\end{scope}

\begin{scope}[shift={(235bp,0bp)}]
\def\band{(4,34) .. controls (56,53) and (126,21) .. (191,41) -- (198,87) .. controls (132,53) and (72,90) .. (11,74) -- cycle}
\fill[silk]\band;
\begin{scope}
\clip \band;
\foreach \p in {-55,-52.6,...,205}{\draw[ink!21,line width=.165bp] (\p,0)--++(92,174);}
\end{scope}
\draw[tail] (-4.7123,30.2348) .. controls (-1.8695,31.6683) and (1.036,32.917) .. (4,34);
\draw[tail] (191,41) .. controls (194.705,42.14) and (198.3938,43.4489) .. (202.062,44.9459);
\draw[tail] (0.558,70.7244) .. controls (4.0428,72.0038) and (7.523,73.088) .. (11,74);
\draw[tail] (198,87) .. controls (201.762,88.938) and (205.5435,91.1067) .. (209.3458,93.529);
\draw[side] (4,34)--(11,74);
\draw[side] (191,41)--(198,87);
\draw[mid] (7.5,54) .. controls (64,71.5) and (129,37) .. (194.5,64);
\draw[old] (4,34) .. controls (56,53) and (126,21) .. (191,41);
\draw[now] (11,74) .. controls (72,90) and (132,53) .. (198,87);
\draw[old] (66,1) .. controls (91,10) and (112,31) .. (117.035,53.832);
\draw[now] (66,1) .. controls (76,24) and (96,42) .. (117.035,53.832);
\tip{(4,34)}
\tip{(191,41)}
\tip{(11,74)}
\tip{(198,87)}
\tip{(66,1)}
\crosspt{(109.4797,35.5768)}
\node[below=5.1bp] at (29.9053,39.5928) {$a$};
\node[above=4.6bp] at (39.319,78.0818) {$c$};
\node[below right=2.4bp] at (100.5979,23.9086) {$Bb$};
\node[above left=2.2bp] at (78.8448,22.0945) {$Be$};
\contact{(117.035,53.832)}
\node[below right=3.55bp] at (117.035,53.832) {$BQ$};
\node[] at (101,-13) {(b)};
\end{scope}
\end{tikzpicture}
\endgroup\unskip}
\caption[Comparison of crossings in the universal cover]{%
The dashed arcs $a,Bb$ deform to the solid arcs $c,Be$, respectively.
In (a) each pair crosses once. In (b) the crossing disappears as the
intermediate arc (thin line) passes through the fixed endpoint $BQ$
(open circle).}
\label{fig:endpoints}
\end{figure}
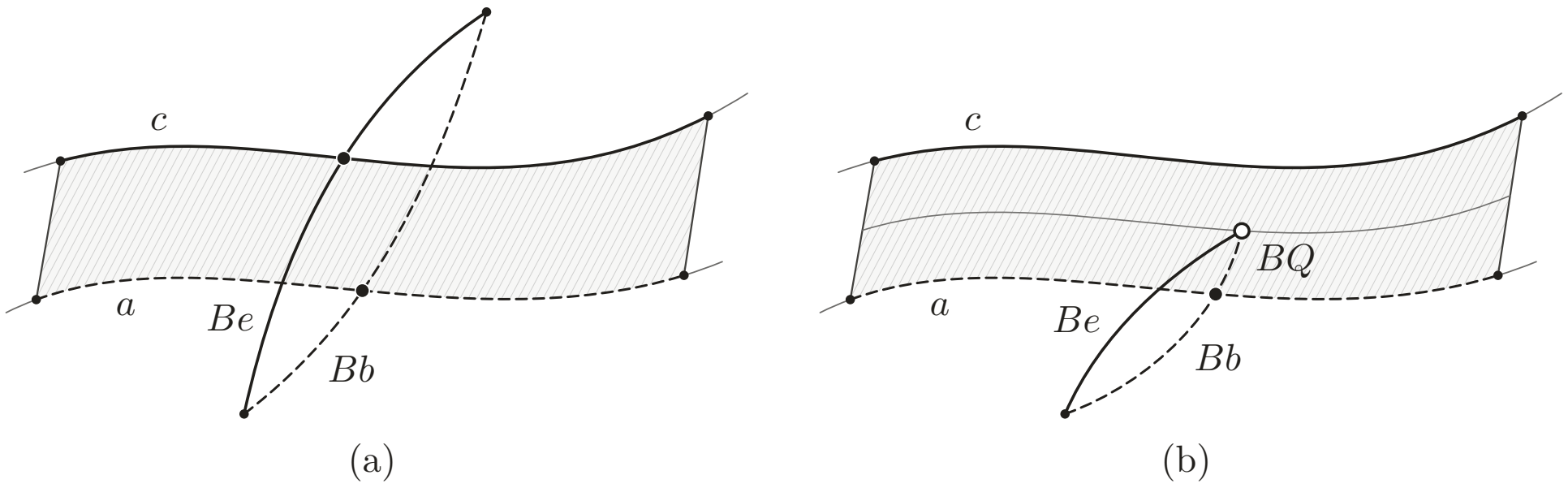

In the exceptional case, $B^{-1}P$ lies within bounded distance of
$b$ for an endpoint $P$ of $c$, or $BQ$ lies within bounded distance
of $c$ for an endpoint $Q$ of $b$. The two neighborhoods are covered by
$O_H(1+\Len h(c)+\Len g(b))$ balls of fixed radius, each containing
a uniformly bounded number of points of any deck orbit by the positive
injectivity radius of $g_0$. Each exceptional $B$ changes the count
by at most one.
Since each parameter pair downstairs determines one $B$, this
proves the estimate.

For each class lift the two representatives to axes of the same
deck transformation. Over $n$ periods the corresponding endpoints
stay a fixed distance apart. The error is therefore $O(n)$, whereas
the counts are $n^2$ times their one-period values. Division by
$n^2$ proves independence of the metric and representatives,
including for two representatives of the same class.
Each transverse self-intersection of a primitive curve contributes
two ordered pairs.
Over full half-open periods, shifting the starting points or
reversing either direction preserves the count. Hence
\eqref{eq:mean-count} gives \eqref{eq:periodic-crossing}.
\end{proof}

The next lemma controls the two ends of a lifted arc. It makes
no assumption on recurrence of the initial vector.

\begin{lemma}[Approximation by a period]\label{lem:period-segment}
Let $h\in\Noc$ and $\chi(M)<0$. Every sufficiently long lifted
$h$-geodesic segment $\widetilde\alpha$ from $x$ to $y$ admits
a nontrivial deck transformation $A$ and a point $p$ on an
$\widetilde h$-axis of $A$ such that
\begin{equation}\label{eq:period-connectors}
 d_{\widetilde h}(x,p)+d_{\widetilde h}(y,Ap)\leq R .
\end{equation}
The threshold and $R$ are locally uniform in $h$. For fixed $x,y$
the same $A$ works for all nearby metrics without conjugate points,
with $p$ chosen on the corresponding axis. In particular
$d_0(x,p)+d_0(y,Ap)\leq H$ for a locally uniform $H$.
\end{lemma}
\begin{proof}
Let $\Gamma^+$ be the orientation-preserving subgroup of $\Gamma$.
By cocompactness, after a deck translation we may assume that $x$
is within bounded $d_0$-distance of an origin $o$. Choose
$B\in\Gamma^+$ with $Bo$ within the same bound of $y$.
As the length of the arc tends to infinity, so does $d_0(o,Bo)$ by
uniform equivalence of the metrics. We seek a bounded correction
$A=Bf$ whose hyperbolic axis passes near $o$ (cf.~\cite[\S~4.2]{DGLM}).

\begin{figure}[!htb]
\centering
\resizebox{.86\linewidth}{!}{\begingroup
\definecolor{ink}{HTML}{211F1C}
\definecolor{indigo}{HTML}{474643}
\definecolor{oxide}{HTML}{252423}
\definecolor{silk}{HTML}{F7F7F6}
\color{ink}
\begin{tikzpicture}[x=1bp,y=1bp,line cap=round,line join=round,inner sep=.3pt,
 longarc/.style={draw=ink,line width=0.9464bp},
 shortarc/.style={draw=oxide,line width=1.04bp},
 even/.style={draw=indigo,line width=0.5096bp},
 odd/.style={draw=oxide,line width=0.6552bp,dash pattern=on 3.2bp off 1.55bp}]
\begin{scope}
\clip (-220.11,-85.9005) rectangle (220.11,85.9005);
\fill[silk] (-175.95,15.453) .. controls (-59.4639,7.9851) and (58.0012,19.9689) .. (165.6,50.298) .. controls (155.7153,39.2785) and (151.3918,26.4777) .. (153.2516,13.7371) .. controls (155.1115,0.9966) and (163.0587,-11.0271) .. (175.95,-20.604) .. controls (59.9634,-15.5659) and (-56.46,-24.1323) .. (-167.9,-45.9045) .. controls (-160.2371,-36.233) and (-156.924,-25.3219) .. (-158.35,-14.453) .. controls (-159.7759,-3.5841) and (-165.8818,6.7909) .. (-175.95,15.453) -- cycle;
\begin{scope}
\clip (-175.95,15.453) .. controls (-59.4639,7.9851) and (58.0012,19.9689) .. (165.6,50.298) .. controls (155.7153,39.2785) and (151.3918,26.4777) .. (153.2516,13.7371) .. controls (155.1115,0.9966) and (163.0587,-11.0271) .. (175.95,-20.604) .. controls (59.9634,-15.5659) and (-56.46,-24.1323) .. (-167.9,-45.9045) .. controls (-160.2371,-36.233) and (-156.924,-25.3219) .. (-158.35,-14.453) .. controls (-159.7759,-3.5841) and (-165.8818,6.7909) .. (-175.95,15.453) -- cycle;
\foreach \a in {-350,-347.6,...,350}{\draw[ink!21, line width=.165bp] (\a,-87)--++(92,174);}
\end{scope}
\draw[even] (-128.8886,-68) .. controls (-114.6965,-49.1448) and (-108.1127,-28.2005) .. (-109.771,-7.1834) .. controls (-111.4293,13.8336) and (-121.2738,34.2155) .. (-138.3569,52);
\draw[even] (-85.9362,-70) .. controls (-78.3995,-48.6214) and (-76.4733,-26.5508) .. (-80.241,-4.7441) .. controls (-84.0088,17.0626) and (-93.4148,38.2836) .. (-108.0519,58);
\draw[even] (-39.3268,-62) .. controls (-38.8053,-21.6097) and (-48.1683,18.572) .. (-67.0558,57);
\draw[even] (8.541,-65) .. controls (-0.2198,-23.2295) and (-10.0276,18.4429) .. (-20.8782,60);
\draw[even] (56.3129,-62) .. controls (39.6992,-22.2708) and (31.6003,18.7934) .. (32.2514,60);
\draw[even] (93.7171,-55) .. controls (70.2598,-16.6299) and (64.1008,25.3823) .. (75.9784,66);
\draw[even] (137.4688,-56) .. controls (117.6461,-36.5143) and (106.2376,-13.8458) .. (104.4635,9.581) .. controls (102.6894,33.0078) and (110.6165,56.3116) .. (127.3968,77);
\draw[odd] (-170.446,55) .. controls (-158.3191,44.8916) and (-150.9483,32.6666) .. (-149.2425,19.8321) .. controls (-147.5366,6.9977) and (-151.5702,-5.8851) .. (-160.846,-17.2277) .. controls (-170.1218,-28.5703) and (-184.2342,-37.8769) .. (-201.4432,-44);
\draw[odd] (203.3441,-12) .. controls (185.3488,-7.8682) and (169.5506,-0.3976) .. (157.8524,9.512) .. controls (146.1542,19.4216) and (139.0547,31.3476) .. (137.4091,43.8536) .. controls (135.7635,56.3597) and (139.6419,68.9124) .. (148.5773,80);
\draw[longarc] (-175.95,15.453) .. controls (-59.4639,7.9851) and (58.0012,19.9689) .. (165.6,50.298);
\draw[longarc] (-167.9,-45.9045) .. controls (-56.46,-24.1323) and (59.9634,-15.5659) .. (175.95,-20.604);
\draw[shortarc] (-175.95,15.453) .. controls (-165.8818,6.7909) and (-159.7759,-3.5841) .. (-158.35,-14.453) .. controls (-156.924,-25.3219) and (-160.2371,-36.233) .. (-167.9,-45.9045);
\draw[shortarc] (165.6,50.298) .. controls (155.7153,39.2785) and (151.3918,26.4777) .. (153.2516,13.7371) .. controls (155.1115,0.9966) and (163.0587,-11.0271) .. (175.95,-20.604);
\filldraw[fill=indigo,draw=white,line width=.38bp] (-114.0409,13.3096) circle (1.7278bp);
\filldraw[fill=indigo,draw=white,line width=.38bp] (-112.7448,-36.2679) circle (1.7278bp);
\filldraw[fill=indigo,draw=white,line width=.38bp] (-84.7699,13.5605) circle (1.7278bp);
\filldraw[fill=indigo,draw=white,line width=.38bp] (-78.4631,-31.3991) circle (1.7278bp);
\filldraw[fill=indigo,draw=white,line width=.38bp] (-50.3787,14.893) circle (1.7278bp);
\filldraw[fill=indigo,draw=white,line width=.38bp] (-41.3431,-27.0681) circle (1.7278bp);
\filldraw[fill=indigo,draw=white,line width=.38bp] (-10.247,17.8787) circle (1.7278bp);
\filldraw[fill=indigo,draw=white,line width=.38bp] (-0.5346,-23.4132) circle (1.7278bp);
\filldraw[fill=indigo,draw=white,line width=.38bp] (34.0203,22.996) circle (1.7278bp);
\filldraw[fill=indigo,draw=white,line width=.38bp] (42.261,-20.8044) circle (1.7278bp);
\filldraw[fill=indigo,draw=white,line width=.38bp] (70.1241,28.6301) circle (1.7278bp);
\filldraw[fill=indigo,draw=white,line width=.38bp] (77.2869,-19.5911) circle (1.7278bp);
\filldraw[fill=indigo,draw=white,line width=.38bp] (106.5006,35.6886) circle (1.7278bp);
\filldraw[fill=indigo,draw=white,line width=.38bp] (111.6408,-19.2022) circle (1.7278bp);
\filldraw[draw=oxide,line width=.83bp,fill=white] (-148.8606,14.067) circle (1.9398bp);
\filldraw[fill=oxide,draw=white,line width=.3bp] (-158.4063,-14.0409) circle (1.8338bp);
\filldraw[draw=oxide,line width=.83bp,fill=white] (137.5512,42.8619) circle (1.9398bp);
\filldraw[fill=oxide,draw=white,line width=.3bp] (153.2496,13.7508) circle (1.8338bp);
\fill[ink] (-175.95,15.453) circle (1.6112bp);
\fill[ink] (165.6,50.298) circle (1.6112bp);
\fill[ink] (-167.9,-45.9045) circle (1.6112bp);
\fill[ink] (175.95,-20.604) circle (1.6112bp);
\end{scope}
\node[ink] at (-182.15,22.053) {$x$};
\node[ink] at (-173.2,-53.2045) {$p$};
\node[ink] at (183.95,-27.504) {$Ap$};
\node[ink] at (170.8,57.798) {$y$};
\node[oxide] at (-172.5754,-7.3841) {$\eta_0$};
\node[oxide] at (164.9409,18.3944) {$\eta_1$};
\node[ink] at (12.5141,31.9547) {$\widetilde\alpha$};
\node[ink] at (20.4874,-32.3823) {$\widetilde\beta$};
\end{tikzpicture}
\endgroup\unskip}
\caption[Comparison with one period of a geodesic axis]{%
A lifted geodesic segment $\widetilde\alpha$ and one period
$\widetilde\beta$ of a geodesic axis of $A$. The two short arcs $\eta_0,\eta_1$
join corresponding endpoints. In the figure each unpaired crossing
(open circle) has a counterpart on a connecting arc.}
\label{fig:periodic-axis}
\end{figure}
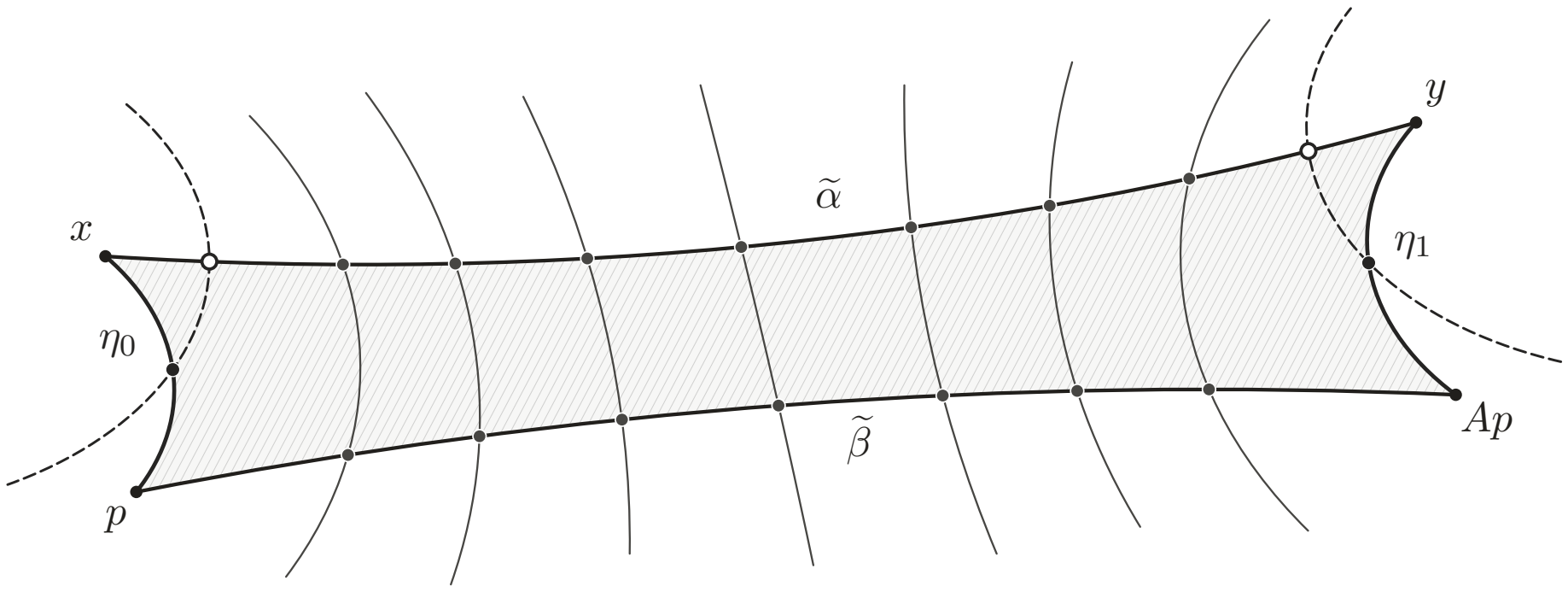

Let $F$ consist of the identity and two elements of $\Gamma^+$
with intersecting hyperbolic axes, obtained by lifting two
transversely intersecting closed hyperbolic geodesics on $M$
if it is orientable, or on its orientation cover otherwise. If no uniform bound
were possible for long arcs, there would be a sequence $B_j$ with
$d_0(o,B_jo)\to\infty$ for which the axes of $B_jf$ escape every
compact set for all $f\in F$. Pass to a subsequence with
$B_jo\to\xi$ and $B_j^{-1}o\to\eta$ on $S^1_\infty$.
Choose $f\in F$ with $f^{-1}\eta\ne\xi$, possible since the two
hyperbolic elements have no common fixed point.
By the disk formula for M\"obius transformations, $B_jf$ converges
locally uniformly to $\xi$ off $f^{-1}\eta$, and its inverse to
$f^{-1}\eta$ off $\xi$. Each map therefore sends a small closed
arc about its limit into its interior for large $j$. Taking the arcs
arbitrarily small and disjoint shows that the fixed points converge
to two distinct limits. The axes then meet a common compact set,
a contradiction.

Choose $q$ on a $\widetilde h$-axis of $A=Bf$. Apply the Morse
lemma to the segments of this axis from $A^{-n}q$ to $A^nq$.
Their hyperbolic chords converge locally to the hyperbolic axis
of $A$, so the two axes are at uniformly bounded Hausdorff distance.
We may therefore choose $p$ on the $\widetilde h$-axis near $o$. Since
\[
 d_0(x,p)+d_0(y,Ap)
 \leq d_0(x,o)+d_0(y,Bo)+d_0(o,fo)+2d_0(o,p),
\]
finiteness of $F$ and local uniform equivalence of the metrics give
\eqref{eq:period-connectors}. Only $p$ depends on $h$, since $A$
was chosen using $x,y$ and $g_0$ alone. Conjugating back gives the
claim for the original lift.
\end{proof}

In Figure~\ref{fig:periodic-axis} a crossing lost along one long
side reappears on a short side. We can express this observation by
measuring the four sides in a different distance.
Following Burger, Iozzi, Parreau and Pozzetti~\cite[\S~4]{BIPP},
call a $\Gamma$-invariant pseudometric $d$ on $\widetilde M$
\textbf{straight} with respect to $h$ if
$d(x,z)=d(x,y)+d(y,z)$ whenever $x,y,z$ occur in this order on
a lifted $h$-geodesic. If $A$ represents $a$ and $p$ lies on a
$\widetilde h$-axis of $A$, the \textbf{translation length} of $A$ satisfies
\begin{equation}\label{eq:translation-length}
 \ell_d(a):=\inf_x d(x,Ax)=d(p,Ap).
\end{equation}
To see this, divide $nd(p,Ap)=d(p,A^np)\leq2d(p,x)+nd(x,Ax)$ by
$n$ and let $n\to\infty$. In particular
$\ell_{d_{\widetilde h}}(a)=\Len h(a)$.

For a primitive class $c$, let $\mathscr W_c^h$ be the set of distinct
lifts of $\gamma_c^h$. Each lift $\ell$ separates the plane. Assign
the values $0$ and $1$ to its two sides in either order and $1/2$
to $\ell$ itself. With $\epsilon_\ell$ denoting this function, the
\textbf{wall pseudometric} is
\begin{equation}\label{eq:wall}
 d_c^h(x,y):=\sum_{\ell\in\mathscr W_c^h}
 |\epsilon_\ell(x)-\epsilon_\ell(y)|.
\end{equation}
Only finitely many lifts meet a compact segment, by proper
discontinuity applied to a compact period. Deck transformations permute the walls. Since distinct
lifted geodesics meet at most once, each $\epsilon_\ell$ is monotone
along every geodesic. Thus $d_c^h$ is a deck-invariant straight
Borel pseudometric. The stabilizer of a lift acts by
translations, since a reversal would fix a point. By primitivity
it is generated by one period. Thus the lifts through a point count
the passages through its projection in a full period. A transverse
crossing contributes one in the interior and half at either endpoint,
while a coincident lift contributes zero. Over a period the two
endpoint contributions combine, giving $\ell_{d_c^h}(a)=i(a,c)$
(cf.~\cite[Proposition~4.1 and Lemma~4.7]{BIPP}).

For a straight Borel pseudometric define its \textbf{mean length}
\begin{equation}\label{eq:mean-length}
 \mathcal A_h(d):=\int_{S^hM}
 d\bigl(\widetilde\gamma_z(0),\widetilde\gamma_z(1)\bigr)
 \,\dd\LiouvilleProb h(z),
\end{equation}
using any lift of the unit-speed geodesic. For an arc of duration
$T$, the mean is additive in $T$ by straightness and flow invariance.
Being nonnegative, it equals $T\mathcal A_h(d)$. In particular $\mathcal A_h(d_{\widetilde h})=1$.
The endpoints of a random Liouville arc almost surely miss
$\gamma_c^h$, so its wall distance counts crossings with one period.
By \eqref{eq:mean-count} and \eqref{eq:liouville-crossing},
\begin{equation}\label{eq:wall-mean}
 \mathcal A_h(d_c^h)=\Len h(c)I_h(\LiouvilleProb h,\bar\nu_c^h)
 =\frac{2\Len h(c)}{\pi\Ar h}.
\end{equation}

\begin{figure}[!htb]
\centering
\resizebox{.325\linewidth}{!}{\begingroup
\definecolor{ink}{HTML}{211F1C}
\definecolor{silk}{HTML}{F7F7F6}
\color{ink}
\begin{tikzpicture}[x=1bp,y=1bp,inner sep=0pt,outer sep=0pt,draw=ink,line cap=round,line join=round]
\fill[silk] (-74.000,-43.000) .. controls (-41.333,-12.333) and (-18.333,23.667) .. (-5.000,65.000) .. controls (13.667,24.333) and (40.333,-10.333) .. (75.000,-39.000) .. controls (23.667,-26.333) and (-26.000,-27.667) .. (-74.000,-43.000) --cycle;
\begin{scope}
\clip (-74.000,-43.000) .. controls (-41.333,-12.333) and (-18.333,23.667) .. (-5.000,65.000) .. controls (13.667,24.333) and (40.333,-10.333) .. (75.000,-39.000) .. controls (23.667,-26.333) and (-26.000,-27.667) .. (-74.000,-43.000) --cycle;
\foreach \a in {-155,-152.6,...,130}{\draw[ink!21,line width=.165bp] (\a,-87)--++(92,174);}
\end{scope}
\draw[ink!65,line width=.5bp] (-91.498,-58.178) .. controls (-44.939,-20.813) and (-14.590,25.497) .. (-0.453,80.750);
\draw[ink!65,line width=.5bp] (-11.625,80.531) .. controls (9.292,27.612) and (42.809,-15.857) .. (88.926,-49.876);
\draw[ink!65,line width=.5bp] (-91.494,-49.237) .. controls (-32.287,-25.913) and (29.498,-24.254) .. (93.862,-44.261);
\draw[ink,line width=.82bp] (-74.000,-43.000) .. controls (-41.333,-12.333) and (-18.333,23.667) .. (-5.000,65.000) .. controls (13.667,24.333) and (40.333,-10.333) .. (75.000,-39.000) .. controls (23.667,-26.333) and (-26.000,-27.667) .. (-74.000,-43.000) --cycle;
\draw[ink,line width=.56bp,dash pattern=on 2.75bp off 1.75bp] (-51.417,-2.500) .. controls (-20.228,1.449) and (15.378,1.810) .. (55.399,-1.416);
\draw[ink,line width=1.18bp] (-18.991,0.242) .. controls (-8.169,0.741) and (3.097,0.880) .. (14.808,0.657);
\filldraw[fill=white,draw=ink,line width=.78bp] (-37.588,-1.010) circle(1.85bp);
\filldraw[fill=white,draw=ink,line width=.78bp] (35.889,-0.109) circle(1.85bp);
\fill[ink] (-18.991,0.242) circle(1.68bp) node[below=5bp] {$u$};
\fill[ink] (14.808,0.657) circle(1.68bp) node[below=5bp] {$v$};
\end{tikzpicture}
\endgroup\unskip}
\caption[Local control by a geodesic triangle]{%
Extending the segment joining $u$ and $v$ to the boundary of
a geodesic triangle gives two paths along its perimeter, each of
length at least $d(u,v)$.}
\label{fig:straight-triangle}
\end{figure}
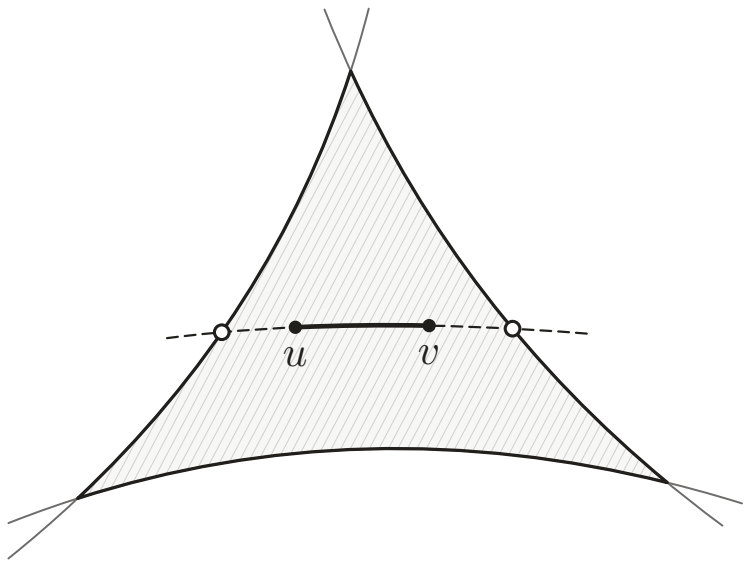

The key to controlling the two short sides is a local estimate.
On any closed surface without conjugate points, for every $R>0$,
\begin{equation}\label{eq:straight-control}
 \sup_{d_{\widetilde h}(u,v)\leq R}d(u,v)\leq C_R\mathcal A_h(d),
\end{equation}
with $C_R$ independent of $d$ and locally uniform in $h$.
To prove this, surround a point upstairs by a small geodesic
triangle and extend its sides to unit segments with the vertices
in their interiors. By transversality there are a neighborhood $U$
of the point and open sets $V_i\subset S^hM$ with fixed local lifts
such that any three unit segments starting in these lifts form a
triangle containing $\overline U$. Extend the geodesic through
$u,v\in U$ to the boundary (Figure~\ref{fig:straight-triangle}).
By straightness and the triangle inequality, each boundary path
between the exit points has $d$-length at least $d(u,v)$. Thus
\[
 2d(u,v)\leq\sum_{i=1}^3
 d\bigl(\widetilde\gamma_{z_i}(0),\widetilde\gamma_{z_i}(1)\bigr),
 \qquad z_i\in V_i.
\]

Averaging over the $V_i$ with the normalized restrictions of
$\LiouvilleProb h$ bounds the right-hand side by
$\mathcal A_h(d)\sum_i\LiouvilleProb h(V_i)^{-1}$.
Choose finitely many such neighborhoods projecting injectively to
a cover of $M$. Subdivision at a Lebesgue number of this cover
gives \eqref{eq:straight-control}. By continuous dependence and
transversality we may keep the $V_i$ fixed on $\Rays$ for all
nearby metrics. The metrics remain uniformly equivalent and the measures
of these open sets stay bounded away from zero
(Remark~\ref{rem:weak-continuity}).

For the period in Lemma~\ref{lem:period-segment} we now have, by
\eqref{eq:translation-length} and the triangle inequality,
\begin{equation}\label{eq:period-approximation}
 |\ell_d(a)-d(x,y)|
 \leq d(x,p)+d(y,Ap)\leq 2C_{R+1}\mathcal A_h(d).
\end{equation}
Here we allow the bound in \eqref{eq:period-connectors} to increase
to $R+1$ so that the same period works for nearby endpoints.

\begin{corollary}[Uniform approximation by closed geodesics]\label{cor:uniform-approximation}
Let $h\in\Noc$ and $\chi(M)<0$. For every sufficiently large $T$
there are finitely many nontrivial free homotopy classes $a_j$ and
positive weights $w_j$ with $\sum_j w_j=T^{-1}$ such that
\begin{equation}\label{eq:uniform-mean-length}
 \left|\sum_j w_j\ell_d(a_j)-\mathcal A_h(d)\right|
 \leq\frac CT\mathcal A_h(d)
\end{equation}
simultaneously for all $\Gamma$-invariant straight Borel pseudometrics
of finite mean length. In particular,
$\sum_j w_j\Len h(a_j)=1+O(T^{-1})$ and
\begin{equation}\label{eq:uniform-crossings}
 \sup_c\left|\frac{\sum_jw_j i(a_j,c)}{\Len h(c)}
 -\frac{2}{\pi\Ar h}\right|\leq\frac CT,
\end{equation}
where $c$ ranges over all nontrivial free homotopy classes.
For every Riemannian metric $g\leq\Lambda^2h$, the same classes
and weights satisfy
\begin{equation}\label{eq:comparison-length}
 \sum_jw_j\Len g(a_j)
 \leq\int_{S^hM}|v|_g\,\dd\LiouvilleProb h(x,v)+\frac{C_\Lambda}{T},
\end{equation}
where $\Len g(a)$ is the least $g$-length in $a$. The constants and
threshold are locally uniform in $h$.
\end{corollary}
\begin{proof}
Choose $z$ with law $\LiouvilleProb h$ and lift the arc of duration
$T$ from $z$. For each $z$ choose a period as in
Lemma~\ref{lem:period-segment}. In local lifts it still works in a
neighborhood of $z$ with bound $R+1$. Take a finite subcover and
use the first applicable period. This gives a Borel choice of the
class $a$. For each value of positive probability set
$w_j=T^{-1}\Pr(a=a_j)$.
Averaging \eqref{eq:period-approximation} and dividing by $T$ gives
\eqref{eq:uniform-mean-length}. Apply it to $d_{\widetilde h}$ and
$d_c^h$, using \eqref{eq:wall-mean} and iteration for nonprimitive
$c$. Finally the arc and the two short sides form a path from $p$
to $Ap$, so
\[
 \Len g(a)\leq\int_0^T|\dot\gamma_z(t)|_g\,\dd t+\Lambda(R+1).
\]
Averaging and using flow invariance gives \eqref{eq:comparison-length}.
\end{proof}

\subsection{Recovering Liouville measure}\label{sec:fixed}
In \eqref{eq:wall-mean}, intersections with Liouville measure give
the length of a closed geodesic. We seek a measure on $S^gM$ that
gives the length of its class in a different metric $h$.

\begin{lemma}[Continuity of the crossing rate]\label{lem:crossing-continuity}
Let $g$ be a Riemannian metric without conjugate points on a
closed connected surface $M$ with $\chi(M)<0$. The crossing rate $I$
is jointly continuous in the weak topology on the space of
flow-invariant probability measures on $S^gM$. In particular, the
intersection distance $d_I$ induces the weak topology on $\AreaLifts g$.
\end{lemma}
\begin{proof}
Lift the arcs from $z,w$ over $[0,T]$ to segments $a,b$ upstairs. Let $N_T^-$ count the $B\in\Gamma$ for which
$a$ and $Bb$ cross transversely in their interiors, and $N_T^+$
those for which they meet at all. For fixed $T$ only finitely many
$B$ occur locally, by proper discontinuity. Thus $N_T^-$ is lower
semicontinuous by transversality and $N_T^+$ is upper semicontinuous
by compactness of the segments.
Each transverse crossing determines a unique $B$, and $a$ and $Bb$
cross at most once. Every extra meeting counted by $N_T^+$ puts an
endpoint on the opposite segment, even when the segments overlap.
A segment of length $T$ meets at most $C(1+T)$ points of any deck
orbit by uniform separation. Hence
\begin{equation}\label{eq:crossing-oscillation}
 N_T^-\leq N_{T,T}\leq N_T^+\leq N_T^-+C'(1+T).
\end{equation}
If $m_j\weak m$ and $q_j\weak q$ are invariant probabilities,
apply the Portmanteau theorem \cite[Theorem~2.1]{Billingsley} to the
product measures. By \eqref{eq:mean-count} and
\eqref{eq:crossing-oscillation},
\[
 I(m,q)\leq\liminf_j I(m_j,q_j)
 \leq\limsup_j I(m_j,q_j)\leq I(m,q)+\frac{C'(1+T)}{T^2}.
\]
Here the open square has the same expected count as the half-open
square, since their boundaries have zero area. Let $T\to\infty$.
The assertion about $d_I$ follows from Lemma~\ref{lem:maximum} and
weak compactness of $\AreaLifts g$.
\end{proof}

We extend $I_g$ by homogeneity to finite positive invariant measures.
Continuity follows by normalizing to unit mass and, at zero, by
$I_g(m,q)\leq s^{-2}m(S^gM)q(S^gM)$ for fixed small $s$.
Write $\nu_a^g=\Len g(a)\bar\nu_a^g$ as in \eqref{eq:orbits}.
Then \eqref{eq:periodic-crossing} reads $I_g(\nu_a^g,\nu_c^g)=i(a,c)$.
Write $m(f)=\int f\circ\pi\,\dd m$ for $f\in C(M,\R)$.

\begin{lemma}[Length and intersection]\label{lem:length-intersection}
Suppose $\chi(M)<0$ and both $g$ and $h=\rho^2g$ have no conjugate
points, with $\rho>0$. There exists $m_\rho\in\R_+\OrbitHull g$ such that
for every closed $g$-geodesic $\gamma$ in class $c$,
\begin{equation}\label{eq:length-intersection}
 \frac{\pi\Ar g}{2}I_g(m_\rho,\orbmeas\gamma)=\Len h(c).
\end{equation}
Moreover,
\begin{equation}\label{eq:conformal-moments}
 m_\rho(1)\leq\int_M\rho\,\AreaProbElement g,\qquad
 m_\rho(\rho)\geq\int_M\rho^2\,\AreaProbElement g.
\end{equation}
\end{lemma}
\begin{proof}
Apply Corollary~\ref{cor:uniform-approximation} to $h$ and set
\[
 m_{\rho,T}:=\frac{\Ar h}{\Ar g}\sum_jw_j\nu_{a_j}^g.
\]
Since $|v|_g=\rho^{-1}$ on $S^hM$, \eqref{eq:comparison-length} gives
\[
 m_{\rho,T}(1)\leq\frac{\Ar h}{\Ar g}\int_M\rho^{-1}\,\AreaProbElement h
 +O_h(T^{-1})=\int_M\rho\,\AreaProbElement g+O_h(T^{-1}).
\]
Conversely, the $h$-length of $\gamma_{a_j}^g$ is at least
$\Len h(a_j)$, so
\[
 m_{\rho,T}(\rho)\geq\frac{\Ar h}{\Ar g}\sum_jw_j\Len h(a_j)
 =\int_M\rho^2\,\AreaProbElement g+O_h(T^{-1}).
\]
Thus the masses are bounded above and away from zero for large $T$.
The normalized measures lie in the compact set $\OrbitHull g$ by
\eqref{eq:hull}, so along a subsequence $m_{\rho,T}\weak m_\rho$
for some $m_\rho\in\R_+\OrbitHull g$ satisfying
\eqref{eq:conformal-moments}.
For every $\gamma$ as above, Lemma~\ref{lem:arc-count} and
\eqref{eq:uniform-crossings} give
\[
 \frac{\pi\Ar g}{2} I_g(m_{\rho,T},\orbmeas\gamma)
 =\frac{\pi\Ar h}{2}\sum_jw_j i(a_j,c)
 =\Len h(c)\bigl(1+O_h(T^{-1})\bigr).
\]
The relative error is uniform in $c$. Lemma~\ref{lem:crossing-continuity}
now gives \eqref{eq:length-intersection}.
\end{proof}

\begin{proof}[Proof of Proposition~\ref{prop:interior}]
By Lemma~\ref{lem:euler}, $\chi(M)<0$. By Lemma~\ref{lem:crossing-continuity},
the set
\begin{equation}\label{eq:prescribed-crossings}
 \mathcal Q^g:=\left\{\sigma\in\OrbitHull g:
 \frac{\pi\Ar g}{2}I_g(\sigma,\tau)=1
 \ \text{for every }\tau\in\OrbitHull g\right\}
\end{equation}
is compact and convex. Taking $\tau=\sigma$ and applying Lemma~\ref{lem:maximum} gives
$\mathcal Q^g\cap\AreaLifts g\subseteq\{\LiouvilleProb g\}$.
It remains to prescribe the projection.

For $\varphi\in C^\infty(M,\R)$ put $\rho_t=1+t\varphi$.
For small $t>0$, $h_t=\rho_t^2g$ has no conjugate points by the
relative interior hypothesis. Let $m_t=m_{\rho_t}$ be given by
Lemma~\ref{lem:length-intersection}. Comparing lengths in each class
$c$ and using \eqref{eq:length-intersection}, we obtain
\[
 \min_M\rho_t\leq
 \frac{\pi\Ar g}{2}I_g(m_t,\symorb\gamma)
 =\frac{\Len{h_t}(c)}{\Len g(c)}
 \leq\max_M\rho_t
\]
for every closed $g$-geodesic $\gamma$ in $c$. By linearity,
Lemma~\ref{lem:crossing-continuity} and \eqref{eq:hull},
\begin{equation}\label{eq:periodic-test}
 \sup_{\tau\in\OrbitHull g}\left|
 \frac{\pi\Ar g}{2}I_g(m_t,\tau)-1\right|
 \leq t\norm{\varphi}_\infty.
\end{equation}
By \eqref{eq:conformal-moments},
\[
 \frac{1}{\max_M\rho_t}\int_M\rho_t^2\,\AreaProbElement g
 \leq m_t(1)\leq\int_M\rho_t\,\AreaProbElement g.
\]
Thus $m_t(1)\to1$. Since $m_t/m_t(1)\in\OrbitHull g$, every weak
limit of $m_t$ lies in $\OrbitHull g$ and hence, by
\eqref{eq:periodic-test}, in $\mathcal Q^g$.

Returning to the length and area variation \eqref{eq:length-area},
we subtract the two bounds in \eqref{eq:conformal-moments} to obtain
\begin{equation}\label{eq:prescribed-projection}
 \begin{aligned}
 t\,m_t(\varphi)&=m_t(\rho_t)-m_t(1)\\
 &\geq\int_M(\rho_t^2-\rho_t)\,\AreaProbElement g\\
 &=t\int_M\varphi\,\AreaProbElement g
   +t^2\int_M\varphi^2\,\AreaProbElement g.
 \end{aligned}
\end{equation}
Divide by $t$ and pass to a weakly convergent subsequence as
$t\downarrow0$. For every $\varphi$ we have found
$\sigma\in\mathcal Q^g$ with
$\sigma(\varphi)\geq\int_M\varphi\,\AreaProbElement g$.
As in Proposition~\ref{prop:base}, uniform approximation and
Hahn--Banach separation give $\AreaProbElement g\in\pi\push\mathcal Q^g$.
Every measure in $\OrbitHull g$ is even and flow-invariant, so
$\mathcal Q^g\cap\AreaLifts g$ is nonempty. Hence
$\LiouvilleProb g\in\mathcal Q^g\subseteq\OrbitHull g$.
\end{proof}

\section{Equidistribution and closing}\label{sec:closing}
\subsection{One generic set for all conformal classes}\label{sec:generic-set}
With conjugate points, Proposition~\ref{prop:conjugate} gives
approximation by nondegenerate orbits at admissible metrics.
In the relative interior of the metrics without conjugate points,
Proposition~\ref{prop:interior} allows degenerate orbits. For any
fixed accuracy only finitely many are needed, so we can remove their
degeneracy while keeping their lengths.

\begin{lemma}\label{lem:generic}
The set
\[
 \CommonSet:=\{g\in\Met^\infty(M):\LiouvilleProb g\in\NondegOrbitHull g\}
\]
is a dense $G_\delta$ in $\Met^\infty(M)$ and meets every conformal
class in a dense $G_\delta$.
\end{lemma}
\begin{proof}
For a nonempty finite list $B$ of primitive closed $g$-geodesics,
allowing repetitions, put
\[
 m_B=\frac{\sum_{\gamma\in B}\orbmeas\gamma}
           {\sum_{\gamma\in B}\Len g(\gamma)}.
\]
By the length fractions in Remark~\ref{rem:base-equidistribution},
these averages are dense in $\OrbitHull g$, and those using only
nondegenerate geodesics are dense in $\NondegOrbitHull g$.
Fix any distance $d$ inducing weak convergence on $\Prob(\Rays)$
(Remark~\ref{rem:weak-continuity}). Then
$\CommonSet=\bigcap_{n\ge1}\OrbitOpen n$, where $\OrbitOpen n$
consists of metrics admitting a list of nondegenerate geodesics with
$d(m_B,\LiouvilleProb g)<1/n$. Each $\OrbitOpen n$ is open by
Lemma~\ref{lem:persistence} and continuity of $\LiouvilleProb g$.

Let $W$ be nonempty and open in a conformal class. If some metric
in $W$ has conjugate points, so does some $g\in W\cap\BaseSet$
by Remark~\ref{rem:conjugate-open} and Proposition~\ref{prop:admissibility}.
Then $g\in\CommonSet$ by Proposition~\ref{prop:conjugate}.
Otherwise every $g\in W$ lies in $\IntN g$, so
$\LiouvilleProb g\in\OrbitHull g$ by Proposition~\ref{prop:interior}.
Choose a list satisfying the strict bound and apply
Lemma~\ref{lem:simultaneous} to its distinct underlying curves.
A small conformal perturbation makes them nondegenerate, fixes
$m_B$ on $\Rays$ and preserves the strict bound by continuity.
Thus $W$ meets $\OrbitOpen n$ in either case.
Baire's theorem now applies as in Proposition~\ref{prop:admissibility}.
\end{proof}

\begin{proof}[Proof of Theorem~\ref{thm:main}]
For $g\in\CommonSet$ choose lists $B_k$ of nondegenerate geodesics
with $m_{B_k}\weak\LiouvilleProb g$. Replacing each entry by both
orientations gives a block of total length $b_k$ with oriented
average $m_{B_k}$ by \eqref{eq:orbits}.
Concatenate the blocks in order, using each at least once and
repeating it until the total
length through stage $k$ is at least $k(1+b_{k+1})$. At block
boundaries every continuous test has the desired limit by weighted
averaging, since each fixed initial part has vanishing weight.
An incomplete copy of block $k+1$ accounts for at most $1/k$ of
the length, proving \eqref{eq:prefix}.
\end{proof}

\subsection{Closing a prescribed ray}\label{sec:closing-ray}
How can we move a periodic ray while keeping its period fixed?
Along an embedded arc $c$ let $s$ be $h$-arclength, $Y$ the unit tangent,
$N$ a local unit normal and $\nabla^h_Y Y=\kappa N$.
For $\widehat h=e^{2u}h$ write $a=u|_c$, $b=\partial_Nu$ and
$q=\nabla_h^2u(N,N)$ along the arc. Then
\begin{equation}\label{eq:arc-data}
 \dd\widehat s=e^a\,\dd s,\qquad
 \widehat\kappa=e^{-a}(\kappa-b),\qquad
 K_{\widehat h}=e^{-2a}(K_h-a''+\kappa b-q).
\end{equation}
The middle identity follows from the conformal connection formula
with unit tangent $e^{-a}Y$ and unit normal $e^{-a}N$. The last follows
from \eqref{eq:conformal-curvature} and $\nabla_h^2u(Y,Y)=a''-\kappa b$.
Lemma~\ref{lem:simultaneous} kept $a=b=0$ and varied $q$.
Here we prescribe $a$ and $b$ to make a joining arc a unit-speed geodesic.

\begin{lemma}\label{lem:move}
Let $d_0\in\Rays$ be periodic for $h$ with least period $T$.
For $d,e$ near $d_0$ there are metrics $h_{d,e}\in\ConfClass h$
depending smoothly on the pair, with
\[
 h_{d_0,d_0}=h,\qquad \geoflow{h_{d,e}}T(d)=e \quad\text{on }\Rays.
\]
For $e=d$ the least period is still $T$.
\end{lemma}
\begin{proof}
Write $\gamma_d$ for the unit-speed $h$-geodesic with initial ray $d$.
Follow $\gamma_d(t)$ forward from $0$ and $\gamma_e(t-T)$ backward
from $T$. For $d=e=d_0$ these curves coincide. As in
Lemma~\ref{lem:simultaneous}, choose a short embedded subarc away
from the endpoints and self-intersections. In a chart join the two
branches along this arc by
\[
 c(t)=(1-\eta(t))\gamma_d(t)+\eta(t)\gamma_e(t-T),
\]
where $\eta$ is a smooth cutoff from zero to one, constant near
either end. The resulting immersion converges smoothly to
$\gamma_{d_0}$ as $(d,e)\to(d_0,d_0)$.

Choose $N$ smoothly in the chart for the nearby arcs and compute
$\kappa$ using $h$-arclength, even though $t$ need not be arclength.
In normal coordinates
$(t,r)\mapsto\exp^h_{c(t)}(rN(t))$ put
\[
 u(t,r)=\chi(r)\bigl(-\log|\dot c(t)|_h+r\kappa(t)\bigr),
 \qquad h_{d,e}=e^{2u}h .
\]
Both coefficients vanish outside a fixed closed subinterval $I$
of the joining interval. Choose an open interval $J\supset I$ whose
closure still lies in the isolated arc. The normal tube over $J$
remains embedded for all nearby pairs at some fixed radius $\delta>0$.
Shrinking $\delta$, the tube over $I$ misses $c([0,T]\setminus J)$
by compactness and smooth convergence. Choose $\chi\in C_c^\infty(-\delta,\delta)$
equal to one near zero. Extension by zero is smooth in all variables,
and $u\to0$ in $C^\infty$ since both coefficients vanish at
$(d_0,d_0)$.
By \eqref{eq:arc-data}, $e^u|\dot c|_h=1$ and the new geodesic
curvature is zero. Elsewhere $c$ is already a unit-speed geodesic
and the metric is unchanged. Thus the initial and terminal rays are
$d$ and $e$. For $d=e$ the orbit closes, and the isolated arc is
traversed just once, so $T$ is the least period.
\end{proof}

\begin{proof}[Proof of Theorem~\ref{cor:closing-lemma}]
In both assertions we can take nondegenerate orbits with least
periods tending to infinity. For $h\in\CommonSet$ the nondegenerate
periodic rays are dense by Lemma~\ref{lem:generic},
Proposition~\ref{prop:base} and full support of $\LiouvilleProb h$.
Their least periods are unbounded in every nonempty open set.
Otherwise let $S$ be the supremum there and choose a ray of least
period $T>S/2$. In a flow box inside this open set we can approximate it on a
transverse disk by distinct such rays. Their periods lie in
$[\inj(M,h),S]$, so a subsequence converges to a period of the
original ray, necessarily $T$ since $S<2T$. This contradicts local
uniqueness of the fixed point in the proof of Lemma~\ref{lem:persistence}.

Fix $\ConfClass{g_0}$. For each nonempty open $W\subset\ConfClass{g_0}$
and integer $n\ge1$, let $U_{W,n}$ be the rays on nondegenerate
orbits of least period greater than $n$ for some $h\in W$.
This set is dense since $W$ meets $\CommonSet$, and open by
Lemma~\ref{lem:move} with $e=d$ and continuity of the linearized
return map. Intersecting over a countable basis and all $n$ gives
a dense $G_\delta$ set $\ClosingRays{g_0}\subset\Rays$.
For $g\in\ConfClass{g_0}$ and $(x,v)\in S^gM$ with
$(x,[v])\in\ClosingRays{g_0}$, take basis neighborhoods $W_j$
shrinking to $g$ and choose $h_j\in W_j$ witnessing
$(x,[v])\in U_{W_j,j}$. Rescaling to $g_j=h_j/(h_j)_x(v,v)$ makes
$v$ unit, preserves the return map and multiplies periods by a
factor tending to one. In particular the least periods still tend
to infinity.

Finally, approximate any $z=(x,v)\in S^gM$ by $g$-unit vectors
$z_j=(x_j,v_j)$ with rays in $\ClosingRays g$. By the conformal
assertion choose $h_j\to g$ for which $z_j$ is unit and lies on
a nondegenerate orbit of least period greater than $j$.
Choose diffeomorphisms $F_j\to\id$ with $F_j(x)=x_j$ and
$D_xF_jv=v_j$ by adding a small affine correction to the identity
in a chart, cut off away from $x$. Set $g_j=F_j^*h_j$. Then
$g_j\to g$ smoothly. Since $TF_j$ conjugates the geodesic flows
and sends $z$ to $z_j$, the $g_j$-orbit of $z$ is nondegenerate
and has the same least period as the $h_j$-orbit of $z_j$.
\end{proof}

\appendix
\section{A selection principle for critical values}\label{sec:critical-values}

The width gives a continuous value at each parameter. The weighted
collection of closed geodesics giving that value need not persist,
so we keep track of the value at the first time it reaches a given level. The representation
at that time may be specified in advance.

\begin{definition}[Continuous selection of critical values]\label{def:critical-selection}
Let $\mathrm{G}_j:U_j\to\R$ be a countable family of smooth
functions on open sets $U_j\subset\R\times X_j$, where the $X_j$
are second-countable smooth manifolds of possibly different finite
dimensions. A function
$\mathrm{F}\in C^0([0,1],\R)$ is a \textbf{continuous selection of critical
values} if for every $t\in(0,1)$ there is a pair $(j,x)$ with
$(t,x)\in U_j$ and
\[
                \mathrm{F}(t)=\mathrm{G}_j(t,x),\qquad D_x\mathrm{G}_j(t,x)=0 .
\]
We call such a pair a representation at $t$.
\end{definition}

\begin{lemma}[Selection principle]\label{lem:first}
Suppose $\mathrm{F}$ is as in Definition~\ref{def:critical-selection} and
$\mathrm{F}(1)>\mathrm{F}(0)$. At each $t\in(0,1)$ prescribe any nonempty collection
of its representations. There exist $t\in(0,1)$ and a
\emph{prescribed} pair $(j,x)$ at $t$ such that
$\partial_t\mathrm{G}_j(t,x)\ge0$.
\end{lemma}

One may prescribe a single pair at each $t$ without any continuity
or measurability assumption on the choice. An increasing affine
change of parameter gives the same statement on any compact
interval of positive length.

\begin{proof}
Choose a countable atlas on each $X_j$. Writing each $\mathrm{G}_j$ in
local coordinates gives a countable family of smooth functions on
open subsets of $\R\times\R^{\dim X_j}$. Since the charts are
independent of $t$, each prescribed representation retains its
critical value, the condition $D_x\mathrm{G}_j=0$ and the value of
$\partial_t\mathrm{G}_j$. We may therefore work in Euclidean coordinates.
For $\mathrm{F}(0)<y<\mathrm{F}(1)$ set $t_y=\min\{t\in[0,1]:\mathrm{F}(t)=y\}$.
Continuity places $t_y$ in $(0,1)$. If $y<z$, the path must
pass through $y$ before it first reaches $z$. Thus $t_y<t_z$,
even though $\mathrm{F}$ need not be monotone. This order (Figure~\ref{fig:first-hit}) lets us
estimate a difference of levels using only spatial derivatives.

Fix a function $\mathrm{G}=\mathrm{G}_j$ with $d$ spatial variables. We prove by
induction on $d$ that the levels $y$ admitting any $x_y$ with
\[
 \mathrm{G}(t_y,x_y)=y,\qquad D_x\mathrm{G}(t_y,x_y)=0,\qquad
                         \partial_t\mathrm{G}(t_y,x_y)<0
\]
form a set of outer measure zero. Cover the open region of negative
time derivative by countably many rectangular boxes with compact
closure in that region. For two such points in the same box and
$y<z$, decreasing the time at $x_z$ gives
\begin{equation}\label{eq:level-bound}
 z-y=\mathrm{G}(t_z,x_z)-\mathrm{G}(t_y,x_y)
       \le \mathrm{G}(t_y,x_z)-\mathrm{G}(t_y,x_y).
\end{equation}
For $d=0$ the right side is zero, so each box accounts for at most
one level.

\begin{figure}[!htb]
\centering
\resizebox{.84\linewidth}{!}{
\begingroup
\definecolor{ink}{HTML}{211F1C}
\definecolor{silk}{HTML}{F7F7F6}
\color{ink}
\begin{tikzpicture}[x=1bp,y=1bp,inner sep=.4bp,outer sep=0bp,
 line cap=round,line join=round,font=\fontsize{10.95}{12}\selectfont,
 axis/.style={draw=ink,line width=.48bp,-{Stealth[length=4.35bp,width=3bp]}},
 guide/.style={draw=ink!64,line width=.4bp,dash pattern=on 2.75bp off 2.05bp},
 thinA/.style={draw=ink,line width=.45bp},
 slice/.style={draw=ink,line width=.76bp},
 sweep/.style={draw=ink,line width=1.00bp},
 halt/.style={draw=ink,line width=.79bp},
 tip/.style={-{Stealth[length=5.6bp,width=3.9bp]}}]
\coordinate (Y) at (99,38);
\coordinate (Z) at (211,78);
\coordinate (Q) at (99,107);
\coordinate (R) at (99,78);
\def\high{(Q) .. controls (137,100.5) and (174,89.5) .. (Z)}
\def\capregion{\high -- (R) -- cycle}
\fill[silk]\capregion;
\begin{scope}
\clip\capregion;
\foreach \p in {71,73.4,...,219}{\draw[ink!24,line width=.18bp] (\p,75)--++(23,43.5);}
\end{scope}
\draw[axis] (0,0)--(346,0) node[right=3bp] {$t$};
\draw[axis] (0,0)--(0,120);
\draw[thinA] (323,-2.25)--(323,2.25);
\draw[guide] (99,0)--(Y) (211,0)--(Z);
\draw[guide] (0,38)--(190,38) (0,78)--(299,78);
\draw[thinA] (-2.1,38)--(2.1,38) (-2.1,78)--(2.1,78);
\draw[thinA] (99,-2.25)--(99,2.25) (211,-2.25)--(211,2.25);
\node[left=4bp] at (0,38) {$y$};
\node[left=4bp] at (0,78) {$z$};
\node[below=4bp] at (0,0) {$0$};
\node[below=4bp] at (323,0) {$1$};
\node[below=4bp] at (99,0) {$t_y$};
\node[below=4bp] at (211,0) {$t_z$};
\draw[sweep] (0,15)
 .. controls (37,32) and (46,4) .. (70,15)
 .. controls (83,21) and (90,29) .. (Y)
 .. controls (108,47) and (118,56) .. (130,56)
 .. controls (145,56) and (151,30) .. (165,30)
 .. controls (184,30) and (198,59) .. (Z)
 .. controls (221.4,93.2) and (232,99) .. (243,94)
 .. controls (254,89) and (258,69) .. (273,69)
 .. controls (291,69) and (310,97) .. (323,116);
\node[right=4.2bp] at (323,116) {$\mathrm{F}$};
\draw[halt] (Y)--(Q);
\draw[thinA] (96.8,78)--(101.2,78);
\draw[thinA,{Stealth[length=3.75bp,width=2.55bp]}-{Stealth[length=3.75bp,width=2.55bp]}] (87,38)--(87,78);
\node[left=3.4bp] at (87,58) {$z-y$};
\draw[slice] (67,111.45) .. controls (78,110.25) and (89.5,108.625) .. (Q);
\draw[slice] \high;
\draw[slice] (Z) .. controls (216.55,76.275) and (223.5,74) .. (231,71.25);
\node[left=3.6bp] at (67,111.45) {$\mathrm{G}(t,x_z)$};
\draw[slice,tip] (Z) .. controls (192.5,83.75) and (174,89.375) .. (155.375,94.375);
\foreach \p in {Y,Z}{\filldraw[fill=ink,draw=white,line width=.42bp] (\p) circle (2.13bp);}
\filldraw[fill=white,draw=ink,line width=.78bp] (Q) circle (2.04bp);
\node[above=4.2bp] at (Q) {$\mathrm{G}(t_y,x_z)$};
\end{tikzpicture}
\endgroup\unskip}
\caption[First hitting times and comparison at a fixed time]{%
The solid dots mark the first hits of $y$ and $z$. Since $t_y<t_z$
and $\partial_t\mathrm{G}<0$ in the box, following $\mathrm{G}(\cdot,x_z)$
backwards gives $\mathrm{G}(t_y,x_z)>z$ (open circle).
The vertical segment at $t_y$ represents the right-hand side
of \eqref{eq:level-bound}.}
\label{fig:first-hit}
\end{figure}
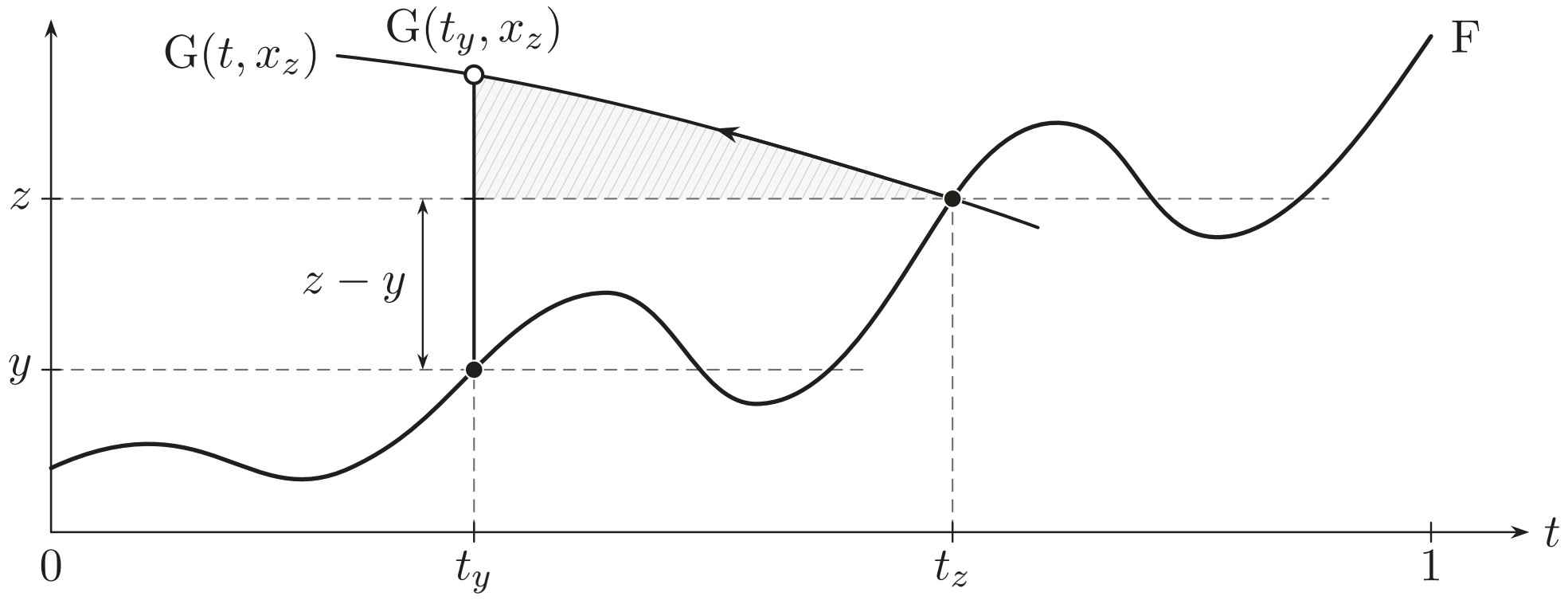

Suppose $d\ge1$. In a fixed box first keep only points at which
all spatial derivatives of orders $1,\ldots,d$ vanish.
Taylor expansion about $x_y$ at time $t_y$ bounds the right side
of \eqref{eq:level-bound} by $C|x_z-x_y|^{d+1}$, uniformly on
the box. Cover its spatial projection by $O(r^{-d})$ cubes of
side $r$. The levels represented over each cube have diameter
$O(r^{d+1})$, regardless of their times. Summing the lengths of
covering intervals gives outer measure at most $O(r)$, which
tends to zero.

At any remaining point let $k\in\{2,\ldots,d\}$ be the first
order of a nonzero spatial derivative. For some multi-index
$\alpha$ of order $k-1$ and some coordinate $i$,
$H=\partial_x^\alpha \mathrm{G}$ satisfies $H=0$ and $\partial_{x_i}H\ne0$.
For each such choice cover this part of $\{H=0\}$ by countably
many implicit function charts $(t,u)\mapsto(t,x(t,u))$, solving
for $x_i$ and keeping the other $d-1$ coordinates $u$.
At every spatial critical point in a chart the restriction
$\widetilde{\mathrm{G}}(t,u)=\mathrm{G}(t,x(t,u))$ satisfies
\[
 D_u\widetilde{\mathrm{G}}=D_x\mathrm{G}\,D_ux=0,\qquad
 \partial_t\widetilde{\mathrm{G}}=\partial_t\mathrm{G}+D_x\mathrm{G}\,\partial_tx=\partial_t\mathrm{G}.
\]
The same first hitting times therefore work in dimension $d-1$.
Induction and countable subadditivity prove the claim.
Choose a level $y$ outside the union of these null sets over all $j$. At its first hitting time $t_y$, every representation
$(j,x)$, in particular every prescribed one, satisfies $\partial_t\mathrm{G}_j(t_y,x)\geq0$.
\end{proof}

\clearpage
\newcommand{\arxiv}[1]{\href{https://arxiv.org/abs/#1}{arXiv:#1}}
\newcommand{\doi}[1]{\href{https://doi.org/#1}{doi:\nolinkurl{#1}}}
\urlstyle{same}

\newcommand{\ReferenceLinks}[1]{\ifcsname reflink@#1\endcsname
  \csname reflink@#1\endcsname\fi}
\newcommand{\ReferencePreprint}[2]{%
  \ifcsname version@#1\endcsname
    \arxiv{#2\csname version@#1\endcsname}%
  \else
    \arxiv{#2}%
  \fi}
\newcommand{\SetReferenceVersion}[2]{\expandafter\def\csname version@#1\endcsname{#2}}
\newcommand{\SetReferenceLinks}[2]{\expandafter\def\csname reflink@#1\endcsname{#2}}
\SetReferenceLinks{BLP}{\arxiv{2301.07391v3}.}
\SetReferenceLinks{Bon91}{\doi{10.1007/978-1-4612-3142-4_5}.}
\SetReferenceLinks{BM}{Numbering as in \arxiv{1308.5417v3}.}
\SetReferenceLinks{CM}{\arxiv{2107.11684v2}.}
\SetReferenceLinks{CFF}{Numbering as in the \href{https://www2.math.upenn.edu/~ccroke/dvi-papers/cff.pdf}{authors' manuscript}.}
\SetReferenceLinks{CG}{Numbering as in \arxiv{2510.07680v1}.}
\SetReferenceLinks{CGR}{Numbering as in \arxiv{1704.00944v2}.}
\SetReferenceLinks{DebinFillastre}{Numbering as in \arxiv{1806.09524v2}.}
\SetReferenceVersion{DGLM}{v1}
\SetReferenceVersion{DRH}{v2}
\SetReferenceLinks{EPS}{Numbering as in \arxiv{1612.05980v1}.}
\SetReferenceLinks{Flaminio}{In French. \href{https://zbmath.org/86361}{Zbl~0772.58046}.}
\SetReferenceLinks{GouezelShchur}{Numbering as in \arxiv{1810.04579v1}.}
\SetReferenceLinks{Graham}{Numbering as in \arxiv{1910.14181v1}.}
\SetReferenceLinks{Herglotz}{\href{https://archiv.saw-leipzig.de/saw-archive/publikationen-quellen/publikationen/berichte-ueber-die-verhandlungen-der-koeniglich-saechsischen-gesellschaft-der-wissenschaften-zu-leipzig-mathematisch-physische-klasse-bd-1/berichte-ueber-die-verhandlungen-der-koeniglich-saechsischen-gesellschaft-der-wissenschaften-zu-leipzig-mathematisch-physische-klasse-bd-63/ueber-potenzreihen-mit-positivem-reellen-teil-im-einheitskreis}{Saxon Academy of Sciences archive}.}
\SetReferenceLinks{IrieDensity}{Numbering as in \arxiv{1508.07542v2}.}
\SetReferenceLinks{IrieICM}{Numbering as in \arxiv{2512.05523v1}.}
\SetReferenceLinks{Katok}{\doi{10.1017/s0143385700001656}.}
\SetReferenceVersion{LiComparison}{v2}
\SetReferenceLinks{LiStaffa}{Numbering as in \arxiv{2205.13694v3}.}
\SetReferenceVersion{LiuLiu}{v3}
\SetReferenceVersion{LiuUres}{v1}
\SetReferenceLinks{MarckertRenault}{Numbering as in \arxiv{1208.5408v2}.}
\SetReferenceLinks{MazSantalo}{\href{https://perso.ens-lyon.fr/marco.mazzucchelli/teaching/2017-2018/rigidite/santalo.pdf}{Author's copy}.}
\SetReferenceLinks{MNcycles}{Numbering as in \arxiv{1803.04273v2}.}
\SetReferenceLinks{MNS}{Numbering as in \arxiv{1712.06238v2}.}
\SetReferenceLinks{PSU}{Numbering as in the \href{https://users.jyu.fi/~salomi/pub/GIP2D_driver.pdf}{authors' copy}.}
\SetReferenceLinks{RadPolygons}{\href{https://www.math.uni-leipzig.de/~rademacher/equiv-cw.pdf}{Author's copy}.}
\SetReferenceVersion{Staffa}{v2}
\SetReferenceLinks{Teschl}{Numbering as in the \href{https://www.mat.univie.ac.at/~gerald/ftp/book-ode/ode.pdf}{author's copy}.}
\SetReferenceLinks{White}{Numbering as in \arxiv{1503.01803v1}.}
\SetReferenceVersion{Wu}{v1}
\SetReferenceVersion{Han}{v1}

\bibliographystyle{alpha-links}
\bibliography{references}
\end{document}